\documentclass[11pt,reqno]{amsart}
\usepackage{ifxetex}
\ifxetex
  \usepackage[xetex,a4paper,margin=25mm]{geometry}
\else
  \usepackage[a4paper,margin=25mm]{geometry}
\fi
\usepackage[T1]{fontenc}
\usepackage{lmodern}
\usepackage{amsmath,amssymb,amsthm,mathtools,bm,enumitem,xcolor}
\usepackage{booktabs,tikz}
\ifxetex\else\usepackage[expansion=false]{microtype}\fi
\usepackage[colorlinks=true,linkcolor=blue,citecolor=blue,urlcolor=blue]{hyperref}
\hypersetup{pdftitle={Complete Calabi-Yau metrics on complements of anticanonical divisors with ample components},pdfauthor={Jiahuan Li, Yilu Liu}}
\allowdisplaybreaks
\setlist{itemsep=2pt,topsep=4pt}
\newtheorem{theorem}{Theorem}[section]
\newtheorem{proposition}[theorem]{Proposition}
\newtheorem{lemma}[theorem]{Lemma}

\theoremstyle{definition}

\theoremstyle{remark}\newtheorem{remark}[theorem]{Remark}
\numberwithin{equation}{section}
\newcommand{\R}{\mathbb R}
\newcommand{\ddc}{\mathrm d\mathrm d^c}
\newcommand{\dd}{\,\mathrm d}
\newcommand{\one}{\mathbf1}
\newcommand{\cl}{\overline}
\newcommand{\loc}{\mathrm{loc}}
\newcommand{\conv}{\operatorname{conv}}
\newcommand{\diam}{\operatorname{diam}}
\newcommand{\avg}{\operatorname{avg}}

\DeclareMathOperator{\tr}{tr}
\DeclareMathOperator{\Ric}{Ric}
\DeclareMathOperator{\Vol}{Vol}
\DeclareMathOperator{\dist}{dist}
\DeclareMathOperator{\supp}{supp}
\DeclareMathOperator{\osc}{osc}

\newlist{proofsteps}{enumerate}{1}
\setlist[proofsteps]{beginpenalty=10000,label=\textbf{Step \arabic*.},ref=\arabic*,leftmargin=0pt,itemindent=3.6em,labelindent=0pt,labelwidth=3.1em,labelsep=.5em,listparindent=\parindent,itemsep=\medskipamount,parsep=0pt,topsep=\medskipamount}
\newcommand{\C}{\mathbb C}
\newcommand{\Q}{\mathbb Q}
\newcommand{\Z}{\mathbb Z}
\newcommand{\PP}{\mathbb P}
\newcommand{\cO}{\mathcal O}
\newcommand{\cI}{\mathcal I}
\newcommand{\W}{\mathcal W}
\newcommand{\cB}{\mathcal B}
\newcommand{\cE}{\mathcal E}
\newcommand{\cN}{\mathcal N}
\newcommand{\Ga}{\Gamma_0}
\newcommand{\cost}{\mathsf c}

\newcommand{\e}{\mathrm e}
\newcommand{\ii}{\sqrt{-1}}

\newcommand{\dc}{\mathrm d^c}
\newcommand{\dx}{\mathrm dx}

\DeclareMathOperator{\ord}{ord}
\DeclareMathOperator{\vol}{vol}
\DeclareMathOperator{\relint}{relint}
\DeclareMathOperator{\inter}{int}
\DeclareMathOperator{\Exc}{Exc}
\DeclareMathOperator{\divisor}{div}

\title[Complete Calabi--Yau metrics on divisor complements]{Complete Calabi--Yau metrics on complements of anticanonical divisors with ample components}
\author{Jiahuan Li}
\author{Yilu Liu}
\date{}

\begin{document}
\begin{abstract}
Let $X$ be a connected smooth projective Fano $n$-fold and let
$D\in|-K_X|$ be a reduced simple normal crossings divisor with
$m$ smooth ample irreducible components. Suppose first that $2\le m<n$.
For each meromorphic volume form $\Omega$ with divisor $-D$ and
each $c>0$, we construct a smooth proper function $P$ on $X\setminus D$
such that $\omega=\ii\partial\bar\partial P$ is a complete K\"ahler
metric satisfying $\omega^n=c\,(\ii)^{n^2}\Omega\wedge\overline\Omega$.
The metric is Ricci-flat and its geodesic balls have volume comparable
to $R^{2mn/(n+m)}$ for large radii $R$.
The components may lie on different rays of the ample cone.
For two ample components on a Fano surface we prove that the
complement admits no complete Ricci-flat Riemannian metric.
If $m>n$, then $m=n+1$ and the pair is projective space with its
coordinate boundary. The prescribed volume equation then has a
complete flat solution with ball growth of order $R^n$, the largest
possible order for nonnegative Ricci curvature on this complement.
\end{abstract}
\maketitle
\setcounter{tocdepth}{2}
\begingroup
\hypersetup{linkcolor=black}
\makeatletter
\def\l@section{\@tocline{1}{4pt}{1pc}{}{\bfseries}}
\def\l@subsection{\@tocline{2}{0pt}{2.4pc}{3pc}{}}
\makeatother
\tableofcontents
\endgroup

\section{Introduction}\label{intro:chapter}

\subsection{The Tian--Yau problem}
Let $X$ be a connected smooth projective Fano manifold of complex
dimension $n$ and let $D=\sum_{i=1}^m D_i\in|-K_X|$ be a reduced
divisor with distinct irreducible components $D_i$. Put $M=X\setminus D$.
Up to a nonzero constant there is a unique meromorphic volume form
$\Omega$ on $X$ with $\divisor\Omega=-D$. When $D$ has simple normal
crossings, the Tian--Yau problem asks whether $M$ admits a complete
K\"ahler metric whose volume form is a positive multiple of
$(\ii)^{n^2}\Omega\wedge\overline\Omega$.

For a smooth anticanonical divisor the construction of Tian and Yau
\cite[Theorem~4.2]{TY1} starts with the normal bundle of $D$.
See also \cite{TY2}. For two components the leading term of the
potential depends on the relative rates of approach to the two
divisors. Collins and Li \cite[Theorem~1.2]{CollinsLi} constructed
a complete Calabi--Yau metric for $n\ge3$ when the two components
meet transversely and their line bundles are positive powers of a
common ample line bundle. We allow the components to lie on different
rays of the ample cone.

\subsection{Main results}
We use the conventions
\[
  \dc=\frac{\ii}{2}(\bar\partial-\partial),\qquad
  \ddc=\ii\partial\bar\partial,\qquad
  d\mu=(\ii)^{n^2}\Omega\wedge\overline\Omega .
\]
\begin{theorem}\label{thm:main}
Suppose that $2\le m<n$, that $D$ has simple normal crossings and that
each $D_i$ is smooth and ample. For every $c>0$ there is a smooth proper
function $P\colon M\longrightarrow\R$, bounded from below, such that
$\omega=\ddc P$ is a complete K\"ahler metric and
\begin{equation}\label{eq:main}
                   \omega^n=c\,d\mu .
\end{equation}
For every $o\in M$,
\begin{equation}\label{eq:growth}
             \Vol_\omega B_\omega(o,R)\asymp R^{2mn/(m+n)}
                   \qquad (R\longrightarrow\infty).
\end{equation}
\end{theorem}

In particular the metric is exact and $\Ric(\omega)=0$.
There is no restriction on the linear relations among $[D_i]\in N^1(X)_\R$.
For $m=2$ this gives a complete metric on the complement of two
transverse ample divisors in dimension $n\ge3$, with volume growth
$R^{4n/(n+2)}$ even when their classes are linearly independent.

For instance one can take $m-1$ general divisors of bidegree $(1,1)$
and one of bidegree $(1,2)$ on $\PP^{m-1}\times\PP^m$.
The effective cone of $X$ alone misses a positive contribution to
the section count in this example. We compute it in
Section~\ref{sec:example}.

For two ample curves on a surface there is an obstruction to
completeness even without prescribing a potential.

\begin{theorem}\label{thm:tyend-free}
Suppose that $m=n=2$, that $D=D_1+D_2$ has simple normal crossings
and that both curves are smooth and ample.
\begin{enumerate}[label=\rm(\roman*)]
\item For every $c>0$, there is no complete K\"ahler metric on $M$
satisfying \eqref{eq:main}.
\item The underlying smooth manifold $M$ admits no complete Ricci-flat
Riemannian metric.
\end{enumerate}
\end{theorem}

When there are more components than the dimension, the equation
has a flat solution and the exponent in \eqref{eq:growth} changes.

\begin{theorem}\label{thm:tyend-torus}
Suppose that $m>n$, that $D$ has simple normal crossings and that
each $D_i$ is smooth and ample. Then $m=n+1$ and there is an
isomorphism of pairs
\begin{equation}\label{eq:tyend-pair}
 (X,D)\simeq\left(\PP^n,\ \sum_{i=0}^n\{Z_i=0\}\right).
\end{equation}
In particular $M\simeq(\C^*)^n$. For every $c>0$ there is a smooth
proper function $P$ on $M$, bounded from below, such that
$\omega=\ddc P$ is a complete flat K\"ahler metric satisfying
\eqref{eq:main}. For every $o\in M$,
\[
             \Vol_\omega B_\omega(o,R)\asymp R^n
                    \qquad (R\longrightarrow\infty).
\]
Every complete Riemannian metric $g$ on $M$ with $\Ric_g\ge0$
satisfies $\Vol_g B_g(o,R)=O_{g,o}(R^n)$.
\end{theorem}

The case $m=n\ge3$ remains open here. We describe the proof of
Theorem~\ref{thm:main} first. Its hypotheses are in force for the
rest of this introduction and in
Sections~\ref{sec:restriction}--\ref{sec:limit}.

\subsection{Slopes and the last restriction}
Let $Y=\bigcap_i D_i$, $k=n-m$, and $B_i=\bigcap_{j\ne i}D_j$.
Choose defining sections $s_i$ and put $x_i=-\log\|s_i\|^2$.
If $p$ denotes a slope of a convex function of $x$, the corresponding
class on $X$ is $L(p)=\sum p_iD_i$. For ample $L(p)$ the tangential
volume at $Y$ is $L(p)^k\cdot Y$. For general slopes one must remove
fixed divisors, and some $p_i$ may be negative. The relevant volume
is then the top intersection of the moving part on a model of $Y$.

In the proportional case $D_i\sim d_i A$ with $A$ ample, the
admissible slopes form the half-space $\sum_i d_i p_i\ge0$. In its
interior the density is
\[
             W(p)=(A^k\cdot Y)\Big(\sum_i d_i p_i\Big)^k.
\]
Indeed, on every positive dimensional stratum the restriction of
$L(p)$ is big precisely when $\sum_i d_i p_i>0$.
The change of variables $y_i=x_i/d_i$, $U(x)=\phi(y)$ gives
\[
 \det D_x^2U\, W(D_xU)
   =(A^k\cdot Y)\Big(\prod_i d_i^{-2}\Big)
     \det D_y^2\phi\Big(\sum_i\phi_{y_i}\Big)^k .
\]
Setting the right hand side equal to a positive constant gives
the equation of Collins, Tong and Yau \cite[\S2, (2.1)]{CTY}.
They reduce the equation to a simplex in \cite[\S2]{CTY} and
compute the homogeneous extension in \cite[Proposition~5.1]{CTY}. Collins, Firester and Tong
\cite[Introduction]{CFToblique} discuss transport between oblique
cones in connection with nonproportional ample divisors.

When the polarizations vary, one must first determine the domain
of the density. A section divided by
a product of defining sections gives a function on $M$. Its growth bound involves both the pole orders
and the order of vanishing of the numerator along $Y$.

Restriction to an intersection of at most $m-2$ components preserves the
cone of pseudoeffective parameters. The last restriction to $B_i$ may
enlarge it. We show that all such enlargements occur through the face
$\sum p_i=0$. In this case we pass to a birational model and use the map
defined by a general rational class in the face. Its general fibre
is $\PP^{m-1}$ with its coordinate hyperplanes. At the generic point
of $Y$, the pole exponents of the initial form of a horizontal
section of degree $q$, $\sum q_i=0$, and exact order $d$ along $Y$,
divided by $\mathbf s^q$, have support function
\[
                         q\cdot x-d\min_i x_i .
\]
Individual paths may exhibit cancellation when the minimum is tied,
even at the level of the comparison potential
(see Remark~\ref{rem:tie-example}).
The same section can be counted on any $B_i$, but all the inequalities
on its growth must hold simultaneously. This yields a second part of
the parameter cone and changes the pairing in the real Monge--Amp\`ere
problem. In particular it would give an incorrect count to select a
single minimizing index before imposing the growth constraint.

\subsection{The analytic construction}
The real potential is homogeneous of degree $h=1+m/n$.
We obtain it by varying a convex body in the positive orthant. The
weighted volume of its polar uses the preceding pairing. The contact
map is one-to-one, including at the common face, in coordinates adapted
to the two parts of the cone. In the original coordinates the potential
can have a corner when two depths attain the minimum. Consequently the
weak equation for a rescaled error requires an identification of traces
on those sets.

More precisely, the count in Proposition~\ref{prop:count} gives
a cone $\Gamma$ with a measure $\W(p)\dd p$. On the part coming
from $X$ the real equation in a smooth region has the form
\[
                 \det D^2 U(x)\,\W(DU(x))=\sigma ,
\]
where $\sigma$ is fixed by the residue of $\Omega$. If an additional
region is present, the corresponding equation holds in the variables
$y=Jx$ of \eqref{eq:J}. The two equations are imposed together by
the transport identity in Proposition~\ref{prop:transport}. The power
$h$ follows from $m(h-2)+k(h-1)=0$, since $\W$ has degree $k$.
A separate issue is to obtain a complex potential with this growth
without assuming second derivative estimates at the faces of the
orthant.

Finitely many linear systems give a comparison potential on $M$.
Their products across the common face give the inequalities needed
to identify the supremum in the interior of each cone. A global upper bound for Monge--Amp\`ere
mass follows from the dimension of spaces of functions with prescribed
growth. On a resolution we recover this mass, up to a lower order term,
by integrating in logarithmic coordinates. The signed error against
the solution of a Dirichlet problem is smaller than its estimate by
the supremum norm alone. The improvement comes from averaging on the
normal circles and integrating in the depth variables.

For the resulting comparison potential $B$ we obtain a solution
satisfying $|P-B|\le C(1+\sum_i x_i)^\beta$ for some $\beta<h$.
The main step is to identify the equation for limits of rescaled
errors. A weak solution in the open orthant alone would allow
uncontrolled flux through its faces. Proposition~\ref{prop:dense}
reduces the class of finite energy tests to functions of the contact
map. We vary the dual potential to realize these tests on $M$.
This gives the weak equation of Proposition~\ref{prop:weak} up to
the coordinate faces.

The resulting linear equation has a discrete angular spectrum. On each
large domain we vary the volume form in an outer annulus, using one
parameter for each mode of degree less than a fixed number slightly
below $h$. A degree argument controls these modes simultaneously on
all smaller scales. The annuli escape every compact set. This gives
\eqref{eq:main} in the limit, while a gradient bound for the square
root of the potential gives completeness.

\subsection{Organization of the paper}
Section~\ref{sec:restriction} determines the cone of slopes and
counts regular functions of prescribed growth. In
Section~\ref{sec:transport} we solve the homogeneous transport
problem and construct the comparison potential.
Section~\ref{sec:dirichlet} gives estimates on bounded domains and
compactness for the rescaled errors. In Section~\ref{sec:limit}
we identify their limiting equation, choose the perturbation and
complete the proof of Theorem~\ref{thm:main}.

Section~\ref{sec:tyend-cases} gives a direct proof of
Theorem~\ref{thm:tyend-free}(i) using a parallel two-form, proves
Theorem~\ref{thm:tyend-torus} and examines the role of individual
ampleness in Section~\ref{sec:tyend-general}. Appendix~\ref{sec:tyend-free} proves
Theorem~\ref{thm:tyend-free}(ii) using a period of a closed one-form
and estimates of Ozuch \cite{TYEndOzuch} and Li and Zhang
\cite{TYEndLiZhang}. Both surface arguments are independent of
Theorem~\ref{thm:main}.

\section{Linear systems and growth of regular functions}\label{sec:restriction}

We first determine the slopes that occur upon restriction to the
strata of $D$. The last restriction can introduce new slopes.
Proposition~\ref{prop:integer} identifies the sections responsible
for them, and Proposition~\ref{prop:count} computes their contribution
to the dimension of the growth spaces.

\subsection{Moving parts on the strata}\label{sec:strata}
For $I\subset\{1,\dots,m\}$ write $X_I=\bigcap_{i\in I}D_i$,
$X_\varnothing=X$. Successive ample sections in dimension at least two
are nonempty and connected, hence the $X_I$ are smooth and irreducible.
Adjunction gives $K_Y\sim0$ and
$-K_{X_I}\sim\sum_{j\notin I}D_j|_{X_I}$, ample for $X_I\ne Y$.
We shall use the inverse images in $\R^m$ of the pseudoeffective cones,
\[
 \Gamma(Z)=\{p:L(p)|_Z\ \text{is pseudoeffective}\},\quad
 \Ga=\Gamma(X),\quad \Gamma_i=\Gamma(B_i),\quad
 \ell(p)=\one\cdot p,\quad u=\one/m .
\]
Here $\one=(1,\ldots,1)$, and $e_i$ are the coordinate vectors.
The interior of each such cone consists of the big parameters, since
the span contains an ample class. In particular $e_i$ is an interior point
for every $i$. On a smooth Fano variety a numerically trivial line bundle
$N$ is trivial. Indeed Kodaira vanishing for $N$ and Riemann--Roch give
$h^0(N)=\chi(\cO)=1$, and an effective numerically trivial divisor is zero.

Every $Z=X_I\ne Y$ is a Mori dream space by
\cite[Corollary~1.3.1]{BCHM}. We use the chamber decomposition of
\cite[Propositions~2.8 and 2.13]{Okawa} in the full divisor space
before taking inverse images. There are finitely many closed rational
polyhedral chambers. Each has a birational contraction
$\varphi\colon Z\dashrightarrow Z'$ to a normal projective
$\Q$-factorial variety. On the normalized graph
$Z\xleftarrow{a}\mathcal G\xrightarrow{b}Z'$ a rational divisor $A$
in the chamber satisfies
\begin{equation}\label{eq:fixed}
             a^*A=b^*A'+F_A,\quad A'=\varphi_* A
             \ \text{semiample},\quad F_A\ge0,\quad b_*F_A=0.
\end{equation}
Indeed a small modification preserves rational sections in codimension
one. On the ensuing morphism the chamber decomposition writes the
divisor as a pullback plus an effective exceptional divisor. For
divisible $l$ the projection formula and normality therefore identify
the two complete systems as spaces of rational sections. For any
prime $E$ on $\mathcal G$, choose a member of $|lA'|$ avoiding the
generic point of $b(E)$. Its corresponding effective divisor on $Z$
pulls back with coefficient $l\ord_E F_A$ at $E$. This gives the
asserted sign, including on the faces. At a nonexceptional prime
the two orders agree since the contraction extracts no divisors.
The differences in \eqref{eq:fixed} are linear on the chamber. The
equality of section spaces gives $\vol_Z(A)=(A')^{\dim Z}$.

\begin{lemma}\label{lem:restriction}
Let $Z=X_I$ have dimension $a_0$ and $r=m-|I|\ge2$ remaining components
$A_j=D_j|_Z$, $j\notin I$. Write $\Delta_j=\varphi_*A_j$.
The image of the exceptional locus of $b$ has codimension at least three.
For $A$ as in \eqref{eq:fixed},
\begin{equation}\label{eq:volrest}
              \vol_{A_j}(A|_{A_j})=(A')^{a_0-1}\cdot\Delta_j .
\end{equation}
For $l$ sufficiently divisible the sums of squared norms of a basis
of $H^0(Z,lA)$ restricted to $A_j$ and of a basis of
$H^0(A_j,lA|_{A_j})$ are comparable on $A_j$.
\end{lemma}
\begin{proof}
An ample prime cannot be contracted. Otherwise every member of a high
multiple would push forward to an effective divisor linearly equivalent
to zero. A general member contains none of the finitely many contracted
primes. For each $j$ put
\[
                 R_j=b^*\Delta_j-a^*A_j .
\]
For a prime $E$ on the graph, take $G\in|lA_j|$ avoiding the generic
point of $a(E)$. Using the same rational function on both sides gives
$l\ord_E R_j=\ord_E b^*(\varphi_*G)\ge0$ for divisible $l$.
Thus $R_j$ is effective and $b$-exceptional. Every curve contracted by $b$
has negative intersection with $R_j$, since $(a,b)$ is finite onto
the graph. It lies in every $\supp R_j$.

Take the rational top form on $Z$ obtained by residue, with divisor
$-\sum A_j$. The log discrepancies of a divisorial valuation $E$ satisfy
\begin{equation}\label{eq:discr}
        A_{Z'}(E)= A_Z(E)+\sum_j\ord_E R_j .
\end{equation}
If $E$ is exceptional over $Z'$ and has centre of codimension at least
two on $Z$, then $A_Z(E)\ge2$ by smoothness. Otherwise $E$ is
the valuation of a prime on $Z$. Its strict transform on the graph
is a $b$-exceptional prime, covered at a general point by curves
contracted by $b$. It is therefore a component of each $R_j$, and
$A_{Z'}(E)>A_Z(E)=1$. Thus $Z'$ is terminal, hence smooth in
codimension two \cite[Corollary~5.18]{KM}. Over a general point of a codimension two
component of the bad image, blow up that component in $Z'$. The
exceptional valuation has log discrepancy two. Its centre on the graph
lies in every $\supp R_j$ since each point of a positive dimensional
connected projective fibre lies on a contracted curve. The $R_j$ are
integral Cartier there, contradicting $2\ge1+r$ in \eqref{eq:discr}.
This argument uses only that $\Delta_j$ are individually $\Q$-Cartier
and that the map extracts no divisors.

Let $\widetilde A_j$ be the normalization of the strict transform and
$\overline\Delta_j$ the normalization of $\Delta_j$. The restriction
of $F_A$ to $\widetilde A_j$ is effective and exceptional over
$\overline\Delta_j$ by the codimension just proved. Let
$\widetilde a,\widetilde b$ be the induced proper birational maps from
$\widetilde A_j$ to $A_j,\overline\Delta_j$. For sufficiently divisible $l$,
\[
 \widetilde a^*(lA|_{A_j})=
 \widetilde b^*(lA'|_{\overline\Delta_j})+lF_A|_{\widetilde A_j}.
\]
Dividing a section on the left by the canonical section of the last
term gives a rational section on $\overline\Delta_j$ regular outside
a set of codimension at least two. It extends by normality. Conversely,
pullback followed by multiplication by that canonical section gives
a section descending to $A_j$, since $\widetilde a_*\cO=\cO_{A_j}$.
Thus
\[
 H^0(A_j,lA|_{A_j})\simeq
 H^0(\overline\Delta_j,lA'|_{\overline\Delta_j}).
\]
Taking leading coefficients and applying the projection formula proves
\eqref{eq:volrest}. On division by the same fixed section, the two
systems in the lemma pull back to base point free systems, one by
restriction of $|lA'|$ and the other by the displayed isomorphism.
Their norm sums have bounded ratio in both directions by compactness.
Multiplying back and using surjectivity gives the inequalities on $A_j$.
\end{proof}

If $r\ge3$, a rational boundary class has semiample image of dimension
at most $a_0-2$. Otherwise a general fibre $F$ would be a smooth curve
in the smooth locus. Each $\Delta_j$ is big (push forward a moving
very ample subsystem) and has positive integral degree on $F$. Thus
$2-2g(F)=\sum_j\Delta_j\cdot F\ge r$. By \eqref{eq:volrest} and
continuity, every boundary class restricts to a non-big class.
Pseudoeffective classes restrict to pseudoeffective ones by
\eqref{eq:fixed}, since the fixed part does not contain the strict
transform of $A_j$. A segment from an ample class to an exterior class
whose restriction is pseudoeffective would contradict the assertion
on the boundary. Consequently
\begin{equation}\label{eq:cones}
   \Gamma(X_I)=\Ga\quad (|I|\le m-2),\qquad \Ga\subset\Gamma_i .
\end{equation}
When $m=2$ the equality concerns only $X_\varnothing=X$.
In that case the inclusions follow directly from
Lemma~\ref{lem:restriction} on $X$ with $r=2$, since $B_1=D_2$
and $B_2=D_1$.

\subsection{The common density}
Extend $S_i(p)=\vol_{B_i}(L(p)|_{B_i})$ by zero off $\Gamma_i$ and put
\begin{equation}\label{eq:Wi}
      W_i(p)=\frac{\partial_i S_i(p)}{k+1}\quad(p\in\inter\Gamma_i).
\end{equation}
In a chamber $W_i$ is the $k$-fold intersection of the moving class
on the strict transform of $Y\subset B_i$. Indeed differentiating the
top intersection pairs it with the pushforward of $Y$. No fixed prime
contains $Y$ since $Y$ is ample in $B_i$. On common faces the moving
parts on a common resolution agree by equality of the complete systems
in divisible degrees. Thus $W_i$ extends continuously to the cone and
is homogeneous piecewise polynomial of degree $k$. The same argument
applies on a parameter space contained in chamber walls, by differentiating
along segments in closed chambers.

For rational big $A$ on $B_i$ subtract a small rational multiple of a
very ample class. A divisible multiple of the remainder has a section
nonzero at the generic point of $Y$. The moving system thus contains a
very ample subsystem multiplied by a fixed section, and $W_i>0$ there.
For two big rational classes the moving part of their sum dominates
the sum of their moving parts, by multiplication of sections. The
difference is effective and does not contain the strict transform of $Y$.
On that transform, intersecting with nef classes and using the
Khovanskii--Teissier inequality gives concavity of $W_i^{1/k}$.
Indeed for ample $A,B$ on a smooth $k$-fold, the Hodge index theorem on
complete intersection surfaces gives $s_j^2\ge s_{j-1}s_{j+1}$ for
$s_j=A^jB^{k-j}$. Expand $(A+B)^k$ using
$s_j\ge s_0^{1-j/k}s_k^{j/k}$ and pass to nef limits. For $k=1$ use
additivity. Continuity and concavity now give positivity throughout
the interior.

Applying the norm comparison in Lemma~\ref{lem:restriction} down to
$B_i$ and then restricting to $Y$ identifies the moving class of the
ambient system on $Y$. In fact the comparable sums have equal orders
at every prime on a common resolution of $Y$. The ambient system has
a section nonzero at the generic point of $Y$ by the same argument.
Consequently
\begin{equation}\label{eq:common}
          W_i|_{\Ga}=W_j|_{\Ga}=:W,\qquad
          W(p)=\big(\text{moving class of } L(p)\text{ on }Y\big)^k .
\end{equation}
This comparison also holds for restrictions of arbitrary rational
pseudoeffective classes on $X$ in divisible degrees.

\begin{lemma}\label{lem:face}
If $\Gamma_i\ne\Ga$ then $\Ga\subset\{\ell\ge0\}$,
$\mathcal F=\Ga\cap\{\ell=0\}$ is a facet, and
$\Gamma_i\setminus\Ga\subset\{\ell<0\}$.
\end{lemma}
\begin{proof}
Join an exterior point in $\inter\Gamma_i$ to a general interior point
of $\Ga$. The first exit lies in the relative interior of a facet and
in $\inter\Gamma_i$. Take a rational point $p_*$ there. For each
$j\ne i$ consider $Z=\bigcap_{l\ne i,j}D_l$. By \eqref{eq:cones} and
\eqref{eq:volrest} the semiample image on a model of $Z$ has dimension
$k+1$, since $L(p_*)|_{B_i}$ is big and $L(p_*)|_Z$ is not.
The two remaining divisors have degree one on its general fibre curve,
by adjunction. Intersection of the pushforward of $L(p)|_Z$ with this
curve is nonnegative on $\Ga$, vanishes at $p_*$ and takes value one
on $e_i,e_j$. For $m=2$ we have $Z=X$ and these two values already
determine the form $\ell$. For $m>2$ the supporting forms obtained
by varying $j$ are proportional and agree on $e_i$, so again the
common form is $\ell$. Thus the original
exterior point has negative sum. For an exterior point on
$\partial\Gamma_i$ add a small positive multiple of $\one$ first.
\end{proof}

\subsection{The contraction along the common face}\label{sec:additional}
Suppose that $\Gamma_i\ne\Ga$ for some $i$. We keep this assumption
through the calculation of the additional slopes in
\eqref{eq:negativecone}. By convexity and the proof of
Lemma~\ref{lem:face}, $\relint\mathcal F\subset\inter\Gamma_i$.
We need a single description of the linear systems on both sides
of $\mathcal F$.
Consider any chamber model $X\dashrightarrow Z$, with graph projections
$a,b$ and boundary divisors $\Delta_i$. We claim that it is an
isomorphism at the generic point of every stratum and
\begin{equation}\label{eq:bad}
  \bigcap_{j\in I}\supp\Delta_j=\cl{\varphi(X_I)},\qquad
              \dim b(\Exc b)\le k-1 .
\end{equation}
Choose a general very ample divisor $H$ on $Z$ and add to its strict
transform all the primes contracted on $X$, once each, to get $A_0$.
Then $F_0=a^*A_0-b^*H$ is effective and $b$-exceptional. Indeed $H$
contains none of the finitely many exceptional images. It is the full
fixed part on the graph by normality. Every $a$-contracted curve lies
in $\supp F_0$ since $-F_0$ is $a$-ample. A $b$-exceptional
prime dominating a divisor on $X$ occurs in $F_0$ by construction.
Any other $b$-exceptional prime is covered by $a$-contracted curves
and hence also occurs in $F_0$. Since $R_j$ is $b$-exceptional,
every $b$-contracted curve is therefore contained in $\supp F_0$.
By the assertion following \eqref{eq:common}, some section of a
divisible multiple of $A_0$ is nonzero at the generic point of $Y$.
Its pullback vanishes along the corresponding multiple of $F_0$.
Thus the inverse image of that generic point misses $\supp F_0$,
as does the inverse image of the generic point of each $X_I$.
Connectedness of the fibres and normality give the claimed local
isomorphisms.

For the intersection assertion restrict first to the normalization of
$\Delta_j$. Its complement of the common isomorphism locus has
codimension at least two by Lemma~\ref{lem:restriction}. Here one
can take the isomorphism locus on the target to be the complement of
$b(\Exc b)$. Indeed every $a$-exceptional curve lies in the union of
$a$-exceptional primes, as follows by intersecting it with
$a^*a_*G-G$ for a general very ample divisor $G$ on the graph.
This difference is effective and exceptional since $X$ is smooth, and
has negative degree on the curve. No prime is extracted by $\varphi$.
Consequently the induced map to the normalization of $\Delta_j$
extracts no primes. The restriction of a Cartier multiple of any
$\Delta_l$, $l\ne j$, is Cartier there. Off the bad image it is the
same multiple of the reduced image of $D_j\cap D_l$. The complement
has codimension at least two, so this determines the divisor and in
particular proves that the reduced image is $\Q$-Cartier. Taking
residues on the same open set identifies the canonical divisor with
minus the sum of these reduced images. Both sides are Weil divisors
on a normal variety, so the identity holds everywhere. This gives
exactly the hypotheses used in \eqref{eq:discr} for the induced map
from the smooth stratum, even without $\Q$-factoriality of the
normalization. As long as at least two components remain the new
bad image again has codimension at least three. At every step the
support of each restricted Cartier multiple is the full inverse
image of the intersection under the finite surjective normalization.
Induction therefore gives the intersection assertion in
\eqref{eq:bad}. Every $b$-contracted curve lies in the support
of each $R_j$, so its image belongs to every $\Delta_j$.
The bad image misses the generic point of the deepest intersection. This gives
the dimension bound. For $m=2$ the first restriction already gives
the intersection assertion, and the dimension bound is exactly
$\dim b(\Exc b)\le n-3=k-1$ from Lemma~\ref{lem:restriction}.

Take a rational $q_*$ in the relative interior of a full dimensional
cell of the chamber subdivision of $\mathcal F$. On the corresponding
model write $L'(p)=\sum p_j\Delta_j$. Let $f\colon Z\to T$ be the
semiample map with connected fibres defined by $L'(q_*)$, with $T$
normal. For rational $q\in\ker\ell$,
\begin{equation}\label{eq:descent}
               L'(q)\sim_\Q f^*H(q),\qquad H(q_*)\ \text{ample}.
\end{equation}
Indeed $q_*\pm\delta q$ lie in the same closed chamber for small
rational $\delta$. The two nef transforms are zero on every contracted
curve since their sum is. Their semiample maps are constant on the
connected fibres, so descend. Take differences and choose a rational
basis. On the closure of the cell $H(q)$ is semiample.

Write $\bar B_i$ for the normalization of $\cl{\varphi(B_i)}$.
In restricting the graph to $B_i$ the fixed part remains exceptional
by \eqref{eq:bad}. Thus in divisible degrees
\begin{equation}\label{eq:Bdes}
 H^0(B_i,L(Nq_*)|_{B_i})=H^0(\bar B_i,N(f|_{\bar B_i})^*H(q_*)).
\end{equation}
For the index $i$ with $\Gamma_i\ne\Ga$ we have $q_*\in\inter\Gamma_i$.
Thus the left hand side of \eqref{eq:Bdes} grows in dimension
as a positive constant times $N^{k+1}$. The right hand side has
growth exponent $\dim f(\bar B_i)$, by the projection formula applied
to $(f|_{\bar B_i})_*\cO_{\bar B_i}$. Thus $\dim T\ge k+1$, and
$\dim T<n$ because $q_*$ is on the boundary of $\Ga$. By
\eqref{eq:bad} a general fibre $F$ misses the bad image. It is
smooth of dimension $1\le s\le m-1$ and lies in the common isomorphism
locus. Each $\Delta_j|_F$ is therefore ample by restriction of $D_j$.
Taking $q=e_i-e_j$ in \eqref{eq:descent} gives numerical equivalence.
The normal bundle of the smooth general fibre is trivial. Hence
$-K_F\sim\sum_j\Delta_j|_F$ is ample by adjunction. As on the Fano
strata in Section~\ref{sec:strata}, numerical triviality implies
triviality of a line bundle on $F$. Thus $\Delta_j|_F\sim A$ for
all $j$ and $-K_F\sim mA$. For $1\le l\le m-1$ we have
$-lA\sim K_F+(m-l)A$, so Kodaira vanishing and anti-ampleness
give $\chi(F,-lA)=0$. The polynomial $\chi(F,tA)$ has degree
$s\le m-1$, has these $m-1$ distinct roots and takes the value one
at zero. Hence $s=m-1$, $\chi(F,tA)=\binom{t+m-1}{m-1}$ and $A^s=1$.
The $m$ sections have no common zero on $F$ by \eqref{eq:bad}. The
resulting morphism to $\PP^{m-1}$ is finite of degree one, hence an
isomorphism. We have proved
\begin{equation}\label{eq:fibre}
 \dim T=k+1,\quad (F,\Delta_j|_F)=(\PP^{m-1},\{S_j=0\}),\quad
                         \bar B_j\longrightarrow T\ \text{birational}.
\end{equation}
These coordinates exist over $K=\C(T)$ as well. The differences of
the bundles become trivial over $\bar K$, so by base change a nonzero
section over $K$ trivializes each difference.

By \eqref{eq:common}, $W(q_*)>0$ and the image of $Y$ is a prime
$C_T$ on $T$. Each $\bar B_j\to T$ is an isomorphism at its generic
point and $\Delta_j|_{\bar B_j}$ equals the strict image of $Y$.
Thus for a local parameter $t_C$ of $C_T$,
\begin{equation}\label{eq:linear}
 f^*t_C=\sum_j\alpha_j s_j\pmod{\cI_Y^2},
                  \qquad \alpha_j\ne0\quad\text{in }\C(Y)
\end{equation}
in local frames, since restriction to each $B_j$ gives order one.

\subsection{Integral degrees and multiplication}
Write $\mathbf s^q=\prod s_j^{q_j}$, allowing negative powers. For integral
$q\in\ker\ell$ and $d\in\Z_{\ge0}$ set
$\mathcal D(q,d)=H^0(X,L(q)\otimes\cI_Y^d)$.
\begin{proposition}\label{prop:integer}
For every $i$ the map
\begin{equation}\label{eq:integer}
 \mathcal D(q,d)\longrightarrow H^0(B_i,L(q-de_i)|_{B_i}),
             \qquad h_0\longmapsto h_0|_{B_i}/s_i^d
\end{equation}
is an isomorphism. On the open torus of the generic fibre in
\eqref{eq:fibre}, any regular algebraic function on $M$ of order at
least zero along $Y$ is a sum of characters whose individual terms
extend to $M$ as $h_q/\mathbf s^q$ with $h_q\in H^0(X,L(q))$, $q\in\mathcal F$.
The order here is the order of the exceptional divisor of the blowup
along $Y$.
\end{proposition}
\begin{proof}
For a regular section, order at least $d$ at the generic point of
$Y$ implies membership in $\cI_Y^d$ along all of $Y$. Indeed the
successive classes for $0\le j<d$ lie, after the appropriate line
bundle twist, in $\cI_Y^j/\cI_Y^{j+1}\simeq
\operatorname{Sym}^j N_{Y/X}^*$. Each of these bundles is locally
free on the integral variety $Y$, so a generically zero class is
zero. Induction proves the assertion.
If $q\notin\mathcal F$, the left side of \eqref{eq:integer} vanishes
by the definition of $\Ga$. Multiplying a nonzero section on the right by
$s_i^d$ would give $q\in\Gamma_i\cap\ker\ell=\mathcal F$.
Thus it suffices to treat $q\in\mathcal F$.
Choose a closed cell containing $q$ as above. The difference on its
graph for $q-de_i$ is $F_{L(q)}+dR_i$, effective and exceptional
even when $q-de_i$ lies outside $\Ga$. Restricting as in \eqref{eq:Bdes}
gives, for sufficiently divisible $N$,
\begin{align*}
 H^0(B_i,L(Nq-Nde_i)|_{B_i})
 &=H^0(\bar B_i,Nf^*H(q)-Nd\,\bar Y)\\
 &=\{v\in H^0(T,NH(q)):\ord_{C_T}v\ge Nd\}
   =\mathcal D(Nq,Nd).
\end{align*}
Here $\bar Y$ denotes the strict image, the second equality uses
normality, and the last uses \eqref{eq:linear} and the fixed part,
a unit at the generic point of $Y$. These identifications give
precisely restriction followed by division as in \eqref{eq:integer}.

Fix now one generic fibre, independent of $q$. Evaluation at its
$i$-th coordinate point identifies the sections of the trivial
$L(q)|_{F_K}$ with the fibre of this bundle there. Given a section
$v$ on $B_i$ for $d=0$, invert this evaluation on its generic value,
obtaining a rational section $h$ on $X$. The preceding paragraph
applied on a cell containing $q$ lifts $v^N$ to a global section.
Restrict this lift to the fixed generic fibre, which lies in the
isomorphism locus of its own model. Its restriction and $h^N$ are
sections of the same trivial line bundle there, and agree at the
$i$-th coordinate point. Thus they agree in the function field of
$X$. At every prime $E$ of $X$ this gives $N\ord_E h\ge0$.
Normality proves regularity, and the same evaluation gives injectivity.

Let $h$ be a nonzero rational section of horizontal degree which,
in a regular trivialization on the entire generic projective fibre,
is constant there. Near the generic point of $Y$ it has the form
$(f^*t_C)^b$ times a unit for some $b\in\Z$. Indeed, by
\eqref{eq:descent}, in a divisible degree $N$ the section $h^N$
in the descended bundle comes from the function field of the base.
The change on the graph is a unit at the generic point of $Y$.
If the rational section downstairs has order $l$ at $C_T$, its
pullback is $(f^*t_C)^l$ times a unit there. By \eqref{eq:linear},
$f^*t_C$ has order one in the regular local ring at $Y$, so
$l=N\ord_Y h$. Here the order is computed on the blowup of $Y$.
Put $b=l/N$. The quotient $h/(f^*t_C)^b$ and its inverse have
regular $N$-th powers in a local frame and are units by normality.
In particular the
order is unchanged on restriction to $B_i$. Lifting $s_i^dv$ proves
\eqref{eq:integer} for $d>0$.

For the last assertion expand the given function in Laurent characters
over $K$, obtaining nonzero rational numerators $h_q$ of horizontal degree
for the characters present. The zero function needs no terms.
Write $b_q$ for the integers just found. At the smallest $b=\min b_q$
the initial form is
\[
      \Big(\sum\alpha_j s_j\Big)^b
               \sum_{b_q=b} u_q \mathbf s^{-q},\qquad u_q\in\C(Y)^* .
\]
It is nonzero by independence of Laurent monomials, also after clearing
denominators when $b<0$. Thus $b\ge0$. Choose the largest $q$ in
lexicographic order on the indices other than $i$. Take leading
coefficients in that order along the corresponding strata. At each
stage the stratum dominates $T$, and its generic fibre is the coordinate
subspace left by the preceding restrictions. Terms of maximal pole
order in the next coordinate have distinct remaining Laurent characters
after that coordinate is removed, since the exponents have sum zero.
Their sum is nonzero on the generic fibre. Multiplication by the
corresponding power of $s_j$ followed by restriction therefore
extracts precisely these terms. For a negative power this divides
out a common zero. At every stage the section so obtained is regular
off the remaining boundary by the divisorial criterion for regularity.
After the last restriction and multiplication by $s_i^{q_i}$ we
obtain $h_q|_{B_i}$, regular on $B_i\setminus Y$ and at the generic
point of $Y$ by $b_q\ge0$. It extends on the smooth $B_i$. By
\eqref{eq:integer} with $d=0$ it has a global lift, which equals
$h_q$ by evaluation on the fixed fibre. Subtract the term and repeat.
\end{proof}

In particular, if $\ell(p)=d>0$, $h_+\in H^0(X,L(p))$ and
$h_-\in\mathcal D(q,d)$, then
\begin{equation}\label{eq:crossproduct}
 \frac{h_+h_-}{\mathbf s^{p+q}}=\sum_{\nu}\frac{h_{p+q-\nu}}{\mathbf s^{p+q-\nu}},
 \qquad \nu\in\Z_{\ge0}^m,\quad \ell(\nu)=d,\quad p+q-\nu\in\mathcal F .
\end{equation}
Indeed the first numerator on the fibre is a homogeneous polynomial
of degree $d$ and the second is constant.

\subsection{The cone and the pairing}
By \eqref{eq:fibre} and \eqref{eq:Bdes} all $\Gamma_j$ enlarge if
one does. For $d\ge0$, $\ell(q)=0$, membership of $q-de_i$ in
$\Gamma_i$ is independent of $i$ by \eqref{eq:integer}, first for
rational data using divisible degrees, then by polyhedrality. Put
\begin{equation}\label{eq:negativecone}
 \begin{split}
 \cN&=\{(q,d):\ell(q)=0,\ d\ge0,\ q-de_i\in\Gamma_i\},\\
 S_-(q,d)&=S_i(q-de_i),\qquad
 W_-(q,d)=-\partial_d S_-(q,d)/(k+1)=W_i(q-de_i).
 \end{split}
\end{equation}
The equality of the volumes follows from \eqref{eq:integer} for
rational parameters and then by continuity. The derivative in
\eqref{eq:negativecone} is taken in the interior. At an endpoint
we use the continuous extension of $W_i$ from $\inter\Gamma_i$.
In particular $W_-(q,0)=W(q)$. The upper endpoint in $d$ is finite
by ampleness and the volume there vanishes. If $d>0$ then
$q\in\relint\mathcal F$ by adding $de_i$.

Define $\Gamma=\Ga\cup\{q-du:(q,d)\in\cN\}$ and let $\W$ equal $W$
on $\Ga$ and $W_-(q,d)$ at $q-du$. Set $C=[0,\infty)^m$ and
\begin{equation}\label{eq:pairing}
 \cost(p,x)=p\cdot x+(-\ell(p))_+(u\cdot x-\min_i x_i).
\end{equation}
If no cone enlarges, throughout the sequel we take $\Gamma=\Ga$,
$\W=W$ and $\cost(p,x)=p\cdot x$ for all $p$, regardless of the
sign of $\ell(p)$. Statements about the second region and the common
face are then omitted.

Both $\Gamma$ and the cone obtained with any $e=\sum\lambda_i e_i$
in place of $u$, $\lambda_i\ge0$, $\sum\lambda_i=1$, are convex,
with concave $k$-th root of the corresponding density. Indeed for
$e=e_i$ these are $\Gamma_i,W_i$. To test a segment from $p\in\Ga$
to $q-de$, form the segments to $q-de_i$ with the same interpolation
parameter. Their sums of coordinates agree. On the original side take
their weighted average in $\Ga$ and apply concavity there. On the
other side write the points $q'_i-d'e_i$, average in $\cN$, and apply
concavity of $W_-^{1/k}$. The determinant from $(q_1,\ldots,q_{m-1},d)$
to $q-de$ has absolute value one.

\subsection{Counting functions of prescribed growth}\label{sec:count}

Fix smooth positive metrics on $\cO(D_i)$, scaled so $x_i\ge1$,
and put $\tau=\sum x_i$. Let $r$ be convex, Lipschitz and homogeneous
of degree one on $C$, with $r(x)\asymp|x|$. Write
\[
 \cB_r=\{p\in\Gamma:\cost(p,x)\le r(x)\ \forall x\in C\},\quad
 \mathcal P_s=\{F\in\cO_{\rm alg}(M): |F|^2\le C_F\e^{s r(x)}\}.
\]
Fix a nonzero supporting linear form of $\Ga$. Its coefficients
are strictly positive since every $e_i$ is interior. Nonnegativity
of this form bounds every coordinate from below once the others
are bounded above. Thus $\Ga$ meets each such box in a bounded set. On the added side the inequalities at $e_j$ bound every
$q_j$ above and $\ell(q)=0$ bounds them below. This also bounds $d$.

\begin{proposition}\label{prop:count}
For every such $r$,
\begin{equation}\label{eq:count}
       \lim_{s\to\infty}s^{-n}\dim\mathcal P_s
                   =\frac1{k!}\int_{\cB_r}\W(p)\dd p .
\end{equation}
\end{proposition}
\begin{proof}
Write $\Box_a=\{p:p_j\le a_j\}$ with $a_j$ positive integers.
First we compute
\begin{equation}\label{eq:box}
 \frac{L(a)^n}{n!}=\frac1{k!}
 \left(\int_{\Ga\cap\Box_a}W\dd p+
 \int_{\cN,\ q\in\Box_a}W_-(q,d)\dd q'\dd d\right),
           \qquad q'=(q_1,\ldots,q_{m-1}).
\end{equation}
The second integral is understood as zero in the one-cone case.
For $V_I=\vol_{X_I}(L(p)|_{X_I})/(n-|I|)!$, differentiation in a
closed chamber gives $\partial_j V_I=V_{I\cup\{j\}}$ inside $\Ga$
for $j\notin I$, $|I|\le m-2$, by \eqref{eq:volrest}.
On exterior intervals the derivative is zero. Integrating successively
from $-\infty$ to $a_j$ for $j=1,\ldots,m-1$ and using
\eqref{eq:cones} gives
\[
 V_\varnothing(a)=\int_{p'\le a'}
  \mathbf1_{\inter\Ga}(p',a_m)\frac{S_m(p',a_m)}{(k+1)!}\dd p' .
\]
These are integrations of continuous piecewise polynomials. At the
lower endpoint of the remaining line the value of $S_m$ is zero
unless that endpoint is on $\mathcal F$, by Lemma~\ref{lem:face}.
Integration of \eqref{eq:Wi} gives the first term of \eqref{eq:box}.
At $q\in\mathcal F$ the endpoint value divided by $(k+1)!$ equals
$\int_{(q,d)\in\cN} W_-(q,d)\dd d/k!$ by \eqref{eq:negativecone}.
Here $q'=p'$ and the endpoint belongs to the box exactly when $q\le a$.
This proves \eqref{eq:box}.

Take integral $s$ and $a_j>r(e_j)$. Pole orders at generic points of
$D_j$ put $\mathcal P_s$ in $H^0(X,L(sa))/\mathbf s^{sa}$, where the denominator
denotes the product of defining sections. In the original cone use
$h_0/\mathbf s^p$, $p\in\Z^m\cap s\Box_a$, with numerators lifting a basis of
the image $E(p)$ of restriction to $Y$. If the cone enlarges keep
only $\ell(p)>0$ here. On the added side use, for each integral
$q\in s\Box_a$ of sum zero and $d>0$, a basis of
$\mathcal D(q,d)/\mathcal D(q,d+1)$ lifted and divided by $\mathbf s^q$.
Fix local frames at the generic point of $Y$. For fixed $q,d$ the
degree $d$ term of a numerator is
$u_q(\sum_i\alpha_i s_i)^d$ with $u_q\in\C(Y)$ by
\eqref{eq:linear} and Proposition~\ref{prop:integer}. The map to
$u_q$ is $\C$-linear and has kernel $\mathcal D(q,d+1)$.
Indeed $\cI_Y^d/\cI_Y^{d+1}$ is locally free on the integral
variety $Y$, so a section of this quotient vanishing generically
vanishes everywhere. Thus the coefficients of a lifted basis
are independent over $\C$. At each total order combine terms
of the same degree $q$ before comparing distinct Laurent monomials.
In the original region these have distinct exponents $-p$.
In the added region the Newton polytope in pole coordinates of
a nonempty leading sum is precisely
coordinates at that order is precisely
\begin{equation}\label{eq:newton}
       \conv\{q:u_q\ne0\}+\conv\{-de_i:1\le i\le m\}.
\end{equation}
Indeed a general linear functional exposes a unique summand from
each set, with nonzero product coefficient. This also shows that
the largest total pole order in a nontrivial combination cannot
cancel, proving independence.

Fix a rational $p\in\inter\Ga$ and choose a sufficiently divisible
$N$ so that \eqref{eq:fixed} and \eqref{eq:common} apply to $NL(p)$.
Let $\phi_N$ be the rational map of $Y$ given by the full image
$E(Np)$. To see that it is birational onto its image, choose a
very ample divisor $H$ on $X$ and a small rational $\delta>0$ with
$L(p)-\delta H$ big. Increasing $N$ if necessary, take a section
$s$ of $N(L(p)-\delta H)$ nonzero at the generic point of $Y$,
as in \eqref{eq:common}. On $\{s\ne0\}\cap Y$ the subsystem
$sH^0(X,N\delta H)|_Y$ separates points and gives the inverse to
$\phi_N$ on its image by linear projection and the very ample embedding.

On a resolution of the base ideal of $E(Np)$ let $M_N$ denote the
moving divisor of this full image. It is the pullback of the hyperplane
class under the resolved $\phi_N$, so \eqref{eq:common} gives
\[
                \deg\cl{\phi_N(Y)}=M_N^k=N^k W(p).
\]
The image of $\operatorname{Sym}^j E(Np)\to E(jNp)$ is the degree
$j$ piece of the homogeneous coordinate ring of $\cl{\phi_N(Y)}$.
Its Hilbert polynomial
\cite[Chapter~I, \S7]{Hartshorne} therefore gives
\[
 \dim E(jNp)\ge \frac{j^kN^k}{k!}W(p)-O_N(j^{k-1}),\qquad
 \liminf_{j\to\infty}(jN)^{-k}\dim E(jNp)\ge W(p)/k! .
\]
For integral $p_s/s\to p\in\inter\Ga$ the same bound holds with
$s^{-k}\dim E(p_s)$. In fact degrees with nonzero restriction form an
additive semigroup generating $\Z^m$, since they include all large
multiples of each $e_i$. Around any interior direction choose $m$
independent such degrees whose open positive span contains the direction.
Modulo their lattice the semigroup represents every class, since it
generates the finite quotient. Subtracting fixed representatives leaves
nonnegative integral combinations for all sufficiently large lattice
points in a smaller angular neighborhood. Now choose $p_0$ rational
close to $(1-\delta)p$, with $p-p_0$ interior. For this $p_0$ fix
$N$ as in the degree calculation and put $N_s=N\lfloor s/N\rfloor$.
The difference $(p_s-N_sp_0)/s$ tends to $p-p_0$, so the semigroup
argument supplies a nonzero restriction of degree $p_s-N_sp_0$.
Multiplication by it embeds $E(N_sp_0)$ into $E(p_s)$ since $Y$ is
integral. Let $s\to\infty$ and then $p_0\to p$.
Fatou's lemma applied to the functions constant on grid cubes of
side $1/s$ gives the lower bound $k!^{-1}\int_E W\dd p$ for the
normalized count on every Jordan measurable $E\subset\Ga\cap\Box_a$.
Omission of the horizontal face in the enlarged case does not affect
this lower bound.

On the other side let $\Delta_r=\{p:p\cdot x\le r(x),\ x\in C\}$ and set
\[
 d_*(q)=\inf\{d\ge0:q-de_i\in\Delta_r\text{ for all }i\}.
\]
For a fixed $q$ the dimension contributed by $d\ge D$ is
$h^0(B_i,L(q-De_i)|_{B_i})$ for $D\ge1$, by telescoping
\eqref{eq:integer}. For $p_s/s\to p$ one has
\[
 s^{-k-1}h^0(B_i,L(p_s)|_{B_i})\longrightarrow S_i(p)/(k+1)! .
\]
Sandwich by rational vectors strictly below and above $p$ in every
coordinate, taking divisible multiples asymptotic to $s$. The
differences have all coordinates tending to positive infinity, so
allow multiplication by nonzero sections of the restricted ample
bundles. Now use \eqref{eq:fixed} and continuity. This also gives a
uniform bound on compact boxes. For $D=1$ the sum over $q$ therefore
gives the second term of \eqref{eq:box}. For
$D=\max(1,\lceil s d_*(q/s)\rceil)$, omitting infinite values, it gives
\[
       \frac1{k!}\int_{\cN,\ d\ge d_*(q)}W_-(q,d)\dd q'\dd d .
\]
Indeed we may truncate $d$ at a fixed upper bound by intersection with
an ample class on $B_i$. The epigraph is closed and convex, its lower
function continuous inside its projected domain, whose boundary has
measure zero. Bounded convergence on grid cubes and
\eqref{eq:negativecone} give the formula.

Since each $a_i>0$, $L(a)$ is ample. Kodaira vanishing applied to
$K_X+(sL(a)-K_X)$ and Hirzebruch--Riemann--Roch give
\[
 h^0(X,L(sa))=\chi(X,L(sa))
       =s^n\frac{L(a)^n}{n!}+O(s^{n-1}).
\]
Thus \eqref{eq:box} and the lower bounds for the full box show that
these independent families have codimension $o(s^n)$ in the ambient
space. Applying the two lower
bounds on complementary regions shows that each bound on the original
side is attained. Finally Cauchy integration of each Laurent coefficient
on $|s_i|^2=\exp(-T x_i)$ in local frames, $x_i>0$, $T\to\infty$, forces
every pole exponent into $s\Delta_r$. Apply this to the highest total
order of a linear combination, using \eqref{eq:newton} when necessary.
Conversely each selected lift satisfying those inequalities belongs
to $\mathcal P_s$. For a numerator in $\mathcal D(q,d)$ use
$\|h_0\|\le C_{h_0}\max_i\|s_i\|^d$, by local generation of $\cI_Y^d$
and compactness. Thus one can subtract the entire highest order and
iterate. The dimension lost outside the selected span is at most
$o(s^n)$. This proves \eqref{eq:count} for integers, and monotonicity
gives it for real $s$.
\end{proof}

\subsection{A product with two distinct polarizations}\label{sec:example}
For the example in the introduction put $s=\sum_{j<m}p_j$, $t=p_m$,
$A=\sum_{j<m}a_j$, $b=a_m$. The ambient cone has inequalities
$s+t,s+2t\ge0$. The normalized top intersection is
$G(s,t)=(s+t)^{m-1}(s+2t)^m/((m-1)!\,m!)$, and
$W/(m-1)!=\partial_s^{m-1}\partial_t G$ there.
Indeed this is just intersection with $(1,1)^{m-1}(1,2)$.
The first integral in \eqref{eq:box}, including its factor, equals
\[
 \int_{-b}^{A}\frac{(A-s)^{m-2}}{(m-2)!}
        \int_{\max(-s,-s/2)}^b\partial_s^{m-1}\partial_t G(s,t)\dd t\dd s
   =G(A,b)-\int_0^b\frac{(A+z)^{m-2}z^m}{(m-2)!\,m!}\dd z .
\]
The upper term is Taylor's integral formula at $s=-b$. At the lower
endpoint the partial derivative $\partial_s^{m-1}G$ is zero for
$s\ge0$ and $(-s)^m/m!$ for $s<0$. The last integral is strictly
positive, so the second region is necessary. In particular, for
$m=2$ the two bidegrees on $\PP^1\times\PP^2$ are $(1,1)$ and
$(1,2)$, and the second region contributes $b^3/6$ to \eqref{eq:box}.

The same example exhibits the vanishing order responsible for the
second term. For $m=2$ write
\[
 s_1=X_0a_0+X_1a_1,\qquad s_2=X_0b_0+X_1b_1,\qquad
 \Delta=a_0b_1-a_1b_0 ,
\]
where the $a_i,b_i$ on $\PP^2$ have degrees one and two respectively.
For general choices $Y$ projects birationally to the plane cubic
$\{\Delta=0\}$. Indeed the two equations have a unique common projective
solution wherever the matrix has rank one, and the four coefficients
have no common zero. The cubic is reduced since the projection identifies
its rank one locus scheme-theoretically with the smooth incidence curve.
For $q=(-3,3)$ and every $N\ge1$,
\[
 \mathcal D(Nq,N)=\C\Delta^N,\qquad
 \mathcal D(Nq,N+1)=0.
\]
A section of $L(Nq)=\cO(0,3N)$ is pulled back from the plane. At the
generic point of $Y$ the order of such a section along $Y$ equals
its order on the cubic, by $X_1\Delta=a_0s_2-b_0s_1$.
The two assertions now follow from the degree. In a smaller chart
where $X_1,a_0,b_0$ are units, for sufficiently large $|x_1-x_2|$,
\begin{equation}\label{eq:cubicfactor}
 \frac1N\log\left|\frac{\Delta^N}{\mathbf s^{Nq}}\right|^2
       =-3x_1+3x_2-\min(x_1,x_2)+O(1).
\end{equation}
The moving system is constant, whereas the fixed factor contributes
the last term depending on the depths.

\section{Homogeneous transport and the comparison potential}\label{sec:transport}

The count in Proposition~\ref{prop:count} determines both the
measure on the target cone and the pairing with the depth variables.
We use them to construct a homogeneous convex function $U$. The
linear systems of Section~\ref{sec:restriction} then give a global
plurisubharmonic potential $B$ with the volume estimates of
Proposition~\ref{prop:pair}.

\subsection{The transport equation}

Let $h=1+m/n$ and fix $\sigma>0$. In the case of an additional region set
\begin{equation}\label{eq:J}
 Jx=x+(\min_i x_i-u\cdot x)\one,\quad
 J^{-1}y=y+(u\cdot y-\min_i y_i)\one,\quad
 T_i=I+(u-e_i)\one^t .
\end{equation}
Thus $J$ maps $C$ bi-Lipschitzly onto $\{u\cdot y\ge0\}$, by translation
on each line parallel to $\one$. Its Jacobian is one. We use the names
$x$ and $y$ for these two charts, $C_x=C$, $C_y=JC$, and
$\Gamma_x=\Ga$, $\Gamma_y=\Gamma\cap\{\ell\le0\}$. Then
$\cost(p,x)=p\cdot x$ on $\Gamma_x$ and $p\cdot Jx$ on $\Gamma_y$.
On the sector where $x_i=\min_j x_j$ we have $T_i^tJx=x$.
In the one-cone case only the $x$ chart is used.

\begin{proposition}\label{prop:transport}
There exist $r$ as in Proposition~\ref{prop:count} and $C_*>0$ such that
$U=C_*r^h$ and its dual $V$ satisfy
\begin{equation}\label{eq:dual}
 V(p)=\max_{x\in C}(\cost(p,x)-U(x)),\qquad
 U(x)=\max_{p\in\Gamma}(\cost(p,x)-V(p)).
\end{equation}
The equality relation defines a homeomorphism $\Pi:C\to\Gamma$
preserving interiors. With $K=\{r\le1\}\subset C$,
\begin{equation}\label{eq:transport}
 \Pi_*(\mathbf1_C\dx)=\sigma^{-1}\mathbf1_\Gamma\W\dd p,\qquad
 (C_*h)^n\int_{\cB_r}\W\dd p=\sigma |K| .
\end{equation}
In the interior of each target region $DV$ is the inverse in its
own source chart. There $V$ is locally $C^{2,\alpha}$ with positive
Hessian and $\det D^2 V=\W/\sigma$, for a fixed $\alpha>0$.
\end{proposition}

\subsection{The weighted volume product}
We adapt the homogeneous variational framework and the max--min
argument of \cite[\S\S2.4--2.5 and~4]{CFT}. We first give
the estimates accounting for the density and the change of pairing.
For a fixed very ample class $A$ let
$L_*(p)=L(p)|_Y\cdot A^{k-1}|_Y=\zeta\cdot p$.
On each $\Gamma_i$ this is nonnegative and vanishes precisely on
$\mathcal L=\{p:L(p)\equiv0\}$. In fact on $B_i$ one pairs with the
ample class of $Y$ and $k-1$ copies of $A$. Replacing $Y$ by a small
multiple of $A$ gives a lower bound. If the pairing with $A^k$ is zero,
perturbing its last factor in both directions gives numerical triviality
by the Hodge index theorem. Restriction is injective on numerical divisor
classes at each step down to $B_i$. For a hypersurface of ample class
$H$ in dimension $l\ge3$, vanishing of the restriction implies
$LH^{l-1}=L^2H^{l-2}=0$, so apply the same index theorem.
In the enlarged case $\ell$ annihilates $\mathcal L$. For $d>0$ in $\cN$, each $q-de_i$ lies in $\Gamma_i$ but has
nonzero sum, so $q-de_i\notin\mathcal L$. This proves
$L_*(q)>d\max_i L_*(e_i)$. Compactness on the unit
sphere modulo $\mathcal L$ now gives
\begin{equation}\label{eq:linearcontrol}
 L_*(q-de_i)\asymp L_*(q-du),\quad d\le C L_*(q-du),\qquad
               \W(p)\le C L_*(p)^k .
\end{equation}
The last bound holds on all of $\Gamma$. Indeed $\W^{1/k}$ is
superadditive and invariant under translation by $\mathcal L$.
In particular $\W(p+b)\ge\W(p)$ for $p,b\in\Gamma$.

Put $\Sigma=C\cap S^{m-1}$, $\Sigma'=\Gamma\cap S^{m-1}$.
For $f\in C^0(\Sigma)$ set $r_f(x)=|x|\exp f(x/|x|)$, $r_f(0)=0$,
and define
\[
 K_f=\{r_f\le1\},\quad H_f(p)=\max_{x\in K_f}\cost(p,x),\quad
 B_f=\{p\in\Gamma:H_f(p)\le1\},\quad I(B)=\int_B\W\dd p ,
\]
\[
       \mathcal M(f)=m^{-1}\log |K_f|+n^{-1}\log I(B_f).
\]
The two radial functions are finite and positive in nonzero directions
since $\Gamma\cap(-C)=\{0\}$, $\cost(p,x)\ge p\cdot x$ and
$C\setminus\{0\}\subset\inter\Ga$. Replacing $r_f$ by
$\max_{p\in B_f}\cost(p,\cdot)$ defines $\widehat f$ with
$K_f\subset K_{\widehat f}$, $B_f=B_{\widehat f}$. This operation
is idempotent and $1$-Lipschitz in the supremum norm by radial inclusion.
It increases $\mathcal M$ weakly and makes $K_f$ convex.
The functional is $2$-Lipschitz and invariant under adding constants.

Let $\alpha_f$ be the direction distribution of normalized volume on
$K_f$. For $\beta_f$ sample $p$ in $B_f$ with probability
$\W\dd p/I(B_f)$ and take the direction of a maximizer $x^\sharp$
in $H_f(p)$. It is unique almost everywhere since differentiability
gives $x^\sharp$ or $Jx^\sharp$ according to the chart. Write
$p^\sharp=p/H_f(p)$. Polar integration gives
\[
 |K_f|=\frac1m\int_\Sigma\e^{-mf}\dd S,\qquad
 I(B_f)=\frac1n\int_{\Sigma'}\W H_f^{-n}\dd S .
\]
At a unique maximizer the derivative of $\log H_f$ in direction $g$
is $-g(x^\sharp/|x^\sharp|)$. Dominated convergence gives
\begin{equation}\label{eq:variation}
 D_g\mathcal M(f)=\int_\Sigma g\dd(\beta_f-\alpha_f),\qquad
                    \beta_{\widehat f}=\beta_f .
\end{equation}
The last equality follows from equality of $H_f$ on $\Gamma$ and
its almost everywhere gradient there. Each fixed directional derivative
is continuous since maximizers converge at uniqueness points. The
Lipschitz bound gives the chain rule on $C^1$ curves.

To locate the critical value we first bound the width of $K_f$
in terms of its barycentre.
Let $f=\widehat f$, $K=K_f$, $B=B_f$, $z$ the barycentre of $K$,
$R=\max_K|x|$. Contraction by half towards a farthest point gives
$|z|\ge c_mR$ as $K\subset C$. Contraction towards a minimizer of
$p\cdot x$ and integration of $1-p\cdot x$ give
\begin{equation}\label{eq:widthmin}
        -\min_K p\cdot x\le 2^{m+1}(1-p\cdot z),\qquad p\in B.
\end{equation}
If $|p\cdot x|\le D$ on $B\times K$ then $|B||K|\le(4D)^m$.
Take a basis from $K$ maximizing the absolute determinant. The coordinates
of $K$ have modulus at most one and the dual coordinates of $B$ at most $D$.
When $z$ lies on the positive ray of $\zeta$, \eqref{eq:widthmin} bounds
$D$ and $L_*(p)\le C/R$. Thus
\[
           \e^{\mathcal M(f)}\le C |K|^{1/m-1/n} R^{-k/n}\le C_0 .
\]

On $\{a_i\ge\epsilon,\ \ell(a)=1\}$ start with
$f_a(\theta)=\log(a\cdot\theta)$. These are fixed by the hat operation
since $a\in\Ga$, and $|K_{f_a}|=1/(m!\prod a_i)$.
For $a_j\ge1/m$ a small ball near $e_j/(2m)$ with the other coordinates
strictly negative lies in $\inter\Ga\cap B_{f_a}$ independently of $a$.
Hence $\inf_{\partial}\mathcal M(f_a)\to\infty$ as $\epsilon\to0$.
Take the supremum $w$ of the minima over all continuous families with
this boundary. Applying the hat operation preserves the boundary.
The barycentre divided by its coordinate sum starts with the map
$a\mapsto (1/a_i)/\sum_j(1/a_j)$, an involution of the open simplex.
For $m=2$ this is the reflection $a_1\mapsto1-a_1$ of the interval.
For small fixed $\epsilon$ its degree at $\zeta/\ell(\zeta)$ is
$\pm1$. Every such family of convex bodies thus meets the specified
barycentre ray, since the normalized barycentre varies continuously
with the radial function and the boundary values stay fixed.
Fix $\epsilon$ so that
$-\infty<w\le\log C_0<\inf_{\partial}\mathcal M(f_a)-1$.

There exists a sequence with
\begin{equation}\label{eq:ps}
 f_j=\widehat f_j,\qquad \mathcal M(f_j)\to w,\qquad
            \epsilon_j=\|\beta_{f_j}-\alpha_{f_j}\|_{\rm TV}\to0 .
\end{equation}
Indeed first require only distance tending to zero from the fixed set.
If this fails, in a $2\delta$-neighborhood of that set with
$|\mathcal M-w|<2\delta$ the derivative norm is bounded below by
some $b>0$. By \eqref{eq:variation} each point has a neighborhood and
a fixed unit direction giving derivative $>b/2$. Add the complement
of the closed $\delta$ band in both conditions with direction zero.
A locally finite open refinement and normalized distances to the
complements give a locally Lipschitz vector field of norm at most one.
Its flow exists for time $\delta/2$ by completeness, fixes the boundary
family and increases $\mathcal M$ at speed at least $b/2$ in the closed
band. Starting with a fixed-set family of minimum greater than
$w-\min(\delta,b\delta/4)$ contradicts the definition of $w$.
Applying the hat operation now changes the functions by at most twice
their distance from the fixed set. The $\alpha$ densities change by
a factor tending uniformly to one and $\beta$ is unchanged. This proves
\eqref{eq:ps}.

\subsection{Compactness and homogeneous extension}
Normalize $\max_K|x|=1$ along \eqref{eq:ps}, omitting indices.
Write $X_\theta=\theta/r_f(\theta)$, so $\int X_\theta\dd\alpha=(m+1)z/m$.
Replacing $r_f$ by $r_f+t b\cdot x$ for $b\in\Ga$, $t>0$ small, gives
a new polar containing $B+tb$ by subadditivity. Its weighted volume
does not decrease. Differentiating the polar term gives
\begin{equation}\label{eq:translation}
             \frac{m+1}{m} b\cdot z
                   \ge-\epsilon_j\max_K |b\cdot x|,\qquad b\in\Ga .
\end{equation}
Every limiting barycentre lies in the dual cone of $\Ga$, is nonzero
and hence has all coordinates strictly positive. By the divergence
theorem applied to $(r_f-1)e_i$, using the outer normal $-e_i$ on the
$i$-th face and the cone from that face to $z$,
\[
  0\le\int_K\partial_i r_f\dx
   =\int_{K\cap\{x_i=0\}}(1-r_f)\dd\mathcal H^{m-1}
   \le m|K|/z_i .
\]
Thus $\int L_*(Dr_f)\dd\alpha\le C$. At differentiability directions
with a unique minimum $i$, the contact endpoint gives $Dr_f=p^\sharp$
on the original side, $Dr_f=T_i^{-1}p^\sharp=q-de_i$ on the other.
Both determine $p^\sharp$ since the sum is preserved. Exceptional
directions have $\beta$-mass at most $\epsilon_j$. With $D=\max_B L_*$
we get by \eqref{eq:linearcontrol}
\[
  2^{-n-1}D\le I(B)^{-1}\int_B L_*(p^\sharp)\W(p)\dd p
                  \le C+C\epsilon_j D .
\]
The lower bound follows by shrinking $B$ halfway towards a maximizer
of $L_*$ and using root concavity. Hence $D$ and all $d$ are bounded.
For $p=q-du$ we may apply \eqref{eq:translation} to $q\in\Ga$.
Since $K$ lies in the unit ball and $d$ is bounded, this gives
$p\cdot z\ge-C-C\epsilon_j\max_K|p\cdot x|$. The original side
has this bound directly. As $\max_K p\cdot x\le1$,
\eqref{eq:widthmin} gives
$\max_K|p\cdot x|\le C+C\epsilon_j\max_K|p\cdot x|$.
Absorbing the last term yields a uniform bound for
$|p\cdot x|$ on $B\times K$. Consequently
\[
       c\le\e^{\mathcal M(f_j)}\le C |K|^{1/m-1/n}.
\]
Since $m<n$, $|K|$ is bounded below. The strip containing $K$ perpendicular
to any nonzero $p\in B$ has width at most $C/|p|$, so $B$ is uniformly
bounded even along its lineality directions. We obtain a uniformly
Lipschitz subsequential limit $r$ on $\Sigma$ with $r\ge1$.
It is fixed by double polarity and $\alpha=\beta$ by \eqref{eq:variation}.

Choose $C_*$ by \eqref{eq:transport}. The endpoint correspondence
just proved determines almost everywhere
$\Pi(\rho x^\sharp)=C_*h\rho^{h-1}p^\sharp$.
The change $s=C_*h\rho^{h-1}$ gives
$n I(B)s^{n-1}\dd s=\sigma m|K|\rho^{m-1}\dd\rho$,
which proves the measure identity. Radial maximization yields
\begin{equation}\label{eq:V}
 V(p)=(h-1)C_*\left(\frac{\max_K\cost(p,x)}{C_*h}\right)^{h/(h-1)},
 \quad V(\Pi x)=(h-1)U(x) .
\end{equation}
It also gives both identities in \eqref{eq:dual}. The functions
$U_x=U$, $U_y=U\circ J^{-1}$ and $V$ are convex, since in the second
chart $\cost(p,J^{-1}y)=p\cdot y+\ell(p)_+(u\cdot y-\min y_i)$.
All are locally Lipschitz on their closed cones by these formulas.

\subsection{Uniqueness of contact on the closed cones}
Fix $p_0\in\Gamma$. Use the chart $a=x$ or $y$ for which
$p_0\in\Gamma_a$, using both on the common face. Write
\[
 g_a(z)=U_a(z)-p_0\cdot z+V(p_0),\quad E_a=\{g_a=0\},\quad
 S_a=\{g_a\le t\}\subset C_a .
\]
These are compact contact sets and sections by superlinear growth.
On the face $S_y=JS_x$, with equal volume since $|\det DJ|=1$
almost everywhere. Write $s_t=|S_a|$ and normalize by
$z=c_a+A_a z'$ so that $\mathbb B_1\subset S'_a\subset m\mathbb B_1$
by John's theorem. A ball of radius $c t$ about a contact point,
intersected with $C_a$, lies in $S_a$ by local Lipschitz continuity.
The orthant and half-space satisfy a uniform interior cone condition,
so $S_a$ contains a ball of radius $c't$. Thus
\[
 Q_a=\{\xi:|A_a^t\xi|\le t\},\qquad
 |Q_a|\asymp t^m/s_t,\qquad \diam Q_a\le C .
\]
On a concentric contraction of $S'_a$ retaining more than three quarters
of its volume, convexity gives $\partial U_a\subset p_0+C_1Q_a$.
We claim
\begin{equation}\label{eq:sections}
 s_t\le C\sum_a I_a,\qquad
 I_a=\int_{(p_0+C_1Q_a)\cap\Gamma_a}\W\dd p,\qquad s_t^2\le C t^m .
\end{equation}
With two charts take the intersection of these inner parts under $J$,
of volume at least $s_t/2$, and apply \eqref{eq:transport} according
to the sign of the actual parameter. With one chart in the enlarged
case, the gradient in $x$ has density bounded by
$\sigma^{-1}\sum_i\mathbf1_{\Gamma_i}W_i$, by the determinant-one
changes $T_i^{-1}$. In $y$ the corresponding cones are $T_i\Gamma_i$
with transformed densities. In either chart write $E_i$ for the
intersection of that cone with $p_0+C_1Q_a$. Its density $W_i^a$
has concave $k$-th root. For a common fixed $\theta\in(0,1)$ small
enough, $p_0+\theta(E_i-p_0)$ lies on the side of $p_0$ by the
uniform diameter bound and $\ell(p_0)\ne0$. On that side the
transformed cone and density agree with $\Gamma_a,\W$, respectively.
Since $p_0$ belongs to each of these cones,
\[
 \int_{p_0+\theta(E_i-p_0)}\W\dd p
       \ge \theta^{m+k}\int_{E_i}W_i^a\dd p .
\]
Sum over the finitely many $i$. The ordinary one-cone case follows
directly from \eqref{eq:transport}. Bounded density on compact sets
gives the last assertion of \eqref{eq:sections}.

Take a sequence $t\downarrow0$ on which $s_t\le C I_a$ for one
fixed chart. For $z_0\in E_a$ and $v$ such that
$p_0+t_0v\in\Gamma_a$ for some $t_0>0$, put
$D(v)=\max_{S_a}v\cdot(z-z_0)$. We have
\begin{equation}\label{eq:tilt}
      \osc_{S_a} v\cdot z\le C_v(D(v)+t).
\end{equation}
Indeed set $w=\min(t_0,1)tv/(D(v)+t)$ and
$E=(p_0+C_1 Q_a)\cap\Gamma_a$. For $0\le l\le\delta$ form
\[
     E_l=(1-\delta-l)p_0+\delta E+l(p_0+w).
\]
Each has mass at least $\delta^n I_a$. Choose $\delta$ small so that
every increment $\xi\in E_l-p_0$ has
$\max_{S_a}\xi\cdot(z-z_0)\le(2m C_1+1)\delta t\le t/2$.
If $g_a(z)>t$, apply this inequality to
$z_0+t(z-z_0)/g_a(z)$ to obtain $\xi\cdot(z-z_0)\le g_a(z)/2$.
All contacts of $E_l$ are therefore in $S_a$. In coordinates
$A_a^t\xi/t$ these sets have diameter at most $2C_1\delta$ and
translate over distance $\delta|A_a^tw|/t$. At least
$c(1+|A_a^tw|/t)$ of them can be chosen disjoint.
Every source point mapped to their union by the almost everywhere
defined map in \eqref{eq:transport} belongs to $S_a$ in the chosen
chart. Its volume is calculated with unit Jacobian in either
chart. Thus their combined mass is at most $\sigma s_t$.
Since $\delta^n I_a\ge c s_t$, the number of disjoint translates
is bounded independently of $t$.
This bounds $|A_a^tw|/t$ and proves \eqref{eq:tilt}. Taking $z_0$
maximizing $v\cdot z$ on $E_a$ gives $D(v)\to0$. The allowed directions
span the space, so $E_a$ is a singleton. The charts agree under $J$.
Denote the unique source point by $X(p_0)$.

At an interior point on the common face, \eqref{eq:tilt} holds in
both charts. Indeed replace $E-p_0$ by the half of $Q_a$ with the
appropriate sign of the sum. Multiplying by a sufficiently small
fixed $\delta$ keeps the translates inside a ball of positive density
around $p_0$, on the specified side. Their individual masses are
at least $c t^m/s_t\ge c' s_t$ by \eqref{eq:sections}, so the same
packing proof applies.

If $p_0\in\partial\Gamma$ off the face, a supporting normal $v$ with
$v\cdot p_0=0$ and $v\cdot\Gamma_a\ge0$ is nonnegative on all allowed
slopes of that chart. Indeed the cones just used to bound the gradient
density coincide locally on that side and are convex. At an exterior
edge of the face, use a facet of $\Ga$ through $p_0$ other than
$\mathcal F$. Its supporting form is nonnegative on all $\Gamma_i$
by the same argument at a positive-sum relative interior point.
An interior source contact could then be moved slightly along $-v$
without changing the supporting value, contradicting uniqueness.

Conversely suppose $p_0$ is interior and $z_0$ is a boundary contact.
If $l\ge0$ is linear on $C_a$, $l(z_0)=0$, and $-Dl$ is allowed,
\eqref{eq:tilt} gives $l\le Ct$ on $S_a$. A sequence of such heights
tending to zero suffices. For $g_a(z)>0$ choose one of them below
$g_a(z)$. By convexity,
\[
 z_t=z_0+\frac{t}{g_a(z)}(z-z_0)\in S_a,\qquad
 \frac{t}{g_a(z)}l(z)=l(z_t)\le Ct .
\]
At $g_a=0$ we have $z=z_0$. Hence $l\le Cg_a$ everywhere and
$p_0+\delta Dl$ still supports at $z_0$ for $0<\delta<1/C$.
On the original open side use $l=x_i$ for a zero
coordinate. The contact interval along $p_0+s e_i$ must have a finite
right endpoint by testing at $x_i>0$, but the argument at that endpoint
extends it. On the face the $y$ chart gives $\min x_i=u\cdot Jx\le Ct$
on $S_x$. By convexity some fixed coordinate has maximum at most
$mCt$ along a subsequence, since otherwise averaging $m$ points gives
a contradiction. The segment argument extends contact into the
original open side. Finally in the added region take $l=u\cdot y$
and continue along $p_0+su$ up to the face. This segment stays interior
as its horizontal endpoint belongs to $\relint\mathcal F$.
These contradictions prove preservation of interiors.

To prove reverse uniqueness, let $\mathcal A_a$ denote the active affine
slopes of $U_a$ at $z_0$. In $x$ these are the original contacts and
$T_i^{-1}p$ for added contacts, with $i$ any minimizing coordinate.
In $y$ interchange the roles and use $T_i p$ for original contacts.
For every inward direction $\xi$,
\begin{equation}\label{eq:active}
             U_a'(z_0;\xi)=\max_{b\in\mathcal A_a}b\cdot\xi
\end{equation}
by compactness of the local set of maximizing parameters.
If a genuine contact $p_0$ in the selected chart maximizes this expression
and $b$ is a smaller active slope, put $v=b-p_0$. When $v$ is allowed,
$D(v)\le t$ since $v\cdot(z-z_0)\le g_a(z)$. By \eqref{eq:tilt} and
the segment argument $-v\cdot(z-z_0)\le C_v g_a(z)$ on $C_a$.
Hence for $0<\delta<1/C_v$,
\[
 U_a(z)\ge U_a(z_0)+(p_0-\delta v)\cdot(z-z_0),
 \qquad (p_0-\delta v)\cdot\xi>p_0\cdot\xi.
\]
This contradicts \eqref{eq:active}. Only a supporting affine function
on $C_a$ is used in this argument.

For the ordinary cone take any positive direction separating two slopes.
If a positive-sum contact exists, use a generic small perturbation of
$\one$ in $x$. A maximizer still has positive sum, and the segment
towards any other slope starts in $\Ga$ since it starts in some
$\Gamma_i$ with positive sum. If there are only nonpositive contacts
with at least one negative, use $y$, where they form a convex set
by ordinary conjugacy. In the interior use a perturbation of $-\one$.
On the boundary with no zero-sum contact use a perturbation of $\one$.
If both types occur on the boundary, the projection $q$ of a negative
contact $q-du$ cannot be a contact, since $q\in\inter\Gamma$.
Strictly separate $q$ from the compact convex set of zero-sum contacts
in $\ker\ell$ and add a small positive multiple of $\one$ to the
separating vector. This gives an inward direction maximizing strictly
on the negative side. Finally if all contacts lie on the face, a
perturbation of $\one$ works in either chart. In every case two
distinct parameters would give the contradiction just obtained.

\subsection{Interior regularity}\label{sec:interior}
Closedness of the equality relation and the homogeneous bounds in
\eqref{eq:V} give continuity in both directions. Write $X(p)=\Pi^{-1}(p)$
and put $T_x(p)=X(p)$, $T_y(p)=JX(p)$ on their respective closed
regions. For $p,p'\in\Gamma_a$, the two maximizing points give
\[
 (p'-p)\cdot T_a(p)\le V(p')-V(p)\le (p'-p)\cdot T_a(p').
\]
Thus $DV=T_a$ on the open side, with a continuous relative first
derivative up to its boundary. This gradient is injective, so $V$
is strictly convex there. The subgradient image of each Borel set
in this open side has volume $\sigma^{-1}\int\W\dd p$ over that set
by \eqref{eq:transport} and the unit Jacobian of the chart.
At an interior point of $\Gamma$ on the common face with a unique
minimizing index $i$ in the source, use the usual
conjugate of $U$ in a small ball. It is $V(p)$ for $\ell(p)\ge0$ and
$V(T_i p)$ otherwise. Indeed by continuity the maximizers stay in that
sector, where $T_i^tJx=x$, and the pairing dominates the indicated
linear form everywhere. The two gradients agree on the face. Its
image has zero measure by \eqref{eq:transport}. The density is therefore
$\W(p)/\sigma$ or $\W(T_i p)/\sigma$, jointly positive and locally
Lipschitz in this ball.

For precision in applying \cite[Theorem~2.19]{DPF}, let $v$ be any of
these strictly convex $C^1$ conjugates and fix $p_0$.
Take $\cl{\mathbb B}_{3r}(p_0)$ in its domain. For
$z\in\cl{\mathbb B}_r(p_0)$ the sections cut out by the tangent plane
at $z$ raised by a common small height lie in $\mathbb B_{r/2}(z)$,
by strict convexity and compactness. Their closures vary continuously
in Hausdorff distance by contracting towards $z$. The centre $j(z)$
of the maximal inscribed ellipsoid is continuous, since any competing
ellipsoid can first be shrunk towards an interior point, and the
maximizer is unique. The map $z\mapsto p_0+z-j(z)$ has a fixed point
in the closed ball. Consequently a section can be normalized by an
affine map with linear part $A$ to lie between $\mathbb B_1$ and
$m\mathbb B_1$, with $p_0$ at zero. Subtract the cutting plane and
multiply the transformed function by $|\det A|^{2/m}$. The boundary
values are zero and the density is positive and H\"older continuous
on the closed section. The cited estimate on $\mathbb B_{1/2}$ now
gives local $C^{2,1/2}$ regularity. Positivity of the determinant
and local inversion give the corresponding source estimates. This
completes the proof of Proposition~\ref{prop:transport}.

\subsection{A global comparison potential}\label{sec:comparison}

Let $\Omega_Y$ be the iterated residue in the order of the indices.
We fix the constants in Proposition~\ref{prop:transport} by
\begin{equation}\label{eq:constants}
 d\nu=(\ii)^{k^2}\Omega_Y\wedge\overline{\Omega_Y},\quad
 c_Y=(2\pi)^m\int_Y d\nu,\quad c_0=c c_Y,\quad
                   \sigma=\frac{c_0 k!}{(2\pi)^n n!}.
\end{equation}
We keep the same $r,U,V,\Pi$ henceforth. For a parameter in one of
the two regions use the complete system
\[
 \mathcal H(p)=
 \begin{cases}
  H^0(X,L(p)) & p\in\Ga,\\
  \mathcal D(q,d) & p=q-du,\ (q,d)\in\cN .
 \end{cases}
\]
Here rational indices are multiplied by common denominators before
taking sections. Write $a(p)=p$ in the first case and $a(p)=q$ in
the second.

We construct $B$ by interpolating the logarithms of finitely many
systems of sections.
Modulo $\mathcal L$, choose a rational simplicial fan subdividing
the chamber decomposition on $\Ga$. On the added side refine by the
chambers for $q-de_i$ on one $B_i$ and those for $q$ on the face.
Use the same subdivision on the common face. We require a homogeneous
piecewise linear function strictly concave across adjacent cones.
To construct it take the negative sum of the absolute values of
equations of all the dividing hyperplanes. On the compact section
$L_*=1$ in $\mathcal L^\perp$, perturb its vertex values by small
generic rational amounts and take the upper convex hull. The resulting
facets are simplices. They refine the original cells, since otherwise
a sequence of supporting planes through affinely independent vertices
would give a common upper face in the limit. Extend homogeneously.

For each generating ray choose an integral representative $g$ and
a basis $h_{gj}$ of $\mathcal H(N_g g)$ with $N_g$ sufficiently divisible.
Set, up to constants to be fixed,
\begin{equation}\label{eq:ray}
       \Phi_g=\frac1{N_g}\log\sum_j
                      |h_{gj}/\mathbf s^{N_g a(g)}|^2 .
\end{equation}
All the sections in \eqref{eq:ray} retain their fixed divisors.
For $b\in\mathcal L$ use pluriharmonic functions $\Phi_b=b\cdot x+O_b(1)$
obtained from trivializations on a rational basis, extended linearly.
Interpolate linearly on each cone $\mathcal C_\alpha$, writing
$\Phi_p=p\cdot Z_\alpha$ where the generating logarithms are finite.
For fixed $p$ this gives a plurisubharmonic function, since ray
coefficients are nonnegative.

In a closed cone a product system has norm comparable to the complete
system of its total degree, after taking divisible powers. On $\Ga$
this follows by removing the same fixed part in \eqref{eq:fixed}.
For the added side ratios of the two squared norm sums are constant on
the general projective fibre by \eqref{eq:fibre}. Evaluate at its
$i$-th coordinate point after cancelling the common denominator.
Dividing the numerators by the common power of $s_i$ there reduces
the assertion to the corresponding complete systems on $B_i$ by
\eqref{eq:integer}. Cross multiplication extends the comparison from
the dense open set.

For two adjacent cones on the same side, a positive rational combination
of their two outer rays is a linear combination of common rays, modulo
$\mathcal L$. Move negative coefficients to the left. The product
on the left is a subsystem of the complete system on the right,
since vanishing orders add. Its logarithm is bounded above by that
on the right plus a constant. Adding a sufficiently large multiple
of the strictly concave function constructed above thus makes
$p\mapsto\Phi_p$ concave on each side, including when some terms are
$-\infty$. To see the latter assertion, approach the point off the
finite union of base loci. For each fixed parameter the logarithms
with positive coefficients converge in $[-\infty,\infty)$ and
are locally bounded above. Thus the concavity inequality passes to
the limit, with a vacuous lower bound if an endpoint is $-\infty$.
The face values agree.

We need the following inequality across the face. For
$\zeta\in\ker\ell$ such that $\Phi_r\le r\cdot\zeta$ for all
$r\in\mathcal F$, one can arrange
\begin{equation}\label{eq:cross}
 \Phi_a+\Phi_{q-du}\le (a+q)\cdot\zeta-d\min_j\zeta_j,
 \qquad a\in\Ga,\quad \ell(a)=d>0,\quad (q,d)\in\cN .
\end{equation}
First normalize a pair of generating rays to $d=1$. After clearing
denominators apply \eqref{eq:crossproduct} to every product. Bound
each summand by the corresponding complete system on the face. Its
logarithm is at most $r\cdot\zeta$ up to a fixed constant, by the
comparison on a cone containing $r$. Since $\nu\ge0$ and its degree
is prescribed, this gives \eqref{eq:cross} up to a constant for finitely
many pairs. Subtracting a large multiple of $|\ell|$ removes those
constants. Pair the normalized positive and negative ray coefficients
by their product probability measure and add the inequalities for
the face and lineality terms. This proves \eqref{eq:cross}.

For $p=e_i$ comparison with a high very ample multiple gives
$\Phi_{e_i}=x_i+O(1)$. Translate $x$ by a large multiple of $\one$
and add the same multiple of $\ell$ to $\Phi$. This amounts to
rescaling the defining metrics by constants. We continue to write
$x_i$ for the new depths and $\tau=\sum_i x_i$. The curvatures are
unchanged, and the growth spaces in Section~\ref{sec:count} are
unchanged by the Lipschitz bound for $r$. Then
$\Phi_{e_i}\ge c_1 x_i$. By the ideal estimate in the proof of
Proposition~\ref{prop:count} and finite interpolation,
$\Phi_p\le\cost(p,x)+C|p|$. Define
\begin{equation}\label{eq:potential}
 v=\sup_{p\in\cB_r}\Phi_p,\quad B=C_*v^h,\quad V_L=\{v<L\},
 \qquad c_2\tau\le v\le r(x)+C .
\end{equation}
We shall use $v\ge c_v r(x)$ with a fixed $0<c_v<1$.

\begin{lemma}\label{lem:realization}
One has $B/L^h=\sup_{\Gamma}(\Phi_p/L-V(p))$. On an open cone of
the fan in chart $a$, if $Z_\alpha/L=DV(p)$ with
$p\in\inter\mathcal C_\alpha$, then locally
\begin{equation}\label{eq:realization}
                  B/L^h=U_a(Z_\alpha/L).
\end{equation}
The parameter attaining the supremum there is unique. On
$\{\tau\le A L\}$ the functions $v,B$ are continuous plurisubharmonic
and have Lipschitz constants at most $\exp(C_A L)$ in fixed smooth charts.
\end{lemma}
\begin{proof}
Radial maximization gives the first assertion by \eqref{eq:V}.
The linear extension of a cone majorizes $\Phi$ on its own side.
Its horizontal projection $\zeta=Z_\alpha-(u\cdot Z_\alpha)\one$
therefore satisfies the hypothesis of \eqref{eq:cross}.
Choosing $a$ in that cone of degree $d$ on the original side, or
$q-du$ of degree $-d$ on the added side, gives respectively
\[
   \Phi_p\le \cost(p,Z_\alpha),\qquad
   \Phi_p\le \cost(p,J^{-1}Z_\alpha)
                 \quad (p\in\Gamma)
\]
with equality on the chosen cone. The identities for $J^{-1}$ in
\eqref{eq:J} hold on all of $\R^m$. Now apply \eqref{eq:dual} at the
indicated source point, and locally use the inverse Hessian. The
ordinary case uses only concavity.

On each fixed box the maximizing parameters are bounded by superlinear
growth of $V$, also if $V$ is changed by a bounded Lipschitz function.
In a cone, deleting the coefficient of a ray with $\Phi_g/L<-C_A'$
increases the objective for $C_A'$ large, by the Lipschitz bound of
$V$ on a slightly larger parameter ball. Clipping all ray values below
that level thus preserves the supremum. Both the denominators and the
non-clipped norm sums in \eqref{eq:ray} have exponential lower bounds
where they are differentiated. Their first derivatives give the stated
Lipschitz estimate for $B$ and then for $v$. Plurisubharmonicity follows
from the locally bounded supremum and continuity.
\end{proof}

\subsection{An upper bound for the Monge--Amp\`ere mass}\label{sec:upper}
For continuous plurisubharmonic potentials we use mixed products obtained
by local uniform approximation. Their local mass bounds follow by
moving $\ddc$ successively onto nested compact cutoffs, using a fixed
Euclidean form at each step. Thus $f_jT_j\to fT$ weakly for positive
closed products $T_j\to T$ and locally uniformly convergent continuous
$f_j\to f$. Induction with $\ddc(fT)$ gives uniqueness and convergence.

\begin{lemma}\label{lem:upper}
For every $L>0$,
\begin{equation}\label{eq:upper}
                 \int_{V_L}(\ddc B)^n\le c_0 |K| L^m .
\end{equation}
\end{lemma}
\begin{proof}
Cover each $\cB_r\cap\mathcal C_\alpha$ by small rational grid cells
intersected with that cone, retaining only incident cells. All vertices
lie in $(1+\delta)\cB_r$ for a fine grid, by continuity of the radial
gauge. Linear interpolation and a logarithm of a sum, including the
constant one, yield
\[
 v\le v_\delta=\frac1N\log(1+\sum_l|F_l|^2)\le(1+\delta)v+\delta .
\]
Indeed after taking a large common multiple $N$, exponentials of the
vertex values are sums of squared moduli of algebraic functions by
\eqref{eq:ray}, since the lineality terms come from algebraic units.
For any candidate with finite value all its coefficients at rays
with value $-\infty$ are zero. In a convex decomposition of that
candidate into vertices of a cell, the same coefficients vanish at
every vertex used with positive weight, by nonnegativity. Thus the
vertex estimate also holds at common zeros. Resolve $[1:F_l]$,
unchanged on $M$,
and let $\mathcal A$ be the hyperplane pullback and $s_0$ its first
coordinate. The injection $s\mapsto s/s_0^j$ sends $H^0(j\mathcal A)$
into $\mathcal P_{jN(1+\delta)}$ by the Fubini--Study norm bound and
\eqref{eq:potential}. If the image has dimension less than $n$ then
$\mathcal A^n=0$. Otherwise let $\pi_0$ denote the resolved map onto
its image and $d_0$ its generic degree. The coherent sheaf
$(\pi_0)_*\cO$ has generic rank $d_0$. Its Hilbert polynomial has
leading coefficient $d_0\deg(\operatorname{im}\pi_0)/n!=\mathcal A^n/n!$.
Indeed, for $l$ large choose $d_0$ generically independent sections
of $\big((\pi_0)_*\cO\big)(l)$, where the twist is on the image. The resulting
injection of $\cO(-l)^{d_0}$ into $(\pi_0)_*\cO$ has cokernel
supported in lower dimension. By projection formula this computes
$h^0(j\mathcal A)$ for large $j$. Thus \eqref{eq:count} gives
\[
 \int_M(\ddc v_\delta)^n=(2\pi/N)^n\mathcal A^n
       \le(2\pi)^n\frac{n!}{k!}(1+\delta)^n\int_{\cB_r}\W\dd p .
\]
At a regular value $t$ of $v_\delta$, Stokes' theorem with outward
orientation gives
\begin{align*}
 \int_{\{v_\delta<t\}}(\ddc(C_*v_\delta^h))^n
 &=(C_*h)^n t^{n(h-1)}
   \int_{\{v_\delta=t\}}\dc v_\delta\wedge(\ddc v_\delta)^{n-1}\\
 &=(C_*h)^n t^m\int_{\{v_\delta<t\}}(\ddc v_\delta)^n .
\end{align*}
Take regular values increasing to $L$, pass to the limit on compactly
supported cutoffs in $V_L$ and exhaust. Equations
\eqref{eq:transport} and \eqref{eq:constants} give \eqref{eq:upper}.
\end{proof}

\begin{remark}\label{rem:tie-example}
In general $B-U(x)$ need not be $o(\tau^h)$. We give an example
in which the discrepancy persists for paths avoiding the common
zeros of all the ray systems. Take $X=\PP^2\times\PP^3$ with
three general divisors of bidegrees $(1,1),(1,1),(1,2)$, so $h=8/5$.
Write $\mathbf s=M(y)\mathbf X$ with $\mathbf X$ the column of
coordinates on $\PP^2$ and the rows of $M$ of degrees $1,1,2$
in the coordinates $y$ on $\PP^3$. Write $\Delta=\det M$.
The pair has simple normal crossings by Bertini. The locus of
matrices of rank at most one has codimension four and evaluation
at each $y$ is surjective. Thus a general such matrix avoids this
locus, by the dimension of the incidence variety. On $\Delta=0$
we can solve two equations for the projective fibre coordinates.
The last equation becomes $\Delta$ times a unit. Consequently
$Y$ projects isomorphically to the smooth irreducible quartic
$\{\Delta=0\}$. Each pair of rows is independent there at its
generic point, since for a general pair the rank drop has
codimension at least two by the same incidence argument.
In local frames at a general point of $Y$ we therefore have
\[
 \Delta=\sum_i a_i s_i,\qquad a_i|_Y\ne0 ,
\]
by a row of the adjugate identity with the corresponding
coordinate of $\mathbf X$ nonzero. For horizontal $q$ this gives
\[
 L(q)=\cO(0,q_3),\qquad
 \mathcal D(q,d)=\Delta^d H^0(\PP^3,\cO(q_3-4d)).
\]
Indeed the sections are pulled back from $\PP^3$, the pullback of
$\Delta$ has order one along $Y$, and $\Delta\mathbf X=
\operatorname{adj}(M)\mathbf s$ globally.

Set $q_0=(-4,0,4)$. Restricting $\Delta$ to $B_i$ and dividing by
$s_i$ gives a nonzero section of degree $q_0-e_i$ on $B_i$, outside
$\Ga=\{p:\ell(p)\ge0,\ \ell(p)+p_3\ge0\}$. Hence $\Gamma_y$
contains the positive multiples of
$q_0-du+t(e_1-e_2)$ for $0\le d\le1$ and $t\in\R$. They are
interior points for $0<d<1$. Minimize $V$ on this line with $d=1/2$.
By \eqref{eq:V} a minimum is attained at some $p_*$. Put
$z=\Pi^{-1}(p_*)$. Since $DV(p_*)=Jz$,
\[
 z_1=z_2=a>0,\qquad
 4(z_3-a)-\tfrac12\min_i z_i=U(z)+V(p_*)>0 .
\]
Thus $z=(a,a,b)$ with $b>a$.

Keep the tangential coordinates fixed at the general point and put
$T=\exp(-L/2)$. For any fixed $\delta\ge0$ prescribe
$s_1=T^a$, $s_3=T^b$, $\Delta=c'T^{a+\delta}$ in these frames.
Take $c'$ nonzero and different from the value of $a_1$ at the
point. The implicit function theorem gives $|s_2|\asymp T^a$,
so $x/L\to z$. The complete systems on the original side are
base point free, as are those left after removing the powers of
$\Delta$ on the added side. Thus $\Phi_g/L$ tends to $g\cdot z$
for an original ray and to $\cost(g,z)-d\delta$ for $g=q-du$.
By finite interpolation this convergence is uniform on compact
parameter sets. Superlinearity of $V$ and $\Phi_p/L\le C|p|$
allow the supremum in Lemma~\ref{lem:realization} to be taken on
one such set. Hence
\[
 \lim_{L\to\infty}L^{-h}B
 =\max_{p\in\Gamma}\{\cost(p,z)-\delta(-\ell(p))_+-V(p)\}.
\]
For $\delta=0$ this is $U(z)$. For $\delta>0$ it is strictly
smaller by uniqueness of the unperturbed maximizer $p_*$ and
$\ell(p_*)<0$. The estimates below use \eqref{eq:potential}
and integration over the normal circles.
\end{remark}

\subsection{The volume error}\label{sec:volume}
To compare $(\ddc B)^n$ with the prescribed volume we need to
estimate their difference against bounded plurisubharmonic functions.
We first fix the normalizations.

The form $\ddc\tau$ on $M$ extends to the sum of the smooth positive
curvatures of the chosen metrics on $\cO_X(D_i)$. Choose $c_\theta>0$
so that its multiple $\theta$ has $\int_X\theta^n=1$, and write
$\tau_0=c_\theta\tau$. Thus $\theta|_M=\ddc\tau_0$.
The notation $C$ in estimates denotes a constant independent of the
large scale. We write $\omega_B=\ddc B$ and
$D_t=\{x\in C:r(x)<t\}$. For an outer domain $G_L$ we only require
\begin{equation}\label{eq:outershape}
                    V_{L-C}\subset G_L\subset V_{L+C}.
\end{equation}
\begin{proposition}\label{prop:pair}
The measures $\omega_B^n$ and $c\,d\mu$ both have mass
$c_0|K|L^m+O(L^{m-1/2})$ on $V_L$. For a plurisubharmonic function
$Q$, $|Q|\le A$, smooth on a neighborhood of the region of integration,
\begin{equation}\label{eq:pair}
 \left|\int\chi Q\,(\omega_B^n-c\,d\mu)\right|\le C A L^{m-1/2}.
\end{equation}
Here either $\chi$ is a fixed Lipschitz function of $v/L$ supported
in $[0,b]$ with $Q$ defined on $V_{b'L}$, $b'>b$, or the integral is
over $G_L$ with $\chi=1$ and $Q$ defined there. Continuous locally
uniform limits of such functions satisfy the same estimate.
For a bounded Lipschitz function $\psi$ on a fixed box,
\begin{equation}\label{eq:pushmass}
 \int_{V_{aL}}\psi(x/L)\,\omega_B^n
    =c_0 L^m\int_{D_a}\psi\dx+O_a(\|\psi\|_{\rm Lip} L^{m-1/2})
\end{equation}
for fixed $a>0$, and likewise for $c\,d\mu$. Here the norm includes
the supremum.
\end{proposition}

\subsubsection*{Moving forms on a resolution}
Write $h_g=(h_{gj})_j$ for the original vector of sections in
\eqref{eq:ray}. For an added ray $g=q-du$, let $F_g$ be a local
equation of its common divisorial part and write $h_g=F_g\widetilde h_g$.
At the generic point of $Y$ put $D_g=N_gd$. By the horizontal order
calculation in Proposition~\ref{prop:integer}, each entry there is
divisible by $(f^*t_C)^{D_g}$. Some quotient is a unit. Indeed, for
the divisible multiple chosen in \eqref{eq:ray} the system on $B_i$
in \eqref{eq:integer} has a section nonzero at the generic point
of $Y$, by the moving part description in Section~\ref{sec:strata}.
Since $f^*t_C|_{B_i}$ has order one, its lift has order exactly $D_g$.
Consequently $F_g$ is $(f^*t_C)^{D_g}$ up to a unit there.
We use $\widetilde h_g$ for the projective map and $h_g$ for
$\Phi_g$. In local frames this distinction is expressed by
\begin{equation}\label{eq:unreduced}
 \Phi_g=\frac1{N_g}\left(\log|F_g|^2+
        \log\sum_j|\widetilde h_{gj}|^2
              -\log|\mathbf s^{N_gq}|^2\right)+\text{constant}.
\end{equation}
For example the fixed factor in \eqref{eq:cubicfactor} accounts
for the whole vanishing order in the numerator.

Principalize the product of the base ideals of the $\widetilde h_g$
on the added side and the $h_g$ on the original side, with ordered
boundary $D_i$, by \cite[Definitions~65--66 and Theorem~69]{Kollar}
with marking one. The controlled transform
ends with order less than one and the extracted divisors together with
the boundary have normal crossings. Each factor is invertible once
their product is, by multiplying all the other factors and dividing
by a generator. We denote the resulting model by
$\pi:\widehat X\to X$. The product is a unit at the generic
point of $Y$, so every blowup is an isomorphism there. A centre
contained in $l$ strict boundary components has codimension at least
$l+1$. Otherwise it would be a component of their intersection.
Inductively every such intersection is the strict transform of the
original irreducible stratum, whose generic point is outside the
centres since the stratum contains $Y$.
Indeed, in local coordinates adapted to the centre and the
boundary, a blowup chart meeting the intersection of the specified
strict transforms uses an exceptional coordinate other than the
corresponding boundary coordinates.
These charts restrict to the blowup charts of the stratum along the induced centre.
In particular $\widehat Y=\bigcap\widehat D_i$ is a smooth birational
model of $Y$. The order of $\pi^*\Omega$ on a new exceptional divisor
is at least $\operatorname{codim}(\text{centre})-1-l\ge0$.

Let $\Theta_g$ be the pullback of the Fubini--Study form of the moving
system divided by $N_g$, normalized to represent $2\pi$ times the
moving class. If $p=b+\sum c_g g$ in one cone with $b\in\mathcal L$,
then off the zero and pole sets
\begin{equation}\label{eq:moving}
 \ddc\Phi_p=\Theta_p=\sum c_g\Theta_g,\qquad
           \int_{\widehat Y}\Theta_p^k=(2\pi)^k\W(p).
\end{equation}
For the differential identity we work off all fixed divisors,
where their local logarithms have zero complex Hessian. On the
original side the intersection identity follows from \eqref{eq:common}.
On an added ray the rational map of $\widetilde h_g$ on $Y$ agrees
generically with that obtained by dividing $h_g|_{B_i}$ by
$s_i^{D_g}$ before restriction to $Y$. Indeed the two vectors differ
generically by the same nonzero scalar in each entry, by
\eqref{eq:linear} and the order of $F_g$. On a common resolution the
two morphisms agree, hence their hyperplane pullbacks agree. For a
rational combination in one cone, take divisible products. On the
added side first restrict the numerators to $B_i$ and divide out the
total prescribed power of $s_i$, as in \eqref{eq:integer}. The product
and complete systems at this stage have comparable squared norm sums
on $B_i$ by the chamber comparison of Section~\ref{sec:comparison}.
They are generically nonzero on $Y$. Restricting these inequalities
to $Y$ and pulling them to a common resolution gives identical
orders at each prime divisor. The moving classes therefore agree.
Apply \eqref{eq:integer} and
\eqref{eq:negativecone}, then use continuity for real $p$.
For ordered $k$-tuples in a cone write
\begin{equation}\label{eq:weights}
 T_I=\prod_{g\in I}\Theta_g,\quad w_I=(2\pi)^{-k}\int_{\widehat Y}T_I,
 \quad b_I(p)=\frac{w_I\prod_{g\in I}c_g}{\W(p)}\quad(w_I>0).
\end{equation}
On cone interiors these numbers are nonnegative and sum to one.
Terms with $w_I=0$ vanish on $\widehat Y$. Away from it we discard
them only in lower bounds.

\subsubsection*{Integration in the coordinates of a cone}
Work near $\widehat Y$ with normal variables
$z_j=\exp(-\rho_j/2+\ii\varphi_j)$, and tangential coordinates $\xi$.
Use positive logarithmic depths $\hat x_j$ for $\widehat D_j$ and $e'_l$
for the other divisors in the principalization, and put $J_0=1+\sum e'_l$.
In these charts
\[
 x_i\circ\pi=\hat x_i+\sum_l a_{il}e'_l+O(1),\qquad
 \hat x_i=\rho_i+O(1),\qquad a_{il}\ge0 ,
\]
with smooth remainders. The other divisors through the chart are
tangential coordinate hyperplanes. Pull back the original numerator
$h_g$ in \eqref{eq:unreduced}, including $F_g$. For an added ray
write in local frames, with $D=D_g$,
\[
                  \pi^*h_g=\sum_{|\nu|=D}z^\nu h_\nu(z,\xi).
\]
This is a vector identity. The lower normal Taylor coefficients
vanish on a dense open set of $\widehat Y$ and hence identically.
By \eqref{eq:linear} the degree $D$ part at the generic point is
a nonzero vector times the $D$-th power of a linear form with all
coefficients nonzero. Thus each $h_{De_i}(0,\xi)$ has an entry
which is not identically zero. For each original ray select a
nonzero entry of the constant coefficient.
Let $J_1(\xi)$ be one plus the sum of positive logarithms of reciprocal
absolute values of these selected coefficients and the tangential
divisor coordinates. It is locally integrable. Use a finite cover by
smaller charts and set $M_L=\sqrt L$.

Where $J_1\le M_L$, $\rho_i\ge C_1M_L$ and
$\rho_j-\rho_i\ge C_1 M_L$ for $j\ne i$, divide $\pi^*h_g$ for each
added ray by $z_i^D$. The vector thus obtained is $h_{De_i}(0,\xi)$
plus $O(\exp(-C_1 M_L/2))$, also after taking first normal logarithmic
and angular derivatives of the difference. The leading vector has
norm at least $\exp(-CM_L)$. In particular the logarithm of the
squared numerator norm divided by $N_g$ is $-d\rho_i+O(M_L)$.
The denominator contributes $q\cdot\rho+O(M_L)$ after subtraction,
so the linear term is $g\cdot J\rho$. On the original side it is
$g\cdot\rho$. Taking $C_1$ large gives
\begin{equation}\label{eq:depth}
 Z_\alpha=J_a\rho+O(M_L),\quad
 D_\rho Z_\alpha=J_a+O(\e^{-c'M_L}),\quad
 D_\varphi Z_\alpha=O(\e^{-c'M_L}),
\end{equation}
where $J_a=I$ or $T_i^{-t}$ on the chosen sector.
First tangential derivatives are bounded by $\exp(C'M_L)$ with $C'$
independent of $C_1$. These estimates hold simultaneously for the
finitely many systems. In particular $|v-r(\rho)|\le C M_L$ there.

For a real variable $z'\in D_L$ remove the strips
$z'_i<C_2M_L$ and $|z'_i-z'_j|<C_2M_L$. Pick the cone containing
$\Pi(z'/L)$ in its interior. The excluded cone boundaries have null
preimage by \eqref{eq:transport}. For fixed $\xi,\varphi$ solve
\[
           J_a^{-1} Z_\alpha=z',\qquad \hat x=z'
\]
separately, obtaining $\rho^\alpha(z')$ and $\rho^0(z')$ at distance
at most $CM_L$ from $z'$. For $C_2$ sufficiently large this follows by
contraction on the box of that radius using \eqref{eq:depth}.
On each fixed sector the inverses can be defined before imposing the
parameter condition, on the convex region with a prescribed minimum
and the indicated gaps from it. They and their linear interpolations
have derivative $I+O(\e^{-c'M_L})$, hence are injective there.
At the first inverse $v=r(z')$ by \eqref{eq:realization}, and the
images for different cones are disjoint by uniqueness.

Put $\Xi_\alpha=\prod_j\ii\partial Z_{\alpha,j}\wedge\bar\partial Z_{\alpha,j}$.
In the region of \eqref{eq:realization}, with $z=Z_\alpha/L$ and
$p=DU_a(z)$, we have
\begin{align}
 \ddc(B/L^h)&=L^{-2}\sum_{i,j}(U_a)_{ij}(z)
       \ii\partial Z_{\alpha,i}\wedge\bar\partial Z_{\alpha,j}
                         +L^{-1}\Theta_p,\label{eq:split}\\
 L^n(\ddc(B/L^h))^n&\ge\frac{n!}{k!}\det D^2U_a(z)
                       L^{-m}\Xi_\alpha\wedge\Theta_p^k .\label{eq:term}
\end{align}
The coefficient is $\binom nm m!$. Since $|\det J_a|=1$,
$\Xi_\alpha\wedge T_I$ in these variables equals
$\dd z'\dd\varphi\,T_I|_{\widehat Y}$ up to an error bounded by
$C\e^{-c'M_L}\dd z'\dd\varphi\,dV_\xi$ for smooth coordinate volume
$dV_\xi$. Indeed a tangential differential used in place of a normal
logarithmic differential requires a normal differential of a smooth
form, gaining $\exp(-\min\rho_j/2)$, which absorbs the tangential
derivative bound by the choice of $C_1$.

Using $\det D^2U_a=\sigma/\W(p)$ and \eqref{eq:weights}, the lower
bound for $\omega_B^n$ after discarding the zero terms has leading
measure
\begin{equation}\label{eq:lower}
     \frac{n!\sigma}{k!}\dd z'\dd\varphi
            \sum_{I:w_I>0} b_I(\Pi(z'/L))\frac{T_I|_{\widehat Y}}{w_I}.
\end{equation}
Use a partition of unity evaluated at the actual inverse point before
replacing it by its restriction to $\widehat Y$. The replacement has
exponentially small error. This selects positive measures on smooth
open subsets of $M$ and requires no pullback of a singular measure.
The strips have volume $O(L^{m-1}M_L)$, while the tangential set
$J_1>M_L$ costs $O(L^m/M_L)$ by integrability. Restoring them in
\eqref{eq:lower} gives $c_0|K|L^m$ by \eqref{eq:constants}.
In detail, the retained lower measure, including the partition
at the inverse points, has mass at least
$c_0|K|L^m-CL^{m-1/2}$ on $V_L$. It is dominated by
$\mathbf1_{V_L}\omega_B^n$. Subtracting its mass from
\eqref{eq:upper} bounds the remaining positive measure by
$CL^{m-1/2}$ in total variation. This argument also controls
any mass carried by the omitted ties and walls.

For $c\,d\mu$ at $\rho^0$ the corresponding leading measure is
$c\dd z'\dd\varphi\,\pi_{\widehat Y}^*d\nu$. Each normal pole gives
$\dd\rho_j\dd\varphi_j$ as a positive measure. Terms missing one
complete pole and charts away from $\widehat Y$ cost $O(L^{m-1})$
since $\hat x_i\le CL$ on the box. The change between $v<L$ and
$r(z')<L$ costs $O(L^{m-1}M_L)$ by homogeneity and \eqref{eq:depth}.
This proves the mass statements and \eqref{eq:pushmass}, since
$|x-z'|\le CM_L$ on the retained sets.

\subsubsection*{Translation along logarithmic cylinders}
We prove the signed estimate \eqref{eq:pair}. For a subharmonic $f$
bounded by $A$ on $(a-2,b+2)\times S^1$,
\begin{equation}\label{eq:cyl}
       \int_{[a,b]\times S^1}(|f_s|+|f_\varphi|)\dd s\dd\varphi\le CA .
\end{equation}
First let $f$ be smooth.
The circle mean is convex, with variation at most $4A$, and its end
slopes bound $\int_{[a-1,b+1]\times S^1}\Delta f\le CA$.
On each end strip test with $\zeta^2(f+A)$ for a compact cutoff in a
slightly larger strip. Integration by parts gives
$\int\zeta^2|\nabla f|^2\le4\int(f+A)^2|\nabla\zeta|^2$.
Cutting $f$ off in these strips therefore gives a compactly supported
$g$ with $\|\Delta g\|_1\le CA$. On the full cylinder
$g-\avg_{S^1}g=K_0*\Delta g$, where
$K_0=(2\pi)^{-1}\log|1-\exp(-|s|+\ii\varphi)|$ by Fourier expansion.
Its gradient is integrable, proving \eqref{eq:cyl} in the smooth
case. For bounded subharmonic $f$, convolve in the two variables
on the cylinder with end margins reduced from $2$ to $3/2$.
The preceding estimates hold there with a uniform constant by
using slightly narrower strips. The cutoff energy inequality on
each fixed compact subcylinder gives weak $W^{1,2}$ compactness.
The convolutions converge locally in $L^1$ to $f$, so lower
semicontinuity gives \eqref{eq:cyl} for its weak derivatives.
Rescaling to $\rho=-2s$ only changes the end margins by a fixed factor.

Replace $\chi$ by the common cutoff in $r(z')/L$. For $G_L$ cut off
at $L-C_3M_L$ with transition width $M_L$, leaving sufficient room
inside \eqref{eq:outershape}. The preceding estimates bound the cost
by $CA L^{m-1/2}$. In \eqref{eq:lower} move $\widehat Q=Q\circ\pi$
from $\rho^\alpha$ to $\rho^0$ keeping the coefficients fixed.
The fundamental theorem of calculus and the bounded Jacobians of
the interpolations give an error at most
\[
 C M_L\sum_j\int|\partial_{\rho_j}\widehat Q|
                  \dd\rho\dd\varphi\,dV_\xi\le C A M_L L^{m-1}.
\]
For the last inequality sum over the finitely many cones and
minimum sectors. For fixed other variables the image to be integrated
is contained in a slice of the convex set
\[
       \rho_j\ge c'M_L\quad(1\le j\le m),\qquad r(\rho)\le L-c''M_L
\]
in the outer case. In the inner case use $r(\rho)\le(b+b')L/2$.
The nonempty slices are intervals. Since $x=\rho+O(M_L)$ there,
$v\le r(x)+C$ puts each entire normal circle and fixed end margins
inside the domain of $Q$ if $C_3$ was chosen sufficiently large.
The other $m-1$ depth variables range over a box of volume $O(L^{m-1})$.
This proves the bound by \eqref{eq:cyl}. We may now restore all
minimum-gap strips and the
cutoffs on leading coefficients, with cost $CA L^{m-1/2}$ since the
remaining tangential measures are smooth with bounded multipliers.
Only the depth cutoffs and a smooth cutoff $\eta=\eta_0(J_0/M_L)$
remain, with $\eta_0=1$ on $[0,1/2]$ and zero on $[1,\infty)$.
In particular no derivative of a reciprocal leading coefficient occurs.

\subsubsection*{Integration along the deepest stratum}
For $w_I>0$ the form
\[
 F_I=\frac{n!\sigma}{k!}\frac{T_I|_{\widehat Y}}{w_I}
                            -c\,\pi_{\widehat Y}^*d\nu
\]
has zero integral. Indeed, $\widehat Y\to Y$ is
birational and \eqref{eq:constants} gives
\[
 \frac{n!\sigma}{k!}(2\pi)^k
     =\frac{c_0}{(2\pi)^m}=c\int_Y d\nu .
\]
For a K\"ahler form $\rho_Y$ on $\widehat Y$, the Poisson equation
$\ddc\psi_I\wedge\rho_Y^{k-1}=F_I$ thus has a smooth solution.
Extend $\psi_I\rho_Y^{k-1}$ to a smooth $(k-1,k-1)$ form $\Lambda$ on
$\widehat X$. Then $(\ddc\Lambda)|_{\widehat Y}=F_I$. Write
$\widehat\Xi=\prod_j\ii\partial\hat x_j\wedge\bar\partial\hat x_j$.
Smooth extension changes the integral by at most $CA L^{m-1}$,
as every error loses a complete normal pole. It remains to bound
$\int\eta\,b(\hat x)\widehat Q\,\widehat\Xi\wedge\ddc\Lambda$,
where $b$ includes the depth cutoffs and one bounded coefficient
from \eqref{eq:lower}. For $T=\widehat\Xi\wedge\Lambda$ and smooth
$b$, $d\hat x_j\wedge T=\dc\hat x_j\wedge T=0$, so
\begin{equation}\label{eq:transfer}
 \ddc(bT)=b\,\ddc T-\sum_j b_j\,\ddc\hat x_j\wedge T,
                   \qquad b_j=\partial_j b .
\end{equation}
In fact $\dc(bT)=b\dc T$ and
$d\hat x_j\wedge\dc T=-\ddc\hat x_j\wedge T$.
The products with the depth and tangential cutoffs have compact
support away from the poles. With
$R_\eta=\ddc\eta\wedge T+d\eta\wedge\dc T-d^c\eta\wedge dT$,
Stokes' theorem gives
\begin{equation}\label{eq:stokes}
 \int\eta b\,\ddc\widehat Q\wedge T
 =\int\widehat Q\left(\eta b\,\ddc T
       -\eta\sum_j b_j\,\ddc\hat x_j\wedge T+bR_\eta\right).
\end{equation}
On the depth range supporting $b(\hat x)$, and on the slightly
enlarged ranges used below, the total variation of $R_\eta$ is
$O(L^m/M_L)$. Indeed, each complete normal pair integrates over
a depth interval of length $O(L)$ there. A single tangential
logarithmic pole is integrable, and a pair in the same complex variable
has integral $O(M_L)$ multiplied by $M_L^{-2}$. The curvatures
$\ddc e'_l$ are smooth off their divisors. Every derivative of
$\widehat\Xi$ loses at least one complete normal pole.

First use a slightly larger nonnegative cutoff with derivative bounded
by $C/M_L$, and take $\Lambda=\widehat\theta^{k-1}$ for a fixed K\"ahler
form on the model. Such cutoffs follow by convolution at a small
multiple of $M_L$, with cost $O(M_L/L)$ in the inner radial cutoff.
Positivity and \eqref{eq:stokes} give
\[
 \int_{\supp(\eta b)}\ddc\widehat Q\wedge\widehat\Xi
                     \wedge\widehat\theta^{k-1}
               \le CA(L^{m-1}+L^m/M_L).
\]
This controls the left side for general $\Lambda$. For the $b_j$ terms
use the inverse of $D_\rho\hat x$ and integrate by parts once in $\rho$.
Explicitly, writing the smooth density factor including the partition
and $\eta$ as $a$, the integral is
\[
 \int\widehat Q\, a\, b_j(\hat x)
   =-\sum_l\int b(\hat x)\partial_{\rho_l}
        \big(\widehat Q\,a\,(D_\rho\hat x)^{-1}_{lj}\big),
\]
in product coordinates with no endpoint term by the cutoffs.
The derivative on $\widehat Q$ costs $CA L^{m-1}$ by \eqref{eq:cyl},
those on smooth coefficients and the inverse gain $\e^{-\rho_l/2}$,
and those on $\eta$ obey the preceding tangential estimates.
The bound depends only on $\|b\|_\infty$. Convolve $b$ in the
$\hat x$ variables, keeping its support within slightly larger
cutoffs. First perform the preceding integration by parts for
each convolution. The resulting integrands involve only the
undifferentiated convolutions. Since $\rho\mapsto\hat x$ is a
local diffeomorphism on these charts, the preimage of the set of
non-Lebesgue points has measure zero by change of variables and
Fubini. The integrable bounds just proved give convergence at
fixed $L$. Equations \eqref{eq:transfer} and
\eqref{eq:stokes} prove \eqref{eq:pair} since $M_L=\sqrt L$.
This finishes the proof of Proposition~\ref{prop:pair}.

\section{Dirichlet estimates and compactness}\label{sec:dirichlet}

We solve the complex Monge--Amp\`ere equation on an exhaustion
of $M$, allowing the right hand side to vary in an outer annulus.
The estimate in Proposition~\ref{prop:pair} controls the energy of
the difference between the solution and the comparison potential.
We then pass to the depth variables and determine the space of
tests for the limit.

\subsection{Regularization of the comparison potential}\label{sec:regularize}
On $\tau\le AL$, with a sufficiently large fixed $A$, put
\[
 R_L=\sum_i\left(\frac{x_i}{L}+\frac{x_i^2}{2L^2}\right),\qquad
 H_L=\ddc R_L\ge c'\left(\frac{\theta}{L}+
             \sum_i\frac{\ii\partial x_i\wedge\bar\partial x_i}{L^2}\right).
\]
Fix $A'>A$, independently of $L$. For $0\le j\le n$ and bounded
continuous plurisubharmonic functions $b_1,\ldots,b_j$ on
$\{\tau<A'L\}$,
\begin{equation}\label{eq:CLN}
 L^n\int_{\{\tau\le AL\}}\ddc b_1\wedge\cdots\wedge\ddc b_j
               \wedge H_L^{n-j}\le C_{A,A'}\prod_i\|b_i\|_\infty .
\end{equation}
For $j=0$, each term with $l$ distinct logarithmic pairs has coefficient
$O(L^{-n-l})$ and integral before that coefficient $O(L^l)$ by normal
crossings. For $j>0$ choose $j+1$ fixed levels from $A$ to a
number below $A'$, in strictly increasing order. Between successive
levels use a cutoff $\chi(\tau/L)$. Its complex Hessian is
\[
 \frac{\chi'}L\ddc\tau+
 \frac{\chi''}{L^2}d\tau\wedge\dc\tau .
\]
Both signs are bounded above by $C_{A,A'}H_L$ since
$d\tau\wedge\dc\tau\le m\sum_i dx_i\wedge\dc x_i$.
Move one $\ddc$ onto each cutoff using closedness. This reduces
the assertion to $j=0$. We reserve such a larger box whenever
we smooth a potential to be used in \eqref{eq:CLN}.

There is a smooth strictly plurisubharmonic $v_L$ on the box such that
for $B_L=C_*v_L^h$, $\omega_L=\ddc B_L$, and $\mathcal W_L=L^{-h}\omega_L$,
\begin{equation}\label{eq:sm}
 \begin{gathered}
 |B_L-B|\le\e^{-L},\qquad
 dB_L\wedge\dc B_L\le \frac h{h-1}B_L\omega_L,\qquad
 0<\omega_L^n/\theta^n\le\e^{C_A L},\\
 \mathcal W_L\ge\tfrac12\ddc(B/L^h)+\e^{-C_A'L}\theta
 \quad\text{on the interior sets specified below}.
 \end{gathered}
\end{equation}
The last inequality holds for $Z_\alpha/L$ in a fixed compact subset
of the image under $DV$ of an open fan cone, with $U_a(Z_\alpha/L)$
in a compact subinterval of $(0,C_*)$. The starting scale may
depend on these two compact sets.

Here are the choices. In finitely many fixed charts convolve $v$
at radius $\e^{-C_2 L}$, subtract $\delta_L=\e^{-C_1 L}$ times a
smooth edge cutoff which vanishes in the smaller chart and equals
one in the outer collar. Glue by the regularized maximum of width
$\delta_L/10$ (convolve the maximum in its arguments with a product
kernel). With value errors below $\delta_L/100$ the collar entries
are ignored. Convexity gives a Hessian lower bound $-C\delta_L\theta$.
Add $C'\delta_L\tau$ to leave a positive margin of size
$c'\delta_L\theta$. This uses $\ddc\tau\asymp\theta$ on $M$.
All charts have room for the convolution since the distances to
the poles are at least exponential in $-L$.
Choose first $A_3$ bounding the Lipschitz constants of $v,\tau$ by
$C\e^{A_3L}$ and then $C_1>2A_3+5$. In the indicated interior sets
the ray values divided by $L$ are bounded since $Z_\alpha/L$ is bounded.
Their defining systems thus have exponential lower norm bounds.
Up to three derivatives of the ray logarithms are bounded by
$C\e^{A_4L}$, with exponent independent of the compact subset.
The inverse chart remains in a slightly larger interior set on
sufficiently small exponential balls. By \eqref{eq:realization} and
the common interior H\"older exponent the $C^2$ convolution errors
are at most $\delta_L^2$ for a fixed sufficiently large $C_2$.
The Hessian of the regularized maximum includes a nonnegative
covariance term. The first derivative error is
$O(\delta_L(1+\e^{A_3L}))$, whose square is $o(\delta_L)$.
In differentiating $v_L^h$ use
$|a+b|^2\ge(1-\epsilon)|a|^2-\epsilon^{-1}|b|^2$ with small fixed
$\epsilon$. The normalized Hessian margin $c'\delta_L/L$ absorbs the
loss. This gives \eqref{eq:sm} by the chain rule, with the first line
on the entire box.

Both conclusions of Proposition~\ref{prop:pair} hold with $\omega_L$
in place of $\omega_B$. We first give cutoff bounds on the entire
box. By \eqref{eq:potential}, \eqref{eq:sm} and the chain rule,
$c'\le v_L\le C_A L$ and
\begin{equation}\label{eq:fullcut}
 \begin{split}
 0\le\ddc v_L&\le (C_*h)^{-1} v_L^{1-h}\omega_L,\\
 dv_L\wedge\dc v_L&\le (C_*h(h-1))^{-1}v_L^{2-h}\omega_L .
 \end{split}
\end{equation}
For a Lipschitz cutoff $\chi(v/L)$ extend $\chi$ constantly to negative
arguments and convolve $s\mapsto\chi(s/L)$ in $s$ with a fixed smooth
probability kernel of support in $[-1,1]$. The resulting function
$\xi_0$ has $|\xi_0'|+|\xi_0''|\le C/L$. With $\xi=\xi_0(v_L)$
we have $\|\xi-\chi(v/L)\|_\infty\le C/L$. Since $1<h<2$,
\eqref{eq:fullcut} yields
\[
 \pm\ddc\xi\le C(L^{h-1}+L)\mathcal W_L,\qquad
 d\xi\wedge\dc\xi\le C\mathcal W_L .
\]
These estimates include the part where $v_L/L$ tends to zero.
If instead the first two derivatives of a cutoff in $v_L$ are
bounded and vanish outside $\{c'L\le v_L\le C'L\}$, then
\eqref{eq:fullcut} bounds both expressions by $CL^2\mathcal W_L$.
For a compactly supported product $\xi Q$, closedness gives
\begin{equation}\label{eq:transferB}
 \int \xi Q(\omega_L^n-\omega_B^n)=
 \int (B_L-B)\ddc(\xi Q)\wedge\sum_{j<n}\omega_L^j\omega_B^{n-1-j}.
\end{equation}
Write $T=\sum_{j<n}\omega_L^j\omega_B^{n-1-j}$ and $|Q|\le A_Q$.
The bound $\int\mathcal W_L\wedge T\le C L^{m-h}$ on the box
follows from \eqref{eq:CLN} applied to $B_L/L^h,B/L^h$.
Take a larger nonnegative cutoff $\xi_1$ equal to one near
$\supp\xi$, with the same $CL^2\mathcal W_L$ bounds and compact
support in the domain of $Q$. Integrating by parts against $\xi_1$
first with $Q$, then with $(Q+A_Q)^2$, gives
\[
 \int\xi_1\ddc Q\wedge T\le C A_Q L^{m-h+2},\qquad
 \int\xi_1 dQ\wedge\dc Q\wedge T\le C A_Q^2 L^{m-h+2}.
\]
For the second inequality use
$\ddc(Q+A_Q)^2\ge2dQ\wedge\dc Q$. The terms involving $d\xi$ in
\eqref{eq:transferB} are bounded by Cauchy--Schwarz using these
bounds. Thus its right hand side is $O(A_Q\e^{-L} L^{m-h+2})$.
The error from changing the cutoff in value is $O(A_Q L^{m-1})$
by \eqref{eq:CLN}.

For $G_L$ first use a cutoff in $v_L$ supported in $V_{L-C}$,
equal to one on $V_{L-C-4}$, with room for $\xi_1$ in $V_{L-C}$.
The remaining collar is contained in $\{|v-L|\le C+4\}$.
Apply \eqref{eq:transferB} with $Q=1$ to a slightly larger collar
cutoff, now on the whole box. The mass asymptotics for $\omega_B^n$
at the two enlarged radii bound the $\omega_L^n$-mass of the
collar by $O(L^{m-1/2})$. This proves \eqref{eq:pair} for $\omega_L$.
For \eqref{eq:pushmass} smooth $\psi$ at width $L^{-1}$ after
Lipschitz extension. Its first derivatives are bounded and its
second derivatives are $O(L)$ for unit Lipschitz norm. Both signs
of the complex Hessian of the resulting function of $x/L$ and its
squared gradient are bounded by $C(1+L)H_L$. Apply
\eqref{eq:transferB} with this function in place of $Q$ and a collar
cutoff at $aL$, using \eqref{eq:CLN} for the additional factor $H_L$.
The value error and the collar cost are as before.

\subsection{A comparison estimate}
Suppose $G\Subset\{\tau<AL\}$, $P_1,P_2$ are smooth plurisubharmonic
in $G$, continuous up to its boundary and $P_1\le P_2+t$ there.
Let $e$ be zero off the strict comparison set and satisfy
\[
 e\theta^n=\mathbf1_{\{P_1>P_2+t\}}
               ((\ddc P_2)^n-(\ddc P_1)^n)_+,\qquad e\le\e^{C_0 L}.
\]
Then
\begin{equation}\label{eq:cmp}
     \sup_G(P_1-P_2)\le t+C L(1+\int_X e\theta^n)^{1/n}.
\end{equation}
Use the normalization $\theta|_M=\ddc\tau_0$ from
Section~\ref{sec:volume}.
For smooth $0<f\le\e^{C_1 L}$ with $\int_X f\theta^n=1$,
apply \cite[Theorem~1]{Yau1978} with $F=\log f$ to obtain
$(\theta+\ddc v')^n=f\theta^n$, $\sup_X v'=0$.
The fixed-background exponential integral in \cite[Theorem~1.2]{GL}
gives $m_s=\int_{\{v'<-s\}}f\theta^n\le C\exp(C_1 L-\alpha s)$.
For $0<m_s<1/4$ choose $0\le\chi\le1$ supported in $\{v'<-s\}$,
equal to one for $v'\le-s-a/2$, and solve the same compact problem
for $w$ with density $(\chi f+m_s)/Z$, $Z=\int_X(\chi f+m_s)\theta^n
\le2m_s$, and supremum zero. Put $\delta=(4m_s)^{1/n}<1$.
At a positive maximum of $-s-a/2+\delta w-v'$ we have $\chi=1$ and
\[
 \theta+\ddc v'\ge \delta(\theta+\ddc w)+(1-\delta)\theta,\qquad
 f\ge \delta^n(f+m_s)/Z\ge2f ,
\]
a contradiction. On $\{v'<-s-a\}$ this gives $w<-a/(2\delta)$.
The same exponential integral, now applied to $w$, gives
\[
           m_{s+a}\le C\exp(C_1 L-c'a m_s^{-1/n}).
\]
Starting at $s=C_2 L$ the steps $a=C_3m_s^{1/n}(L+|\log m_s|)$
halve the mass and sum to $O(L)$, proving $v'\ge-CL$.
Both applications have smooth positive normalized density.

Approximate $e$ in $L^1$ by smooth $0\le e_j\le2\e^{C_0L}$. Use the
first compact problem with $f=(1+e_j)/Z_j$, $Z_j=\int(1+e_j)\theta^n$.
The functions $b_j=Z_j^{1/n}(v'_j+\tau_0-C_4L)$ on $G$ are nonpositive,
bounded below by $-CL Z_j^{1/n}$, with $(\ddc b_j)^n=(1+e_j)\theta^n$.
For $\epsilon>0$ put $E_j=\{P_1+b_j>P_2+t+\epsilon\}\Subset G$.
Comparison gives
\[
 \int_{E_j}((\ddc P_1)^n+(1+e_j)\theta^n)\le\int_{E_j}(\ddc P_2)^n .
\]
Indeed for the difference $w=P_1+b_j-P_2-t-\epsilon$ test
$\ddc w\wedge T$ against a nondecreasing approximation $\chi(w)$ of
$\mathbf1_{\{w>0\}}$, with $T$ the sum of mixed powers. The integral
is $-\int\chi'(w)dw\wedge\dc w\wedge T\le0$ with compact support.
Thus $\int_{E_j}\theta^n\le\|e-e_j\|_1$. Failure of \eqref{eq:cmp}
would put a fixed open ball in all large $E_j$ for some $\epsilon>0$.

\subsection{The outer domains and solutions}
Fix $0<r_-<r_+<1$ and a finite family of smooth functions $F_j$ compactly
supported in $\inter C\cap\{r_-<r<r_+\}$. They will be chosen in
Section~\ref{sec:response}. Write $F^a=\sum a_jF_j$, $|a|\le1$.
Fix for the moment $0<\lambda<\min(1/4,m/n)$ and put
\begin{equation}\label{eq:powers}
 \begin{gathered}
   \gamma=h-\lambda,\quad\beta=h-\frac{2\lambda}{n+2},\qquad
   D_0=m+2\gamma-h>m+h-\tfrac12,\\
   1+(m+2\gamma-2\beta)/n=\beta,\quad
   2(\beta-\gamma)=n(h-\beta)<\tfrac12,\qquad 1<\gamma<\beta<h .
 \end{gathered}
\end{equation}
For every large $H$ set $b_H=C_*H^h$. There are domains
$G_H=\{\rho_H<0\}$ as in \eqref{eq:outershape} with
\begin{equation}\label{eq:rho}
 |\rho_H-B+b_H|\le C,\quad \ddc\rho_H\ge\theta/H,\quad
 \|\rho_H\|_{C^3}\le\e^{CH},\quad
                      \inf_{\partial G_H}|d\rho_H|_\theta\ge\e^{-CH}.
\end{equation}
Indeed apply the preceding chart smoothing directly to $B$ with edge
coefficient $H^{-1}$, leaving lower bound $2\theta/H$.
Perturb the result minus $b_H$ by $\sum t_j f_j$, where fixed smooth
functions span the space of values and real first derivatives at every
point, and the $t_j$ are independent uniform variables on $[-c'/H,c'/H]$.
At each point a uniformly invertible minor gives probability at most
$C(H\delta)^{2n+1}$ that the sum of the absolute value and gradient
norm is below $2\delta$. On $\tau\le AH$ take a net of mesh
$\delta\e^{-C_5H}$, with at most $C\delta^{-2n}\e^{2n C_5H}$ points.
Take $C_5$ larger than the derivative and distance exponents. The union
bound with $\delta=\e^{-C_6H}$, $C_6>2nC_5+1$, gives \eqref{eq:rho}.
For large fixed $A$ the outer portion of the box has positive defining
function by \eqref{eq:potential}. Take all components of the sublevel set.

On this fixed domain solve
\begin{equation}\label{eq:dir}
 \eta=\ddc P_{H,a}>0,\qquad \eta^n=c(1+H^{-\lambda}F^a(x/H))d\mu,
                    \qquad P_{H,a}|_{\partial G_H}=b_H .
\end{equation}
The perturbation lies where $c_vr_-H<v<(1+r_+)H/2$ for large $H$
and the parenthesis lies in $[1/2,2]$. The density relative to $\theta^n$
is smooth, positive, bounded below and at most $\e^{CH}$.
The function $b_H+\e^{C'H}\rho_H$ is a strict subsolution.
Apply \cite[Theorem~1.1]{GuanLi2010} with background $\theta$,
zero initial form and twice our potential, boundary value and
subsolution, since the convention there is $\ii\partial\bar\partial/2$.
Comparison gives uniqueness and continuity in $a$ at fixed $H$ by
multiplying $P_{H,a}-b_H$ by $1\pm C H^{-\lambda}|a-a'|$.
Write $P_H$ for any of these solutions until the parameter is fixed.

\subsection{Energy and the two exponents}
For $u_L=P_H-B_L$ write
\[
 T_L^0=\sum_{j=0}^{n-1}\eta^j\wedge\omega_L^{n-1-j},\quad
 E_L(w,G)=\int_G dw\wedge\dc w\wedge T_L^0,\qquad
 Y_j(G)=\int_G u_L^2\eta^j\wedge\omega_L^{n-j}.
\]
All constants below are uniform in $a$. We claim
\begin{equation}\label{eq:outer}
 \int_{G_H}|u_H|^2(\eta^n+\omega_H^n)\le CH^{m+2\gamma},
                 \qquad \sup_{G_H}|u_H|\le CH^\beta .
\end{equation}
First \eqref{eq:cmp} in both directions gives $\sup|u_H|\le CH^h$,
since the two masses are $O(H^m)$ and the boundary error is bounded.
Choose a constant $A$ strictly exceeding that error. Then
$w=\operatorname{sgn}(u_H)(|u_H|-A)_+$ has compact support.
For any smooth plurisubharmonic $0\le Q\le A'$ and $T$ closed positive
of bidegree $(n-1,n-1)$ with smooth coefficients, compactly supported
integration by parts gives
\[
 \int w^2 Q\,\ddc Q\wedge T
   =-\int(w^2 dQ\wedge\dc Q+2wQ\,dw\wedge\dc Q)\wedge T .
\]
The first gradient integral $I$ therefore satisfies
$I\le2A'\sqrt{I\int dw\wedge\dc w\wedge T}$. Testing again with $w^2$
gives $\int w^2\ddc Q\wedge T\le4 A'\int dw\wedge\dc w\wedge T$.
Use this for $P_H,B_H$ shifted by their infima and their respective
$(n-1)$-st powers. With $E=E_H(w,G_H)$ this yields
\begin{align*}
 \int w^2(\eta^n+\omega_H^n)&\le CH^h E,\\
 E=\int w(\omega_H^n-\eta^n)
    &\le CH^{m+h-1/2}+CH^m+
                     CH^{(m+h)/2-\lambda}E^{1/2}.
\end{align*}
The equality uses $dw=\mathbf1_{\{|u_H|>A\}}du_H$ almost everywhere.
For the inequality replace $w$ by $u_H$ against $\omega_H^n-c\,d\mu$
at cost $CH^m$, apply \eqref{eq:pair} to both potentials and use
Cauchy--Schwarz for the perturbation. Hence $E\le CH^{D_0}$ and
the first estimate of \eqref{eq:outer} follows. At threshold $H^\beta$
the two comparison masses are at most $CH^{m+2\gamma-2\beta}$ by this
estimate. Now \eqref{eq:cmp} and \eqref{eq:powers} give the second.

For an unperturbed layer $V_L\Subset G_H$ assume
\begin{equation}\label{eq:bootstrap}
 \left(\frac{\int_{V_L}|P_H-B|^2d\mu}{\mu(V_L)}\right)^{1/2}
       \le K_0 L^\gamma,\qquad \sup_{V_L}|P_H-B|\le M_0 L^\beta .
\end{equation}
For $L=H$ we use \eqref{eq:outer} in its place. Set
$f_L=u_L/L^\gamma$, $\mathcal A_L=L^{-h}\eta$ and
$\mathcal T_L=\sum_{j<n}\mathcal A_L^j\mathcal W_L^{n-1-j}$.
For every $0<q<1$,
\begin{equation}\label{eq:energy}
 \begin{split}
 L^n\int_{V_{qL}}df_L\wedge\dc f_L\wedge\mathcal T_L
                &=L^{-D_0} E_L(u_L,V_{qL})\le C_{q,K_0,M_0},\\
 Y_0(V_{qL})&\le C_q(K_0+1)^2 L^{m+2\gamma}
                   +C_{q,K_0,M_0}L^{m+2\gamma+\beta-h}.
 \end{split}
\end{equation}
In particular the first constant in the second line is independent
of $M_0$. To see this take $q<q'<1$ and a cutoff $\xi$ equal to one
on $V_{qL}$ supported in $V_{q'L}$, a smooth function of $B_L/L^h$.
Then $|\ddc\xi|+d\xi\wedge\dc\xi\le CL^{-h}\omega_L$ by \eqref{eq:sm}.
For $T=\eta^j\omega_L^{n-1-j}$ write
\begin{align*}
 I_j=\int\xi^2 u_L^2\omega_L\wedge T
  &=\int\xi^2u_L^2\eta\wedge T\\
  &\quad+2\int(\xi^2 u_Ldu_L+\xi u_L^2d\xi)\wedge\dc u_L\wedge T,\\
 \int\xi^2du_L\wedge\dc u_L\wedge T_L^0
  &=\int\xi^2u_L(\omega_L^n-\eta^n)
          -2\int\xi u_L d\xi\wedge\dc u_L\wedge T_L^0 .
\end{align*}
Both identities have compact support. With $S=\sup|u_L|$ on this
support, the last term in the first identity is bounded by
$CS L^{-h/2}\sqrt{I_j E_L(u_L,V_{q'L})}$. Absorb half of $I_j$.
In the second identity write $\xi=\zeta(B_L/L^h)$ with $\zeta$
fixed, equal to one up to a little beyond $C_*q^h$ and zero
a little before $C_*(q')^h$. Set $\chi(t)=\zeta(C_*t^h)^2$.
By \eqref{eq:sm},
\[
 \|\xi^2-\chi(v/L)\|_\infty\le C\e^{-L}L^{-h}.
\]
Replacing $\xi^2$ against $u_L(\omega_L^n-c\,d\mu)$ costs at most
$C\e^{-L}L^m$ by the two mass bounds and $|u_L|\le CL^h$.
On a slightly larger layer the two potentials are separately
bounded by $CL^h$. Apply the regularized version of \eqref{eq:pair}
to each with this fixed $\chi$. This costs $CL^{m+h-1/2}$.
For $L=H$ the extra term satisfies
\[
 H^{-\lambda}\left|\int \xi^2u_H F^a(x/H)\,d\mu\right|
 \le C H^{-\lambda}\mu(G_H)^{1/2}\|u_H\|_{L^2(G_H,d\mu)}
 \le C H^{m+\gamma-\lambda}=C H^{D_0}
\]
by \eqref{eq:dir} and \eqref{eq:outer}. The last integral of the
second identity, including its factor two, is bounded by half
the left hand side plus $CL^{-h}\sum_{j<n}Y_j(V_{q'L})$ by
Cauchy--Schwarz. With arguments denoting relative radii we obtain
\begin{equation}\label{eq:iterenergy}
 Y_j(q)\le 2Y_{j+1}(q')+C_{M_0} L^\beta E(q'),\qquad
 E(q)\le C L^{D_0}+C L^{-h}\sum_{j<n}Y_j(q').
\end{equation}
All scaled mixed masses of $\mathcal A_L,\mathcal W_L,H_L$ multiplied
by $L^n$ are bounded on inner layers. Move the factors of
$\ddc(P_H/L^h)$ to successively larger cutoffs of the stated kind
and apply \eqref{eq:CLN}. The same proof allows additional bounded
plurisubharmonic potentials on the larger box, moving the factors
of $\mathcal A_L$ first.
In particular $Y_j(q')\le C L^{m+2\beta}$ at first, so the second
inequality in \eqref{eq:iterenergy} gives $E(q)\le C L^{m+2\beta-h}$.
Iterate the first inequality on nested intermediate layers, ending
with $Y_n$ controlled by \eqref{eq:dir} and \eqref{eq:bootstrap}
or by \eqref{eq:outer}. Substituting into the second gives, for
$q<q''<1$,
\[
 E(q)\le C_{q,q'',K_0}L^{D_0}
    + C_{q,q'',K_0,M_0}L^{\beta-h}E(q'').
\]
After $n$ iterations the exponent of the last term is
$m+2\beta-h+n(\beta-h)=D_0$ by \eqref{eq:powers}. Substitution
back into the bound for $Y_0$ gives a leading multiple of $Y_n$
independent of $M_0$ and a remainder of order
$L^{\beta+D_0}=L^{m+2\gamma+\beta-h}$. This proves \eqref{eq:energy}.

For later use, on unperturbed layers the second bound of
\eqref{eq:bootstrap} improves at half scale to
\begin{equation}\label{eq:supstep}
                  \sup_{V_{L/2}}|P_H-B|<M_0 (L/2)^\beta
\end{equation}
for fixed $K_0$, sufficiently large $M_0$, and then $L$ sufficiently
large. Take $F_*=3M_0L^\beta$ times a cutoff zero on $V_{L/2}$ and
one outside $V_{3L/4}$, as above. Both $B_L\pm F_*$ are plurisubharmonic
since $|\ddc F_*|\le C M_0L^{\beta-h}\omega_L$. Compare $P_H$ with
$B_L+F_*$ and $B_L-F_*$ with $P_H$ at threshold $\delta M_0L^\beta$.
The strict sets lie in $V_{3L/4}$ where $|u_L|$ exceeds that threshold.
Use $Y_0$ and $Y_n$ there in \eqref{eq:cmp}. The supremum divided
by $L^\beta$ is bounded by
$\delta M_0+C((K_0+1)/(\delta M_0))^{2/n}+o(1)$.
Take $\delta<2^{-\beta}/4$ and then enlarge $M_0$.

\subsection{Compactness of the rescaled errors}\label{sec:compact}

Let $G$ denote the almost everywhere density of the distributional
Hessian $D^2U$ in $\inter C$. It is positive definite almost everywhere
by Proposition~\ref{prop:transport} and \eqref{eq:J}. Write
$e(f)=Df^t G^{-1}Df$ for the energy density in the real variables.

\begin{proposition}\label{prop:compact}
Let $L\to\infty$ along unperturbed layers satisfying
\eqref{eq:bootstrap}, or let $L=H\to\infty$ with \eqref{eq:dir}.
After passage to a subsequence there is
$f\in L^2(D_1)\cap W^{1,1}_{\loc}(D_1\cap\inter C)$ such that
for $q<1$,
\begin{equation}\label{eq:moments}
 \int_{D_q} e(f)\dx\le C_q,\qquad
 L^{-m}\int_{V_{qL}} f_L^j\,d\mu\longrightarrow
                 c_Y\int_{D_q} f^j\dx,\quad j=0,1,2 .
\end{equation}
The convergence in logarithmic charts specified below is strong in
$L^2$. In the unperturbed case $\int_{D_1} f^2\le K_0^2|K|$.
In the outer case
\begin{equation}\label{eq:trace}
                    \int_{D_1}\frac{f^2}{C_*-U}\dx<\infty .
\end{equation}
\end{proposition}
\begin{proof}
Work first in the original charts of $Y$, with defining coordinates
$w_i$, tangential ball $B'$ and variables
\[
 z_i=-L^{-1}\log|w_i|^2,\quad \varphi_i=\arg w_i,\quad
 dm=\dd z\dd\varphi\,dV_\xi,\quad b_L'=N_0\log L/L .
\]
Here $N_0$ is a fixed positive constant. On $z_i\ge b_L'/2$ the measure $L^{-m}d\mu$ is uniformly comparable
to $dm$ and tends in density to $\dd z\dd\varphi\,d\nu$. For
$q<q'<q''<1$ cover $\cl D_q$ by finitely many relative rectangles
slightly enlarged inside $D_{q'}$. The entire product with $B'$ and
the circles is in $V_{q''L}$ for large $L$, by \eqref{eq:potential}.
In taking second moments one may replace $V_{qL}$ by $r(x)<qL$.
Indeed the symmetric difference has $\mu$-mass $O(L^{m-1/2})$ by
the depth estimates in Section~\ref{sec:volume}, or by inclusion
$\{r(x)<qL-C\}\subset V_{qL}$ and the two mass asymptotics.
For the latter argument, if $A=\{r(x)<qL-C\}$ and
$E=\{r(x)<qL\}$, then
\[
 \mu(V_{qL}\mathbin{\triangle}E)
 \le \mu(V_{qL})+\mu(E)-2\mu(A)=O(L^{m-1/2}).
\]
Here the mass for a sublevel of $r(x)$ follows by integration in
the original normal coordinates. Bounded shifts of the depths
cost $O(L^{m-1})$ by homogeneity and the Lipschitz bound for $r$.
In particular this replacement uses no uniform reverse inequality
in \eqref{eq:potential}.
Deleting the sets with some depth below $N_0\log L+O(1)$ costs
$O(L^{m-1}\log L)$ in mass. Since $\|f_L\|_\infty\le CL^{\beta-\gamma}$
on the layers in question, the normalized loss tends to zero by
\eqref{eq:powers}. We work on the remaining rectangles down to $b_L'$.

Let brackets denote probability average on $B'$ and all normal circles.
Set $F_L=L^{-h}\langle P_H\rangle$, $M_L'=\langle f_L\rangle$,
$e_L=L^h\langle|\partial f_L|_\eta^2\rangle$. The term
$\eta^{n-1}$ in \eqref{eq:energy}, with \eqref{eq:dir}, gives
$\int e_L\dd z\le C_{q''}$. Denote by $g^{\log}$ the block of $\eta$
in the frame $w_i\partial_{w_i}$. The identity
$w_i\partial_{w_i}=-L^{-1}\partial_{z_i}+(2\ii)^{-1}\partial_{\varphi_i}$
and integration of every angular derivative give
\begin{equation}\label{eq:slices}
 D^2F_L=L^{2-h}\langle\operatorname{Re}g^{\log}\rangle,\qquad
       |b\cdot DM_L'|^2\le4 e_L\, b^tD^2F_L b\quad(b\in\R^m).
\end{equation}
The inequality follows by duality for $\eta$ and Cauchy--Schwarz
on the slice. In particular $F_L$ is jointly convex.

On the enlarged rectangles $F_L\to U(z)$ uniformly, including as
some coordinates approach zero. For any convergent sequence of such
$z$, all the $w_j$ tend to zero. Take a subsequence on which
$\exp(-L(z_j-\min_i z_i)/2)$ all converge. Divide the original
vector $h_g$ of order $D=D_g$ in \eqref{eq:unreduced} by
$\exp(-LD\min_i z_i/2)$. Its limiting vector is a
trigonometric polynomial with a nonzero pure coefficient for almost
every tangential point, since one limiting radius is one. Thus the
vector is nonzero for almost all angles. Original rays use generic
nonvanishing on $Y$. There are only finitely many rays. Interpolation
and \eqref{eq:potential} give $B/L^h\to U$ almost everywhere along
the subsequence, with a uniform upper bound. Averaging and using
$\beta<h$ gives the assertion by the sequential criterion.

We next control oscillation in the averaged variables. Write
$\Xi=\prod_i\ii\partial x_i\wedge\bar\partial x_i$. The mixed mass
bound after \eqref{eq:iterenergy} applied to $\mathcal A_L H_L^{n-1}$
gives
\[
        \int_{V_{q''L}}\eta\wedge\Xi\wedge\theta^{k-1}
                              \le C L^{h+m-1}.
\]
Indeed $H_L^{n-1}\ge c'L^{-2m-k+1}\Xi\wedge\theta^{k-1}$.
Adjust each tangential vector to the common kernel of $\partial x_i$
by a bounded combination of logarithmic normal vectors, since the
normal coefficient matrix tends to $-I$. On that kernel the preceding
integral controls its trace times $L^m dm$ up to a fixed factor.
By the one-dimensional slope bounds from \eqref{eq:slices} on the
larger rectangles,
\[
 \int\tr g^{\log}dm\le C L^{h-2}/b_L',\qquad
 \int\tr_\xi\eta\,dm\le C(L^{h-1}+L^{h-2}/b_L').
\]
Cauchy--Schwarz with $\int e_L\le C$ and the $L^1$ Poincar\'e inequality
on the fixed product of $B'$ and the circles now give
\begin{equation}\label{eq:oscill}
 \int |f_L-M_L'|^2dm
  \le C L^{\beta-\gamma}\big(L^{-1/2}+L^{-1}(b_L')^{-1/2}\big)=o(1).
\end{equation}

For fixed other coordinates let $t\in[b_L',\delta]$ and
$s\in[d_0,2d_0]$ along a coordinate near a face, with $3d_0$
in the larger rectangle. Equation \eqref{eq:slices} gives
\[
 |M_L'(t)-M_L'(s)|^2
  \le 4(\partial_t F_L(2d_0)-\partial_t F_L(t))
                               \int_{b_L'}^{2d_0}e_L(v)\dd v .
\]
The integral of the slope difference in $t$ is bounded by
$C\delta+2\|F_L-U\|_\infty$, using the interior slope at $2d_0$
and the Lipschitz bound for $U$. Average in $s$ and integrate the
other variables. The strip contributes at most $C\delta+o(1)$
to the second moment, uniformly even at multiple faces.
In interior rectangles the slope differences are bounded. Integrating
along coordinate translates of length $l$ and interchanging integrals
bounds the squared $L^2$ translation error by $C|l|$.
The translation compactness criterion, \eqref{eq:oscill} and restoration
of the strips give a strong subsequential limit $f(z)$ on every inner
layer. On overlapping charts $w_i$ changes by a holomorphic unit, so
$z$ changes by $O(1/L)$. Approximate the limit by continuous functions
in $L^2$ and use comparability of the measures on smaller overlaps.
Since $Y$ is connected the limits agree. A partition of unity gives
the moment limits, also with bounded continuous factors of $z$.
For the unperturbed bound let $q\uparrow1$ and use the mass asymptotic.

For any smooth vector field $b$ with compact support in
$D_q\cap\inter C$, integrate \eqref{eq:slices} in one fixed chart,
move both derivatives of $F_L$ onto $b_i b_j$ and pass to the limit.
Then
\begin{equation}\label{eq:measuregradient}
 \left|\int f\,\operatorname{div} b\dx\right|
                 \le C_{q'}\left(\int b^t\,d[D^2U]\,b\right)^{1/2}.
\end{equation}
The constant is independent of the distance of the support to the
coordinate faces. If $D^2U=A\,d\lambda_0$ with
$\lambda_0=\tr D^2U$, duality on the closure of the fields $A^{1/2}b$
gives $Df=A^{1/2}g\,d\lambda_0$ for some $g\in L^2(d\lambda_0)$.
This controls the energy of the absolutely continuous part. It remains
to rule out a singular derivative. Indeed, on a minimum tie
$x_i=x_j$ strictly below the other coordinates in the added region,
the normal $\nu=(e_i-e_j)/\sqrt2$ points towards $x_i>x_j$.
The two gradients are $p+\ell(p)(e_l-u)$ with $p=\Pi(x)$,
where $l=i$ or $j$ is the minimizing index. Their jump in
direction $\nu$ is $-\sqrt2\,\ell(p)\nu$. Thus $D^2U$ has a
positive singular part there, and \eqref{eq:measuregradient}
alone would allow a jump in $f$.

In the added open region use the coordinates of \eqref{eq:fibre}
near the generic point of $C_T$. Shrink a base polydisc
$(t_C,\xi)$ so that over $t_C\ne0$ the whole coordinate torus with
$R_j=S_j/S_m$, $j<m$, lies in $M$. Indeed the generic isomorphism
and its inverse spread out over a dense open set, whose closed
complement near a general point of $C_T$ is contained in $C_T$.
On the generic fibre the rational section $R_j s_m/s_j$ of
$L(e_m-e_j)$ has zero divisor and is constant in a trivialization.
By the horizontal order calculation in Proposition~\ref{prop:integer}
it is a power of $f^*t_C$ times a unit at the generic point of $Y$.
Rescale $R_j$ by the inverse power of $t_C$ on the base, obtaining
$R_j=(s_j/s_m)$ times a unit there.
For $R_{ji}=S_j/S_i$ small, $j\ne i$, one has
\begin{equation}\label{eq:torus}
 s_i=t_C u_i',\qquad s_j=t_C R_{ji}u_j',\qquad
 \Omega=u_0(t_C,\xi)\frac{dt_C}{t_C}\wedge
                         \bigwedge_{j<m}\frac{dR_j}{R_j}\wedge d\xi
\end{equation}
in local frames, with holomorphic units. To check this, work in
the $i$-th chart of the blowup of $Y$, with $s_j=s_i z_j'$ for
$j\ne i$. Near $s_i=z_j'=0$ the ratios $R_{ji}$ are the $z_j'$
times units and $f^*t_C$ is $s_i$ times a unit by \eqref{eq:linear}.
The base coordinates $\xi$ restrict to coordinates on $Y$ there
because $Y\to C_T$ is an isomorphism over a general point.
The Jacobian is invertible, giving the first two formulas by the
implicit function theorem. Over the punctured base the quotient
of $\Omega$ by the displayed logarithmic form is constant on
each projective fibre. Indeed their simple poles cancel along
all coordinate hyperplanes. Evaluating in this blowup chart
and taking the logarithmic residue gives a base unit across
$t_C=0$, since the change between the two systems of torus ratios
is unimodular. This proves the last formula in \eqref{eq:torus}
on the whole punctured family.

Define $\hat y_j-\hat y_m=-L^{-1}\log|R_j|^2$ and
$u\cdot\hat y=-L^{-1}\log|t_C|^2$. The linear map with rows
$e_j^t-e_m^t$ for $j<m$ and $u^t$ has determinant one, by
subtracting $1/m$ times the sum of the first rows from the last.
Writing $\vartheta$ for the $m$ angles, \eqref{eq:torus} yields
\[
 L^{-m}d\mu=|u_0(t_C,\xi)|^2\dd\hat y\,\dd\vartheta\,
             (\ii)^{k^2}d\xi\wedge d\bar\xi ,
\]
where $d\xi=d\xi_1\wedge\cdots\wedge d\xi_k$. Both comparison
constants are uniform in the ratios, even when two moduli agree.
For every added or face ray,
$\Phi_g/L=g\cdot\hat y+O(L^{-1})$ on the entire torus. Indeed
each component of $h_g/\mathbf s^{N_gq}$ on the generic fibre is
a base coefficient times $\prod_{j<m}R_j^{-N_gq_j}$. Since
$R_j/(s_j/s_m)$ is a unit at the generic point of $Y$, the orders
of these coefficients along $C_T$ are the orders of the original
entries of $h_g$ along $Y$. They are at least $N_gd$, with equality
for some entry by \eqref{eq:integer}. This includes $d=0$ on the
face. Shrinking the general base chart once for all rays, the
coefficients divided by $t_C^{N_gd}$ are bounded with one entry
bounded away from zero. The logarithm in \eqref{eq:ray} therefore
has linear term $q\cdot\hat y-d\,u\cdot\hat y$ after division by $L$.
For lineality generators the same computation uses a nowhere
vanishing trivializing section and $d=0$. Hence on compact subsets
of the added source region with $U_y<C_*$,
$B/L^h=U_y(\hat y)+O(L^{-1})$. For the lower bound use the maximizing
parameter there. For the upper bound apply the majorization in
Lemma~\ref{lem:realization} with $Z_\alpha/L=\hat y+O(L^{-1})$ in
one full added cone. The whole angular torus then lies in a slightly
larger inner layer.
Take a closed rectangle $K'$ compactly contained in the added
open region where $u\cdot\hat y>0$ and $U_y<C_*$. Denote averages
over a smaller base ball in $\xi$ and all angles of $t_C,R_j$ by
brackets with subscript $y$. Set
\[
 \widetilde F_L=L^{-h}\langle P_H\rangle_y,\qquad
 g_L=\langle f_L\rangle_y,\qquad
 \widetilde e_L=L^h\langle|\partial f_L|_\eta^2\rangle_y .
\]
By \eqref{eq:torus} the scaled measure is comparable to product
measure. Equations \eqref{eq:dir} and \eqref{eq:energy}, using the
term $\eta^{n-1}$, give $\int_{K'}\widetilde e_L\le C_{K'}$.
The preceding estimate on the whole torus and $\beta<h$ give
$\widetilde F_L\to U_y$ uniformly. Jensen's inequality and
\eqref{eq:bootstrap} or \eqref{eq:outer} bound $g_L$ in $L^2(K')$.

We claim that $f_L\to f\circ J^{-1}$ strongly in $L^2$ on the
product of $K'$ with the angles and the base ball. First remove
the union $\Sigma_L$ of the strips
$|\hat y_i-\hat y_j|<L^{-1/2}$, $i<j$. Its measure is $O_{K'}(L^{-1/2})$.
By \eqref{eq:torus} and the supremum bound in \eqref{eq:bootstrap}
or \eqref{eq:outer}, the integral of $|f_L|^2$ over the removed set
in scaled product measure is bounded by
\[
                C_{K'}L^{2(\beta-\gamma)-1/2}=o(1)
\]
by \eqref{eq:powers}. The integral of $|f\circ J^{-1}|^2$ there
tends to zero by absolute continuity.

On $K'\setminus\Sigma_L$, let $i$ be the minimizing index. Then
$|R_{ji}|\le\exp(-\sqrt L/2)$ for $j\ne i$. By \eqref{eq:torus}
the original scaled depths $z$ satisfy
$z=J^{-1}\hat y+O(L^{-1})$ uniformly. They lie in finitely many
slightly enlarged original rectangles on an inner layer. Indeed,
$J^{-1}K'$ is compact in $D_1\cap\inter C$, since $u\cdot\hat y>0$
and $U(J^{-1}\hat y)<C_*$ there. Approximate $f$ in $L^2$ on the
enlarged rectangles by a function $a$ continuous on their closures.
Both product
measures are uniformly comparable to $L^{-m}d\mu$. The strong
convergence in the original charts therefore bounds the upper limit
of the $L^2$ norm of $f_L-a(z)$ on the remainder by
$C\|f-a\|_2$, independently of the strip widths. Uniform continuity
gives $a(z)-a(J^{-1}\hat y)=o(1)$, and $|\det DJ|=1$ almost everywhere
bounds the last approximation error by $C\|f-a\|_2$. Letting this
error tend to zero proves the claim. Jensen's inequality gives
$g_L\to f\circ J^{-1}$ in $L^2(K')$. In particular we can test on
the entire rectangle without differentiating cutoffs along the ties.

For a smooth field $b$ compactly supported in $\inter K'$, repeat
\eqref{eq:slices} in the logarithms of $t_C,R_j$, followed by
the fixed linear change to $\hat y$. Cauchy--Schwarz gives
\[
 \left|\int_{K'}g_L\operatorname{div}b\dd\hat y\right|^2
 \le4\int_{K'}\widetilde e_L\dd\hat y
           \int_{K'} b^tD^2\widetilde F_L b\dd\hat y .
\]
Integrating twice against $b_i b_j$ on the right, with no boundary
term, and using this convergence on the left gives
\[
 \left|\int_{K'}(f\circ J^{-1})\operatorname{div}b\dd\hat y\right|^2
 \le C_{K'}\int_{K'} b^t D^2U_y b\dd\hat y
 \le C'_{K'}\|b\|_2^2 .
\]
The last inequality uses the continuity of $D^2U_y$ on $K'$.
This estimate allows fields crossing the tie planes. Duality
gives $f\circ J^{-1}\in W^{1,2}_{\loc}$ there, and composition
with the bi-Lipschitz map $J$ rules out a singular derivative
of $f$ in the added open region.

The remaining possible exceptional set is the inverse image of the
common face intersected with minimum ties. For $m=2$ this set is
empty away from zero. Indeed a tie gives $x=t\one$ with $t>0$, and
$\ell(p)=0$ would imply $\cost(p,x)=0<U(x)+V(p)$, excluding contact.
For general $m$, every line parallel to
$\one$ meets that inverse image at most once. Two such contacts would
give equal values of $U$ by the two horizontal supporting planes and
contradict uniqueness. Fubini on each tie plane gives zero
$\mathcal H^{m-1}$ measure. On compact subsets of the open
orthant, for a nonnegative cutoff equal to one on a ball
$\mathbb B_r$ and supported in $\mathbb B_{2r}$ we have
\[
 (\Delta U)(\mathbb B_r)
 \le \int\chi\,d[\Delta U]=-\int DU\cdot D\chi\dx
 \le C\|DU\|_\infty r^{m-1}.
\]
A cover by balls with arbitrarily small sum of the
$(m-1)$-st powers of their radii shows that \eqref{eq:measuregradient}
charges none of this set. Elsewhere the interior regularity of
Section~\ref{sec:interior} or the torus argument applies. This proves
the weak derivative and energy assertions in \eqref{eq:moments}.

Finally for $L=H$ put $d_H=b_H-P_H>0$ and $T=\eta^{n-1}$.
With the compactly supported truncation $w$ from \eqref{eq:outer},
\[
 \int\frac{w^2}{d_H}\eta^n+
 \int\frac{w^2}{d_H^2}dP_H\wedge\dc P_H\wedge T
     =-2\int\frac w{d_H}dw\wedge\dc P_H\wedge T .
\]
Completing the square bounds the first term by $E_H(w,G_H)\le CH^{D_0}$.
Divide by $H^{m+2\gamma-h}$, use $H^{-\gamma}(u_H-w)\to0$ and
$d_H/H^h\to C_*-U$ almost everywhere on the interior charts.
Fatou's lemma on successively larger inner layers proves \eqref{eq:trace}.
\end{proof}

\subsection{Finite energy tests up to the coordinate faces}\label{sec:tests}

On a fixed annulus in $C$ use the norm
\begin{equation}\label{eq:graph}
            \|g\|_{\cE}^2=\int (g^2+e(g))\dx ,
\end{equation}
with distributional derivatives in the open orthant. In what follows
compact radial support means support in $r_1\le r\le r_2$ for some
$0<r_1<r_2<1$. This allows contact with every coordinate face.
Write $X(p)=\Pi^{-1}(p)$, $T_x(p)=X(p)$, $T_y(p)=JX(p)$ on the
respective closed regions and $H_V=D^2V$ in their interiors.
Use $\mathcal Z=\{\ell(\Pi(x))=0\}$ only in the two-region case.
In that case define $R_i$ on all of $\Gamma$ by
\[
 R_i(p)=p\quad(\ell\ge0),\qquad R_i(p)=T_i^{-1}p\quad(\ell<0).
\]
On the source sector of unique minimum $i$, $R_i(\Pi(x))$ is
the active slope in the $x$ coordinates.

\begin{proposition}\label{prop:dense}
Functions of finite norm \eqref{eq:graph} and compact radial support
are approximable in this norm by linear combinations of $w\circ\Pi$
of the following two kinds, allowing a slight enlargement of the
radial interval.
\begin{enumerate}[label=\rm(\roman*)]
\item $w$ is the restriction of a smooth function, supported away
from the common face when present.
\item $w=\psi\circ R_i$, where $\psi$ is smooth with support in a
small ball about an interior point of the common face whose inverse
has unique minimum $i$.
\end{enumerate}
In both cases the support on $\Gamma$ is compact in
$0<V<(h-1)C_*$.
\end{proposition}

\begin{proof}
\leavevmode
\begin{proofsteps}
\item On the annulus we have
\begin{equation}\label{eq:traceG}
                 \int(\tr G+\tr G^{-1})\dx<\infty .
\end{equation}
For the first trace integrate monotone derivatives of $U$ on coordinate
lines. For the second use \eqref{eq:transport}. In a negative sector
$e(\xi\cdot x)=(T_i\xi)^tH_V(T_i\xi)$, and on the original side
replace $T_i$ by $I$. On a bounded set the density is bounded and the
directional derivatives of $V$ on each side are bounded and monotone
along their lines. This proves \eqref{eq:traceG}. In particular energy
controls the $L^1$ norm of the derivative by Cauchy--Schwarz and
\eqref{eq:graph} is a complete Hilbert norm.

\item We remove the points of $\mathcal Z$ where the minimum is tied or
where $x\in\partial C$. First take each pair
\[
            a=x_i-x_j,\qquad b=\ell(\Pi(x))=\partial_{\one}U .
\]
Then
\begin{equation}\label{eq:codim}
       \int_{\{|a|,|b|<s\}}(e(a)+e(b))\dx\le Cs^2 .
\end{equation}
Along $\one$ in the source, $a$ is fixed and the derivative of $b$
equals $e(b)$ almost everywhere. Along $\xi=e_i-e_j$ in the target,
$b$ is fixed and $a=\partial_\xi V$ has derivative $e(a)$ since
$T_l\xi=\xi$ for every $l$. In either integral the monotone derivative
varies by at most $2s$ on the selected portion of a line and the
transverse strip has volume $O(s)$.

Where the minimum is uniquely $i$, a point of $\mathcal Z\cap\partial C$
corresponds to the relative boundary of the common face.
Choose an inward normal $v$ of another facet of $\Ga$ through
this point in the target. For each such facet take $d=v-v_i\one$ and
\[
 a=x_i,\qquad b=\partial_d U=
 \begin{cases}
   v\cdot p-v_i\ell(p)&\ell(p)\ge0,\\
   v\cdot p-(u\cdot v)\ell(p)&\ell(p)<0.
 \end{cases}
\]
The two functions vanish together at the point. Now $a$ is fixed along
$d$ and the two nonzero linear forms for $b$ are fixed along $e_i,u$,
respectively. In fact $a=\partial_{e_i}V$ on the first side
and $a=\partial_u V$ on the second, since $u\cdot Jx=x_i$.
Moreover $T_i e_i=u$. Hence $e(a)$ is the second derivative
of $V$ in the respective direction and $e(b)=d^tGd$.
The vector $d$ is nonzero since the chosen facet differs from
$\mathcal F$. On lines in direction $d$ the oscillation of
$\partial_d U$ in the selected interval is at most $2s$, and
the transverse condition $|x_i|<s$ costs $O(s)$. In the target
use the two indicated directions separately, bounding the density
on the compact annulus. This proves \eqref{eq:codim} also for
these pairs within the sector.

For $s=(a^2+b^2)^{1/2}$ use a cutoff equal to zero below $\delta^2$,
one above $\delta$ and linear in $\log s$ in between. Dyadic summation
of \eqref{eq:codim} bounds its energy by $C/|\log\delta|$.
Multiply the first family of cutoffs. Off the removed set the variables
are locally Lipschitz in the interior by Section~\ref{sec:interior},
including in the $y$ chart. On the remaining compact boundary pieces
localize the second family by smooth functions $\eta_i$ supported
where the minimum is uniquely $i$, replacing a cutoff $\chi$ by
$1-\eta_i(1-\chi)$. The terms containing $D\eta_i$ tend to zero by
\eqref{eq:traceG}. Taking successive limits gives cutoffs tending to
one in \eqref{eq:graph}. Truncate $g$ in value first, then multiply
by these cutoffs and use dominated convergence. A smooth partition
of unity is now allowed by \eqref{eq:traceG}.

Near a remaining point of $\mathcal Z$ the map $R_i\circ\Pi=DU$ is a
local $C^1$ diffeomorphism with positive Jacobian. Ordinary interior
approximation gives (ii). On a strict side use $z=x$ or $Jx$, including
ties in the latter chart. For $g_*(p)=g(X(p))$ the squared norm becomes
\begin{equation}\label{eq:dualnorm}
 \sigma^{-1}\int (g_*^2+e_V(g_*))\W\dd p,\qquad
                 e_V(g_*)=Dg_*^t H_V^{-1}Dg_* .
\end{equation}
Only approximation near the boundary still requires proof.

\item We prove the local estimates for approximating functions up
to the boundary on a strict side. Intersect $C_a$ with a small closed
ball about $T_a(p_0)$ to obtain a body $D$ all of whose contacts stay on the
same strict side. Extend by
\[
                 v(p)=\sup_{z\in D}(p\cdot z-U_a(z)).
\]
On a smaller relative target neighborhood it agrees with $V$.
At all points of $D$ the relative first order expansion of $U_a$ has
slope given by the contact, by the two supporting plane inequalities.
For $z\in\inter D$ the minimizer of $v(p)-p\cdot z$ in the whole
space is therefore unique and belongs to the true open target.

For a centre $p_c$ in the smaller closed patch choose an affine
function $l$ with $l(p_c)=v(p_c)+t$ such that $S=\{v<l\}$ has
barycentre $p_c$. Indeed minimize $\int(l-v)_+\dd p$ over the slope
of $l$. The integral is finite locally uniformly in $\inter D$.
For a slope outside this interior, a separating direction gives a
ray from $p_c$ along which $l-v\ge t$, hence an infinite integral by
the Lipschitz bound. Lower semicontinuity and differentiation at a
minimum give the assertion. Write $E=A\mathbb B_1$ with
\[
 p_c+E\subset S\subset p_c+C_m E,\qquad
             \widetilde v(y)=t^{-1}(v-l)(p_c+Ay).
\]
Such a normalization follows from the ellipsoid theorem and the
barycentre condition. On the normalized section $-C\le\widetilde v\le0$
by convexity along chords through zero, and the slopes on the half
ball are bounded. The ellipsoids shrink uniformly as $t\downarrow0$.
Otherwise a limiting diameter gives an affine segment $p'\pm b$ with
$b\ne0$. The supporting plane with slope $z'=T_a(p')$ agrees at both
ends. Testing with $z'+s(z-z')$ and taking the right derivative at
zero gives $\pm b\cdot(z-z')\le0$ for every $z\in D$, a contradiction.

Put $b=A^t(z-Dl)/t$, $d=t^m/|\det A|$ and
$w(y)=|\det A|\W(p_c+Ay)/\sigma$ on the transformed target, zero
elsewhere. Every $|b|<\delta$ for a dimensional $\delta>0$ has a
contact inside the normalized section. Indeed $\widetilde v-b\cdot y$
is greater than $-1$ on its boundary. The whole open ball thus lies
in the transformed $D$, and by the minimizer assertion its inverse
is in the true target. Hence
\[
      d|\mathbb B_\delta|\le\int_{\mathbb B_{C_m}} w\dd y
                                  \le C\int_{\mathbb B_{1/2}}w\dd y .
\]
The second inequality contracts about zero and uses concavity of
$\W^{1/k}$. Let $Q=(p_c+E/2)\cap\inter\Gamma$ and
$Q'=A^{-1}(Q-p_c)$. On $Q'$ we have $b=D\widetilde v(y)$ and
\[
 \det D^2\widetilde v=\frac{|\det A|^2}{t^m}
                  \frac{\W(p_c+Ay)}{\sigma}=\frac{w(y)}d,
 \qquad (D^2\widetilde v)^{-1}=t A^{-1}H_V^{-1}A^{-t}.
\]
The gradient is injective there and $|b|\le C$. On any coordinate
line of the image, the corresponding coordinate of the inverse
$y(b)$ is nondecreasing by monotonicity of the subgradient of
$\widetilde v$. Its variation summed over the intervals of the
line is at most one, even if the intersection is disconnected.
Consequently
\[
 \int_{Q'}\tr((D^2\widetilde v)^{-1})w\dd y
 =d\int_{D\widetilde v(Q')}\sum_j\partial_{b_j}y_j\dd b
 \le Cd\le C'\int_{Q'}w\dd y.
\]
Transforming back gives
\begin{equation}\label{eq:inversemean}
  \int_Q\tr(A^{-1}H_V^{-1}A^{-t})\W\dd p
                         \le Ct^{-1}\int_Q\W\dd p .
\end{equation}
The estimate also holds with any fixed smaller radius by contraction.

For $p,q\in Q$ the normalized slope bound gives
$(DV(p)-DV(q))\cdot(p-q)\le Ct$. Integrate along the segment and
apply Cauchy--Schwarz with $H_V,H_V^{-1}$. The squared difference
of $g_*$ is bounded by $Ct\int_0^1 e_V(g_*)((1-s)p+sq)\dd s$.
For $s\le1/2$ the weight at the intermediate point is at least
$2^{-k}\W(p)$. Changing $p$ there and $q$ on the other half gives
\begin{equation}\label{eq:mean}
  \int_Q|g_*-(g_*)_{Q,\W}|^2\W\dd p
                          \le Ct\int_Q e_V(g_*)\W\dd p ,
\end{equation}
where the constant subtracted is the weighted mean. Interior
approximation on convex subsets followed by exhaustion justifies
this argument for the functions in \eqref{eq:dualnorm}.

\item Fix the height $t$. For centres $p_i$ denote the preceding
data by subscripts $i$.
If $p_i+\epsilon_0 E_i$ and $p_j+\epsilon_0 E_j$ meet at $y$, then
$D_*^{-1}E_i\subset E_j\subset D_*E_i$ with a dimensional constant
$D_*$ for small fixed $\epsilon_0$. Indeed both $l_i-v,l_j-v$ at
$y$ belong to $[7t/8,9t/8]$. For $b\in cE_i$ choose a sign so that
$l_j-l_i$ does not decrease at $y\pm b$. There $l_i-v\ge3t/4$, so
$y\pm b\in S_j$ and $\pm b\in S_j-S_j$. Interchanging $i,j$ proves
the comparison even if $y$ lies outside the cone.

Take a maximal disjoint family $p_i+\epsilon E_i$ on a slightly
larger closed patch. It is finite for fixed $t$ by the Lipschitz
bound. With $d'=(1+D_*)\epsilon$, the $d'E_i$ translates cover the
patch. The $\epsilon_0 E_i$ translates have bounded multiplicity by
shape comparison and disjointness. Choose $2d'(1+2D_*)<\epsilon_0$.
Let $c_i$ be the weighted mean on $(p_i+d'E_i)\cap\inter\Gamma$.
When the doubled translates meet, both averaging sets lie in
$Q_i=(p_i+\epsilon_0 E_i)\cap\inter\Gamma$ and have at least a fixed
fraction of its mass, by contraction about their respective centres.
Consequently
\[
         |c_i-c_j|^2\int_{Q_i}\W\dd p
                    \le Ct\int_{Q_i}e_V(g_*)\W\dd p .
\]
Make a smooth partition $\phi_i$ by dividing cutoffs on the doubled
translates by their sum. Shape comparison gives $|A_i^tD\phi_j|\le C$
on $p_i+d'E_i$. Nonzero means stay away from the edge of the patch,
so the reciprocal can be smoothly cut off below a denominator of one.
For $g_t=\sum c_i\phi_i$ write $Dg_t=\sum_j(c_j-c_i)D\phi_j$ on
each covering set. By \eqref{eq:inversemean}, \eqref{eq:mean} and
bounded multiplicity,
\[
  \int\bigl(|g_t-g_*|^2+t e_V(g_t)\bigr)\W\dd p
                      \le Ct\int e_V(g_*)\W\dd p .
\]
Thus $g_*$ is in the weak closure of the smooth tests, hence also
in their norm closure. This proves (i) and the proposition.
\end{proofsteps}
\end{proof}

\section{The limiting equation and the complete metric}\label{sec:limit}

A limit in Proposition~\ref{prop:compact} has finite energy on each
inner layer. To determine its boundary condition on the faces we
first realize the tests in Proposition~\ref{prop:dense} as limits
of differences of potentials on $M$. The resulting weak equation
will allow us to choose the perturbation on the outer annulus.

\subsection{One-sided variations of the dual potential}\label{sec:perturb}
Set $V_\epsilon=V-\epsilon w$ with
$\epsilon>0$. We require $w$ continuous, $C^2$ on each open side with
continuous one-sided first derivatives up to its boundary, and with
support in a compact subset of $\{p\in\Gamma:0<V(p)<(h-1)C_*\}$.
This radial support condition allows the auxiliary variations to be
nonzero on the common face. The conditions on the
perturbed gradients $T_{a,\epsilon}=T_a-\epsilon Dw$ are
\begin{equation}\label{eq:inward}
 D^2V_\epsilon\ge H_V/2,\quad
 T_{a,\epsilon}\in\inter C_a\ \text{on }\inter\Gamma_a,\qquad
 T_{y,\epsilon}=JT_{x,\epsilon}\ \text{on the common face}.
\end{equation}
Write $X_\epsilon=T_{x,\epsilon}$ or $J^{-1}T_{y,\epsilon}$
as appropriate, and put
\[
 U_\epsilon(x)=\max_{p\in\Gamma}(\cost(p,x)-V_\epsilon(p)),\qquad
               D_\epsilon=(U_\epsilon-U)/\epsilon .
\]

\subsubsection*{Contacts and inward variations}
In the two-region case $R_i$ maps $\Gamma$ onto $\Gamma_i$ by
\eqref{eq:negativecone}. The function $F_{i,\epsilon}=V_\epsilon\circ
R_i^{-1}$ is convex there. The difference of the gradients from the
positive and negative sides at the interface is
\[
 X_\epsilon-T_i^tJX_\epsilon=
         ((X_\epsilon)_i-\min_j(X_\epsilon)_j)\one .
\]
Thus along a crossing segment the directional derivative can only
increase. The same argument applies to $V_\epsilon$, with the average
in place of the $i$-th component. On $K_i=\{x\in C:x_i=\min x\}$
we have
\begin{equation}\label{eq:sector}
 U_\epsilon(x)=\bar U_{i,\epsilon}(x),\qquad
 \bar U_{i,\epsilon}(x)=\sup_{b\in\Gamma_i}
                              (b\cdot x-F_{i,\epsilon}(b)).
\end{equation}
The latter is finite and convex on all of $\R^m$.
For $p$ on an open side take $x=X_\epsilon(p)$ and any minimizing
index $i$. Then $DF_{i,\epsilon}(R_i p)=x$. This proves actual
contact, unique by positive definiteness near $R_i p$. In particular
the open images are disjoint and on each side $T_{a,\epsilon}$ is
one-to-one with a differentiable local inverse. The argument on an
ordinary cone just uses $V_\epsilon$.

A test of type (ii) satisfies \eqref{eq:inward} for small $\epsilon$.
The support lies where both the distance to $\partial C$ and the
gap from the other indices are positive, and $F_{i,0}$ is uniformly
strictly convex there. The two gradients in the coordinates $R_i$
continue to agree.

Write a test $\phi$ of type (i) as $w_1-w_0$. Take a smooth square
cutoff $\chi(V)$ equal to one near its support and compactly supported
in a slightly larger radial interval. In the two-region case take
$|\ell|\ge4a>0$ on the support of $\phi$, and $\delta>0$ small with
$|\delta p_j|<a/2$ on the larger compact set. Put
\begin{equation}\label{eq:offset}
\begin{split}
 B_0(p)&=\exp\left(M\ell(p)+\sum_{j=1}^m\sum_\pm
                       (\pm\ell(p)+\delta p_j-2a)_+^4\right),\\
 w_0&=-K'\chi(V)B_0,\qquad w_1=w_0+\phi .
\end{split}
\end{equation}
For an ordinary cone use $B_0=\exp(M\ell+|p|^2)$.
For large $M$ all partial derivatives of $B_0$ are strictly positive
there. By log convexity $D^2B_0\ge DB_0\otimes DB_0/B_0$. On the
support of $\phi$ we also have $D^2B_0\ge cI$. This follows from
the quadratic term in the ordinary case. In the other case the
$m$ active forms of one sign have gradients $\pm\one+\delta e_j$,
which span $\R^m$ for our small $\delta$. With $h'=h/(h-1)$,
homogeneity gives $H_Vp=(h'-1)DV$ and $p\cdot DV=h'V$.
Cauchy--Schwarz for $H_V$ yields $DV\otimes DV\le h'VH_V/(h'-1)$.
Use $|\chi'|^2\le C\chi$ and bound the mixed term in direction $b$ by
\[
 2|\chi'(V) D_bV\,D_b B_0|
 \le\tfrac12 \chi(V)D_b^2 B_0 + C b^tH_V b.
\]
The terms involving $\chi''$ and $\chi' H_V$ have absolute value
bounded by $C b^tH_V b$ on the compact radial support. Hence
\[
 D^2(\chi(V)B_0)\ge \tfrac12\chi D^2 B_0-CH_V .
\]
Choose $K'$ large and then $\epsilon$ small. The Hessian inequality
in \eqref{eq:inward} follows. For the first derivatives use each
coordinate on the original side and $u$ on the added side. The
contribution of $K'\chi DB_0$ dominates $D\phi$ on the plateau and
the remaining terms are bounded multiples of the corresponding
component of $DV$. Near $|\ell|\le a$ both variations are
$w=f_0(V,\ell)$ with $f_0(s,t)=-K'\chi(s)\exp(Mt)$. Here
\begin{equation}\label{eq:slide}
     T_{a,\epsilon}=(1-\epsilon f_{0,s})T_a
                             -\epsilon f_{0,t}\one .
\end{equation}
Positive dilations and translations in the direction $\one$ commute
with $J$, proving the last identity of \eqref{eq:inward}.

\subsubsection*{An energy identity}
\begin{lemma}\label{lem:variation}
For each of these one-sided variations $D_\epsilon$ has compact
radial support uniformly for small $\epsilon$, converges uniformly to
$w\circ\Pi$, and
\begin{equation}\label{eq:diffquot}
\begin{split}
 \lim_{\epsilon\downarrow0}\frac1{\epsilon\sigma}
   \int_\Gamma\bigl(D_\epsilon(X(p))-D_\epsilon(X_\epsilon(p))\bigr)
                                         \W(p)\dd p
 &=\frac1{\sigma}\sum_a\int_{\inter\Gamma_a}
                                e_V(w)\W\dd p\\
 &=\int_C e(w\circ\Pi)\dx .
\end{split}
\end{equation}
\end{lemma}
\begin{proof}
Superlinear growth and compact support restrict every change to a
bounded set away from zero. Perturbed maximizers on compact sets
converge uniformly to $\Pi(x)$ by uniqueness. Since
$V(\Pi(x))=(h-1)U(x)$, this gives the support assertion. Testing the
two suprema with each other's maximizers gives uniform convergence
and $|D_\epsilon|\le\|w\|_\infty$. The second equality of
\eqref{eq:diffquot} follows from \eqref{eq:dualnorm} and
\eqref{eq:traceG}. The weak derivative across the exceptional set
is justified by the first family of cutoffs in Proposition~\ref{prop:dense}
and $\int|Dg|\le(\int e(g)\int\tr G)^{1/2}$.

On compact subsets of either open side the difference quotient in
the chart $z=T_a(p)$ converges in $C^1$ to $w\circ(DV)^{-1}$.
Indeed its derivative is $(p_\epsilon-p)/\epsilon$, where
$DV(p_\epsilon)-\epsilon Dw(p_\epsilon)=z$. Expansion gives the limit
$H_V^{-1}Dw$. Since $z-T_{a,\epsilon}(p)=\epsilon Dw(p)$, this proves
the first equality locally. For type (ii) this also applies throughout
the supporting patch using $R_i$.

To control the rest we use, for every finite convex $v$,
\begin{equation}\label{eq:oscgrad}
 \diam\partial v(\mathbb B_s(z))\le
                 Cs^{1-m}(\Delta v)(\mathbb B_{4s}(z)).
\end{equation}
Subtract the average slope $b$ on the triple ball. The $L^1$
Poincar\'e inequality by convolution bounds $\int|Dv-b|$ there by
$Cs$ times the indicated mass. For any subgradient $d$ at a point
of the inner ball, monotonicity gives $|Dv-b|\ge|d-b|/2$ in the
sector from that point of radii $s$ to $2s$ making angle less than
$\pi/3$ with $d-b$. This proves \eqref{eq:oscgrad}. Also, on a compact
part of a hyperplane where $v$ is differentiable, $\Delta v$ has no
mass. Indeed the subgradients oscillate by $o(1)$ uniformly in small
balls centred there, so integration by parts after subtraction of the
tangent gives mass $o(s^{m-1})$ per ball. A cover by $O(s^{1-m})$
balls suffices.

Away from $|\ell|<a/2$, or everywhere for the ordinary cone, use
$v(z)=\sup_{p\in\Gamma_a}(p\cdot z-V(p))$. Along the segment from
$z$ to $T_{a,\epsilon}(p)$ the two maximizers stay on the same
strict side by uniform convergence to the unperturbed contact.
A perturbed maximizer $q$ at $z'$ satisfies
\[
  (z'+\epsilon Dw(q))\cdot(b-q)
       \le V'(q;b-q)\le V(b)-V(q),\qquad b\in\Gamma_a ,
\]
by differentiation into the cone and convexity. Thus
$q\in\partial v(z'+\epsilon Dw(q))$, also for a maximizer on the
boundary. Integration of the slope differences along the segment and
\eqref{eq:oscgrad} bound the absolute difference of the two values
of $D_\epsilon$, divided by $\epsilon$, by
\begin{equation}\label{eq:lapbound}
               C\epsilon^{-m}(\Delta v)(\mathbb B_{C'\epsilon}(z)).
\end{equation}
On the physical boundary in this patch the whole-space supremum has
a unique maximizer. Thus the preceding zero mass assertion applies.
In the added region the entire estimate is made in the $y$ chart.

In the remaining strip \eqref{eq:slide} preserves all minimizing
indices along the segment from $x=X(p)$ to $X_\epsilon(p)$.
For any such $i$ take $v=\bar U_{i,0}$. At a point $x'$ on the
segment, every perturbed maximizing $b$ in \eqref{eq:sector} satisfies
$|\ell(b)|<a$ and
\[
       b\in\partial v\left(
           \frac{x'+\epsilon f_{0,t}\one}{1-\epsilon f_{0,s}}\right),
 \qquad (f_{0,s},f_{0,t})=Df_0(F_{i,0}(b),\ell(b)).
\]
Indeed differentiate along each segment from $b$ into $\Gamma_i$.
The right derivative of $F_{i,\epsilon}$ bounds the corresponding
linear increment with slope $x'$ from below. Division by the positive
factor gives the assertion even on the common face. The argument of
$\partial v$ is within $C\epsilon$ of $x$, giving \eqref{eq:lapbound}
in this sector. On $K_i$ the maximizer for $v$ is uniquely
$R_i(\Pi(x))$. Hence $\Delta v$ gives no mass to $\partial K_i$.
Inside $K_i$ the function is $C^2$ also across $\mathcal Z$, which
has zero volume by \eqref{eq:transport}.

Change back to source volume by \eqref{eq:transport}. Fubini bounds
the integral of \eqref{eq:lapbound} over a $\delta$-neighborhood of
the exceptional sets by a constant times their
$(\delta+C'\epsilon)$-neighborhood mass for the respective Laplacians.
Letting $\epsilon$ and then $\delta$ tend to zero completes the proof.
The separate conjugates in \eqref{eq:sector} are important here since
$U$ itself may have a jump in slope at a minimum tie.
\end{proof}

\subsection{The limiting weak equation}\label{sec:weak}

\begin{proposition}\label{prop:weak}
For a limit in Proposition~\ref{prop:compact}, take a subsequence
with $a\to a_\infty$ in the outer problem. For every finite energy
test $\psi$ with compact radial support,
\begin{equation}\label{eq:weak}
 \int_{D_1}Df^tG^{-1}D\psi\dx
  =\begin{cases}
     -\displaystyle\int_{D_1} F^{a_\infty}\psi\dx& L=H,\\
     0&\text{on unperturbed layers}.
   \end{cases}
\end{equation}
\end{proposition}

\begin{proof}
\leavevmode
\begin{proofsteps}
\item We first use the one-sided variations of
Section~\ref{sec:perturb}. For $j=0,\epsilon$ put
\begin{equation}\label{eq:bj}
\begin{split}
 b_{j,L}&=\sup_{p\in\Gamma}(\Phi_p/L-V_j(p)),\qquad W_{j,L}=\ddc b_{j,L},\\
 d\mu_{j,L}&=c_0^{-1}L^n W_{j,L}^n,\qquad
 \Psi_{\epsilon,L}=(b_{\epsilon,L}-b_{0,L})/\epsilon .
\end{split}
\end{equation}
Here $V_0=V$ and $b_{0,L}=B/L^h$. The truncation of the ray values
in Lemma~\ref{lem:realization} applies since $V_j$ is Lipschitz on
each compact parameter box. Thus these potentials are continuous
plurisubharmonic and bounded on each box $\tau\le AL$, uniformly in
$L$. The quotient is bounded by $\|w\|_\infty$. If the suprema differ,
one maximizing $p$ lies in $\supp w$. Stationarity along its ray gives
\[
           \Phi_p/L=h'V(p)-j\,p\cdot Dw(p),\qquad
           b_{0,L}=(h'-1)V(p)+O_w(\epsilon).
\]
The radial derivatives agree even on the common face. Therefore the
difference is supported in a fixed compact interval of $0<b_{0,L}<C_*$.

\item For fixed $j$, exhaust each open target region by compact sets avoiding
the fan boundaries and minimum ties of $X_j(p)$. These exceptions
are null since $T_{a,j}$ is a local diffeomorphism. The comparison
of linear extensions in Lemma~\ref{lem:realization} and the contact
property from \eqref{eq:sector} give, on $z=Z_\alpha/L=T_{a,j}(p)$,
\begin{equation}\label{eq:block}
 b_{j,L}=U_{a,j}(z),\qquad DU_{a,j}(z)=p,\qquad
                         D^2U_{a,j}(z)=(D^2V_j(p))^{-1},
\end{equation}
where $U_{x,j}=U_j$ and $U_{y,j}=U_j\circ J^{-1}$.
For fixed $j$ the regions so obtained are disjoint. In the charts
of \eqref{eq:depth} first restrict the tangential coordinates to
compact subsets where the leading coefficients for all the rays
are nonzero. On these sets and with strict ordering of the depths
we have $\Phi_q/L\to\cost(q,X_j(p))$ uniformly on compact parameter
sets. Hence $b_{0,L}\to U(X_j(p))$ and
$\Psi_{\epsilon,L}\to D_\epsilon(X_j(p))$.

Apply \eqref{eq:split} with $U_{a,j}$. The leading measure is now
computed by $\det D^2U_{a,j}(z)\dd z=\dd p$. On the compact sets
under consideration the remaining terms tend to zero after
normalization, since losing a normal logarithmic pair introduces an
exponentially small normal differential. Integrating the angles and
exhausting the tangential charts, \eqref{eq:moving} and
\eqref{eq:constants} give
\begin{equation}\label{eq:recovery}
           \frac{n!(2\pi)^n}{k!c_0}\W(p)\dd p
                          =\frac1\sigma\W(p)\dd p .
\end{equation}
This is initially the contribution from the indicated open sets.

Choose a smooth $0\le\chi\le1$ supported in $(0,C_*)$, equal to one near the
support interval above and at $U(X_j(p))$ whenever $Dw(p)\ne0$
or $p\in\supp w$. For small $\epsilon$ we can also include the values
of $U$ on $\supp D_\epsilon$. The two measures in \eqref{eq:bj}
have equal integrals against $\chi(b_{0,L})$. In fact their
difference is $\ddc T$ for the compactly supported current
\[
 T=\frac{L^n}{c_0}(b_{\epsilon,L}-b_{0,L})
           \sum_{i=0}^{n-1}W_{\epsilon,L}^i W_{0,L}^{n-1-i}.
\]
Choose a smooth compactly supported spatial cutoff $\xi$ equal
to one near $\supp T$. Since $\chi(b_{0,L})$ is also one there and
$\ddc T$ is a signed measure,
\[
 \int\chi(b_{0,L})(d\mu_{\epsilon,L}-d\mu_{0,L})
       =\langle T,\ddc\xi\rangle=0 .
\]
For $j=0$, integrating the mass asymptotics of
Proposition~\ref{prop:pair} against the derivative of
$s\mapsto\chi(C_*s^h)$ gives
\[
 \lim_{L\to\infty}\int\chi(b_{0,L})\,d\mu_{0,L}
     =-\int_0^\infty |K|s^m\frac{\dd}{\dd s}\chi(C_*s^h)\,\dd s
     =\int_C\chi(U)\dx .
\]
For either $j$ the contribution from
\eqref{eq:recovery} alone is
\[
       \frac1\sigma\int_\Gamma\chi(U(X_j(p)))\W(p)\dd p
                             =\int_C\chi(U)\dx ,
\]
since both cutoff values are one wherever $X_j$ differs from $X$. Positivity
therefore exhausts the mass under the cutoff, without any surjectivity
assumption on $X_\epsilon$. Boundedness of the quotient gives
\begin{equation}\label{eq:masspsi}
 \lim_{L\to\infty}\int\Psi_{\epsilon,L}\,d\mu_{j,L}
     =\sigma^{-1}\int_\Gamma D_\epsilon(X_j(p))\W(p)\dd p .
\end{equation}

\item We compute the full energy of the test. With
$\mathcal D_{\epsilon,L}=\sum_{i=0}^{n-1}
W_{\epsilon,L}^iW_{0,L}^{n-1-i}$, integration by parts gives
\begin{equation}\label{eq:totaltest}
 \frac{L^n}{c_0}\int d\Psi_{\epsilon,L}\wedge\dc\Psi_{\epsilon,L}
                \wedge\mathcal D_{\epsilon,L}
      =\frac1\epsilon\int\Psi_{\epsilon,L}(d\mu_{0,L}-d\mu_{\epsilon,L}).
\end{equation}
For continuous potentials the energy is defined by
$\ddc(\Psi^2)/2-\Psi\ddc\Psi$ against the closed products, or by
smooth approximation. By \eqref{eq:masspsi} and \eqref{eq:diffquot}
the right hand side tends to $\int e(w\circ\Pi)\dx$ as $L\to\infty$
and then $\epsilon\downarrow0$.

Fix compact sets for $j=0$ as above. For small enough $\epsilon$
both inverse parameters stay in the same open cone there. Work
away from the exceptional set of the resolution in the original
normal and tangential coordinates $(w_l,\xi_b)$. In the frame
$Lw_l\partial_{w_l},\sqrt L\partial_{\xi_b}$ the matrix of $W_{0,L}$
tends to the block diagonal matrix with blocks $G(x)$ and
$\Theta_p|_Y$, by \eqref{eq:depth} and \eqref{eq:split}.
On the added side the first block is
$J_a^t D^2 U_a J_a$ with $J_a=T_i^{-t}$. The mixed entries tend to
zero. We may restrict to where the tangential block is positive
definite, since its complement has zero determinant in the measure
being recovered. The corresponding blocks for $W_{\epsilon,L}$ tend
to these as $\epsilon\downarrow0$. The scaled gradient of the test
tends first to $(-D D_\epsilon,0)$, then to $(-D(w\circ\Pi),0)$
by Lemma~\ref{lem:variation}. Here tangential derivatives of the
quotient in the frame are $O_\epsilon(L^{-1/2})$.

For any positive form $W$, $n\,dg\wedge\dc g\wedge W^{n-1}
=|\partial g|_W^2 W^n$. Write
\[
 dE_{i,L,\epsilon}=\frac{L^n}{c_0}
 d\Psi_{\epsilon,L}\wedge\dc\Psi_{\epsilon,L}
          \wedge W_{\epsilon,L}^i W_{0,L}^{n-1-i},
 \qquad E_*=\int_C e(w\circ\Pi)\dx .
\]
On the compact subsets just considered, the limiting contribution
of each $dE_{i,L,\epsilon}$ is $1/n$ times the same recovered
measure, of total mass $E_*$ after summing over the charts and
integrating the angular and tangential variables. More precisely,
the measure for the sum is the density in \eqref{eq:recovery}
multiplied by $e(w\circ\Pi)(X(p))$, after integration in those
variables. This follows from the two block limits and the gradient
limit above. For any $\delta>0$ choose finitely many such compact
sets capturing all but $\delta$ of $E_*$. Use continuous cutoffs on
their interiors and a partition of unity on overlapping charts,
with sum $\upsilon_L$ between zero and one. In the original charts the
cutoffs can be taken in the scaled depths, angles and tangential
coordinates, independently of $\epsilon$. We then have
\[
 \lim_{\epsilon\downarrow0}\lim_{L\to\infty}
       \int\upsilon_L\,dE_{i,L,\epsilon}\ge (E_*-\delta)/n.
\]
Sum over $i$ and subtract from \eqref{eq:totaltest}. By positivity,
\[
 \limsup_{\epsilon\downarrow0}\limsup_{L\to\infty}
       \int(1-\upsilon_L)\,dE_{i,L,\epsilon}\le\delta
                           \qquad (0\le i<n).
\]
For the upper bound on the full integral of one term, subtract the
lower bounds for the other $n-1$ terms from the total limit. This
gives $E_*/n+(n-1)\delta/n$ in the iterated upper limit. The lower
limit is at least $(E_*-\delta)/n$. Taking $i=0$ and letting
$\delta\downarrow0$ yields
\begin{equation}\label{eq:testenergy}
 \lim_{\epsilon\downarrow0}\limsup_{L\to\infty}
 \left|\frac{nL^n}{c_0}\int d\Psi_{\epsilon,L}\wedge\dc\Psi_{\epsilon,L}
                \wedge W_{0,L}^{n-1}-\int e(w\circ\Pi)\dx\right|=0 .
\end{equation}

\item We next replace the background powers by the mixed products
in \eqref{eq:energy}. Choose smooth cutoffs $0\le\zeta_\alpha\le1$
supported in the open images under $DV$ of the fan cones, equal to one on neighborhoods
of the corresponding real projections of the chosen compact sets.
Choose their supports so that the corresponding values of $U_a$
lie in a fixed compact subinterval of $(0,C_*)$. Put
$\zeta_L=\sum_\alpha\zeta_\alpha(Z_\alpha/L)$. For large $L$ this
cutoff is one on $\supp\upsilon_L$, by \eqref{eq:depth}. Its summands
have disjoint supports by Lemma~\ref{lem:realization}. Near a common
zero of a ray system used in a summand, that summand vanishes,
since one of the linear coordinates of $Z_\alpha$ tends to
$-\infty$. Choose slightly larger compact neighborhoods still
in the open images. For all sufficiently small $\epsilon$ these
neighborhoods lie in the corresponding images under
$T_{a,\epsilon}$ as well. Indeed the parameter-dependent inverse
function theorem applies at each preimage in the open cone, and
a finite subcover suffices. On these neighborhoods
\eqref{eq:split} gives
\[
 W_{0,L}\ge c_\zeta\left(\sum_i\ii\partial z_i\wedge\bar\partial z_i+
                 L^{-1}\sum_{g\in\mathcal C_\alpha}\Theta_g\right),
               \qquad z=Z_\alpha/L ,
\]
where the sum is over generating rays. This uses positive definiteness
of the real Hessian and a lower bound for every ray coefficient.
Each $\ddc z_i$ is a linear combination of the indicated curvatures
divided by $L$. By \eqref{eq:block}, the squared gradients and both
signs of the complex Hessians of $\Psi_{\epsilon,L},\zeta_L$ are
therefore bounded by $C_{\epsilon,\zeta}W_{0,L}$ on these sets.

Keep $B_L$ from \eqref{eq:sm}. Separately smooth the two potentials
in \eqref{eq:bj} to $\widetilde b_{j,L}$, with identical choices on
collars where they agree. Denote the smooth quotient by $\Psi$ and
the forms by $\widetilde W_{j,L}$. At fixed $L,\epsilon$ require
\begin{equation}\label{eq:termwise}
 \left|\int\alpha_L\,(d\widetilde E_{i,L,\epsilon}-dE_{i,L,\epsilon})\right|
    <(nL)^{-1}
 \quad (0\le i<n,\ \alpha_L=1,\upsilon_L,\zeta_L),
\end{equation}
where the tilde denotes use of the smoothed potentials in every
factor. To justify this choice, for each closed mixed product $T$
of degree $(n-1,n-1)$ use
\[
 d\Psi\wedge\dc\Psi\wedge T
      =\tfrac12\ddc(\Psi^2 T)-\Psi\ddc\Psi\wedge T .
\]
The last term is a difference of products of positive currents
with continuous factors since $\ddc\Psi=(\widetilde W_{\epsilon,L}
-\widetilde W_{0,L})/\epsilon$. Local uniform approximation gives
weak convergence of these products by Section~\ref{sec:upper}.
It gives distributional convergence of the first term as well.
The energy measures are positive with common compact support by
the identical smoothing on collars. Testing first with a smooth
function equal to one on this support gives bounded masses, hence
weak convergence also against the continuous $\upsilon_L$. This proves
\eqref{eq:termwise} simultaneously for the finite list. We can
also require potential errors less than $\e^{-2L}$ and errors in
the first two derivatives on the specified smooth sets smaller
than $\e^{-L}$ times the positive margin in \eqref{eq:sm}. Indeed
at fixed $L,\epsilon$ use convolutions and a regularized maximum as
before, making the convolution errors through second order smaller
than the square of the edge correction. Thus the derivative bounds there
continue to hold with $\mathcal W_L$. On the fixed compact subsets
in the original charts the regularization of $B$ also preserves the
scaled matrix limits. Indeed the covariance term of the regularized
maximum is bounded by the square of the gradient errors divided by
the smoothing width, which tends exponentially to zero by the choices
in \eqref{eq:sm}.

Integration by parts gives
\begin{align}
 L^n\left|\int d\Psi\wedge\dc\Psi\wedge
           (\mathcal W_L^{n-1}-\widetilde W_{0,L}^{n-1})\right|
       &\le C_\epsilon\e^{-L},\label{eq:repl1}\\
 L^n\left|\int \alpha_L\,d\Psi\wedge\dc\Psi\wedge
           (\mathcal T_L-n\mathcal W_L^{n-1})\right|
       &\le C_{\epsilon,\zeta}L^{\beta-h},\label{eq:repl2}
\end{align}
for $\alpha_L=1,\zeta_L,1-\zeta_L$ in the second line.
To verify both estimates let $D_\Psi=d\Psi\wedge\dc\Psi$.
For closed factors $T$ of complementary degree and a difference
$\ddc u$ of two forms, compact support gives
\[
 \int\alpha_L D_\Psi\wedge\ddc u\wedge T
       =\int u\,\ddc(\alpha_L D_\Psi)\wedge T,\qquad
 \ddc D_\Psi=-(\ddc\Psi)^2 .
\]
For \eqref{eq:repl1} take $u=B_L/L^h-\widetilde b_{0,L}$,
$\alpha_L=1$ and expand the difference of powers. Then
$|u|\le C\e^{-L}$, and after wedging with the remaining positive
factors the absolute value of $(\ddc\Psi)^2$ is bounded by
$\epsilon^{-2}(\widetilde W_{0,L}+\widetilde W_{\epsilon,L})^2$.
Use \eqref{eq:CLN}. For \eqref{eq:repl2} use
\[
 \mathcal T_L-n\mathcal W_L^{n-1}
   =(\mathcal A_L-\mathcal W_L)
      \sum_{j=0}^{n-2}(n-1-j)\mathcal A_L^j\mathcal W_L^{n-2-j}.
\]
Here $u=(P_H-B_L)/L^h=O(L^{\beta-h})$ on the support.
The terms in $\ddc(\alpha_L D_\Psi)$ involving derivatives of
$\alpha_L$ contain either $\ddc\alpha_L$ and $D_\Psi$ or one
derivative of each function and $\ddc\Psi$. The derivative bounds
on the support of $d\zeta_L$ and $\ddc\zeta_L$ control all of them
by $C_{\epsilon,\zeta}\mathcal W_L^2$ against the remaining factors.
The mixed mass bounds following \eqref{eq:iterenergy} now apply.

For the pairing itself we have
\begin{equation}\label{eq:repl3}
 L^n\left|\int\zeta_L\,df_L\wedge\dc\Psi\wedge
                    (\mathcal T_L-n\mathcal W_L^{n-1})\right|
                         \le C_{\epsilon,\zeta}L^{-\lambda}.
\end{equation}
Factor out $\mathcal A_L-\mathcal W_L=L^{-\lambda}\ddc f_L$ and use
\[
 d(df_L\wedge\dc\Psi\wedge\dc f_L)
 =df_L\wedge\dc\Psi\wedge\ddc f_L
                  -df_L\wedge\ddc\Psi\wedge\dc f_L .
\]
Terms with $d\zeta_L\wedge\dc\Psi$ or $\ddc\Psi$ are controlled by
$\mathcal W_L$ on the support and hence by \eqref{eq:energy} after
wedging with the remaining factors. This proves \eqref{eq:repl3}.

By \eqref{eq:testenergy}, \eqref{eq:termwise} and
\eqref{eq:repl1}--\eqref{eq:repl2}, the full smoothed test energy
with either $\mathcal T_L$ or $n\mathcal W_L^{n-1}$ tends to $E_*$
with normalization $L^n/c_0$ in the indicated order of limits.
For $n\mathcal W_L^{n-1}$ the part with $\upsilon_L$ has lower limit
at least $E_*-\delta$ by the smooth block limits. Since
$0\le\upsilon_L\le\zeta_L\le1$, the part with $1-\zeta_L$ costs at most
$\delta$ in the double upper limit. Use \eqref{eq:repl2} with
$1-\zeta_L$ for the same bound with $\mathcal T_L$.
Cauchy--Schwarz and \eqref{eq:energy} bound the omitted pairings
by $C\sqrt\delta$. Applying \eqref{eq:repl3} and then removing
$\zeta_L-\upsilon_L$ for $n\mathcal W_L^{n-1}$ costs at most another
$C\sqrt\delta$ in this limit. On a neighborhood of the compact
subsets supporting $\upsilon_L$ the scaled derivatives of $f_L$ are
bounded in $L^2$ by positivity of the two limiting blocks and
\eqref{eq:energy}. More explicitly, keep the term
$\mathcal W_L^{n-1}$ in $\mathcal T_L$. In the scaled frame on
these sets the eigenvalues of $\mathcal W_L$ are bounded above
and below, and $L^n\mathcal W_L^n$ has density bounded above and
below in the product coordinates. Hence the bound for the pairing
with that term controls all frame derivatives on each compact set.
The normal components are
$-D_z f_L+(L/(2\ii))D_\varphi f_L$ in the original logarithmic
coordinates of Proposition~\ref{prop:compact}. Their real parts
converge weakly to $-Df$ by the strong convergence there. The
imaginary parts give zero against the limiting real normal test
in the real pairing. In the limiting integral the same cutoffs
omit at most $\delta$ of the test energy by \eqref{eq:recovery}.
On a fixed inner layer containing the supports, Cauchy--Schwarz
bounds the omitted real pairing by
$\sqrt{\delta}\bigl(\int_{D_q} e(f)\dx\bigr)^{1/2}$ for some $q<1$.
Thus letting $\delta\downarrow0$ gives
\[
 \lim_{\epsilon\downarrow0}\limsup_{L\to\infty}
 \left|\frac{L^n}{c_0}\int df_L\wedge\dc\Psi\wedge\mathcal T_L
            -\int_{D_1} Df^tG^{-1}D(w\circ\Pi)\dx\right|=0 .
\]

\item Finally
$\ddc f_L=L^{-\gamma}(\eta-\omega_L)$ and
$n-\gamma-(n-1)h=\lambda-m$. Since $\Psi$ has compact support
on the inner layer, integration by parts gives
\[
 \frac{L^n}{c_0}\int df_L\wedge\dc\Psi\wedge\mathcal T_L
    =-\frac{L^n}{c_0}\int\Psi\,\ddc f_L\wedge\mathcal T_L
    =\frac{L^{\lambda-m}}{c_0}\int\Psi(\omega_L^n-\eta^n).
\]
Apply \eqref{eq:pair} and \eqref{eq:transferB} separately to both
smooth potentials with a cutoff equal to one on the quotient support.
Replacing $\omega_L^n$ by $c\,d\mu$ costs
$O_w(\epsilon^{-1}L^{\lambda-1/2})+o_L(1)$, which tends to zero
for each fixed $\epsilon$. On outer layers the term left is
$-cL^{-m}\int\Psi F^a(x/L)d\mu/c_0$. Almost everywhere in the
original charts the depths are strictly ordered and the leading
coefficients are nonzero. Thus for fixed $\epsilon$ the quotient
converges there to $D_\epsilon$ in the scaled depths. Bounded
convergence, $cc_Y=c_0$ and Lemma~\ref{lem:variation} give the first
line of \eqref{eq:weak}. On unperturbed layers no term remains.
Subtract the identities for $w_1,w_0$ in \eqref{eq:offset} and use
Proposition~\ref{prop:dense} to conclude.
\end{proofsteps}
\end{proof}

\subsection{The angular spectrum}\label{sec:modes}
We separate variables in \eqref{eq:weak} to determine which modes
must be controlled by the outer perturbation.
Write $S=\sum x_i$, $t_i=x_i/S$, $t_m=1-\sum_{i<m}t_i$ and
$r=S b(t)$. Here $t$ varies in the open simplex.
Let $B_t=D_t^2b/b$ use the almost everywhere Hessian and set
$d\pi=b^{-m}\dd t_1\cdots\dd t_{m-1}$. The affine Hessian identity
$D^2r=S D_t^2 b[dt,dt]$ gives almost everywhere
\begin{equation}\label{eq:polar}
 G=C_*h r^{h-2}\big((h-1)dr^2+r^2B_t[dt,dt]\big),\qquad
                         \dx=r^{m-1}\dd r\,d\pi .
\end{equation}
Consider the form
\[
 \mathfrak a(\phi)=\int D_t\phi^t B_t^{-1}D_t\phi\,d\pi,\qquad
 \mathcal D=\{\phi\in L^2(d\pi)\cap W^{1,1}_{\loc}:
                                      \mathfrak a(\phi)<\infty\}.
\]
For a fixed nonzero $\xi\in C_c^\infty(1,2)$ the lift
$g=\xi(r)\phi(t)$ satisfies
$\int(g^2+e(g))\dx\asymp\|\phi\|_\pi^2+\mathfrak a(\phi)$.
The coordinate maps on this annulus are bi-Lipschitz.
By \eqref{eq:traceG} a Cauchy sequence of lifts has weak derivatives
Cauchy in $L^1$ and an $L^2$ limit of the same form. Slicing at almost
every radius recovers the angular weak derivative. Thus $\mathcal D$
is complete, and is dense in $L^2(d\pi)$ since smooth functions of
compact support have finite energy by the other trace in \eqref{eq:traceG}.

The embedding $\mathcal D\hookrightarrow L^2(d\pi)$ is compact.
Partition a box containing the lifts into cubes of side $\delta$.
For almost every pair $x,y$ of points of a cube in the orthant,
with $v=y-x$, convexity and the Lipschitz bound give
\[
 \int_0^1 v^tG(x+sv)v\dd s\le (DU(y)-DU(x))\cdot v\le C\delta .
\]
The first inequality discards the nonnegative singular part of the
second derivative on almost every line. Use absolute continuity of
Sobolev functions on almost every line in each fixed direction,
followed by Fubini in directions. As in \eqref{eq:mean}, Cauchy--Schwarz
on the segments and integration give
\[
       \|g-\avg_\delta g\|_2^2\le C\delta\int e(g)\dx ,
\]
where $\avg_\delta$ takes averages on cube intersections with the
orthant. These operators have finite rank, proving compactness.

The solution operator for the form $\langle\ ,\ \rangle_\pi+\mathfrak a$
on $L^2(d\pi)$ is compact, self-adjoint, positive and injective.
Thus there is a real orthonormal basis $\phi_j$ with
\[
  \mathfrak a(\phi_j,\phi)=\Lambda_j\langle\phi_j,\phi\rangle_\pi,\quad
  \phi\in\mathcal D,\qquad
  0=\Lambda_0<\Lambda_1\le\cdots\longrightarrow\infty .
\]
The kernel of the angular form consists of constants by connectedness.
For $m=2$ the simplex is the interval $0<t_1<1$, and the same
compactness argument applies up to both endpoints. Put
\[
            a_0=m-h>0,\qquad
      \alpha_j(\alpha_j+a_0)=(h-1)\Lambda_j,\quad\alpha_j\ge0 .
\]
Here $a_0=m-1-m/n\ge 1-2/n>0$, with equality in the first
inequality when $m=2$. Fix $\lambda$ in the range of \eqref{eq:powers} such that
$\gamma=h-\lambda$ avoids every $\alpha_j$. Set
\[
 I=\{j:\alpha_j<\gamma\},\qquad d=|I|,\qquad
 \alpha_*=\min_{j\notin I}\alpha_j>\gamma,\qquad
 \mathsf D_q=\operatorname{diag}_{j\in I}(q^{\alpha_j-\gamma}).
\]
In particular $1\le d<\infty$ and the constant mode is included.

\subsection{The outer perturbation}\label{sec:response}
Write $f_j(r)=\langle f(r,\cdot),\phi_j\rangle_\pi$,
$\widehat F_j^a(r)=\langle F^a(r,\cdot),\phi_j\rangle_\pi$.
Use $\psi=\xi(r)\phi_j(t)$ with $\xi\in C_c^\infty(0,1)$ in
\eqref{eq:weak}. By \eqref{eq:polar} the radial derivative is locally
square integrable on annuli and almost every angular slice belongs
to $\mathcal D$. Thus in the outer case
\begin{equation}\label{eq:euler}
 -(r^{a_0+1}f_j')'+(h-1)\Lambda_j r^{a_0-1}f_j
                 =-C_*h(h-1)r^{m-1}\widehat F_j^{a_\infty}(r).
\end{equation}
On unperturbed layers the right hand side is zero. The homogeneous
solutions are $r^{\alpha_j}$ and $r^{-a_0-\alpha_j}$. The latter has
infinite radial energy at zero and is excluded by \eqref{eq:moments}.
Consequently on unperturbed layers
\begin{equation}\label{eq:series}
 f=\sum_{j\ge0}c_jr^{\alpha_j}\phi_j,\qquad
 \frac1{|D_s|}\int_{D_s} f^2\dx=
 \frac1{|K|}\sum_{j\ge0}\frac{c_j^2 s^{2\alpha_j}}{m+2\alpha_j},
                              \quad 0<s\le1 .
\end{equation}
At $s=1$ this follows by monotone convergence.

In the outer case every coefficient has a finite limit at one by
homogeneity of the equation above $r_+$. By \eqref{eq:trace} this
limit is zero since $C_*-U\asymp1-r$ there. Thus the two endpoint
conditions determine each coefficient uniquely. For $0<r<r_-$
write $f_j=c_j(a_\infty)r^{\alpha_j}$. The second solution
$y_j(s)=s^{-a_0-\alpha_j}-s^{\alpha_j}$ vanishes at one and has
weighted Wronskian
$s^{a_0+1}((s^{\alpha_j})'y_j-s^{\alpha_j}y_j')=a_0+2\alpha_j$.
Integration of \eqref{eq:euler} against $y_j$ gives
\begin{equation}\label{eq:response}
 c_j(a)=-\frac{C_*h(h-1)}{a_0+2\alpha_j}
      \int_{r_-}^{r_+}y_j(s)\widehat F_j^a(s)s^{m-1}\dd s .
\end{equation}
For $j\in I$ the functions $y_j(r)\phi_j(t)$ are mutually orthogonal
and nonzero in $L^2$ of this annulus. Hence the linear map given by
these $d$ functionals is onto $\R^d$. The image of the dense subspace
of smooth functions compactly supported in the open annulus inside
$\inter C$ is still onto, by finite dimensionality. Choose $F_i$,
$i\in I$, mapping to the standard basis. Then $c_j(a)=a_j$ for
$j\in I$. This fixes the family in \eqref{eq:dir} without any boundary
regularity requirement on the eigenfunctions.

\subsection{Control of the inner layers}
For $V_L\Subset G_H$ define $N(H,L,a),S(H,L,a)$ to be respectively
the left sides of \eqref{eq:bootstrap} divided by $L^\gamma,L^\beta$.
Fix $0<s_1<s_2<1$. In one of the original charts of $Y$ used in
Proposition~\ref{prop:compact} average $(P_{H,a}-B)/L^\gamma$ over
all the angles and a fixed tangential ball, at depths $z$ with
$s_1<r(z)<s_2$ and $z_i\ge b_L'$ for all $i$. Call the result
$M_{H,L,a}(z)$ and extend by zero elsewhere. For large $L$ these
averages are in $V_L$ by \eqref{eq:potential} and $x/L=z+O(1/L)$.
Put $A=(A_j)_{j\in I}$, where
\[
 A_j(H,L,a)=
 \frac{\displaystyle\int_{s_1<r(z)<s_2}
                  M_{H,L,a}(z)\phi_j(t(z))\dd z}
      {\displaystyle\int_{s_1}^{s_2}s^{m-1+\alpha_j}\dd s}.
\]
All three measurements are continuous in $a$ by comparison after
\eqref{eq:dir}. Neither the solution nor the measurement is adjusted
by an additive constant.

On a sequence of unperturbed layers $L\to\infty$ satisfying
\eqref{eq:bootstrap}, take the subsequence of
Proposition~\ref{prop:compact}. For fixed $0<q<1$,
\begin{equation}\label{eq:limitA}
 \begin{split}
 A(H,L,a)&\longrightarrow (c_j)_{j\in I},\\
 A(H,qL,a)&\longrightarrow\mathsf D_q(c_j)_{j\in I},\\
 N(H,qL,a)^2&\longrightarrow q^{-2\gamma}|D_q|^{-1}
                                         \int_{D_q} f^2\dx .
 \end{split}
\end{equation}
Indeed use strong convergence on the fixed chart and \eqref{eq:series}.
Replacing $z$ by $qz$ multiplies the rescaled error by $q^{-\gamma}$.
Both lower depth cutoffs in the old coordinates exceed $b_L'/2$
for large $L$, and the intervening strip has vanishing second moment.
The last line is \eqref{eq:moments}. No estimate at $qL$ is needed
to apply these limits.

Choose $0<\kappa<c_vr_-$. All layers of scale at most $\kappa H$
are unperturbed. By \eqref{eq:outer} and the mass ratio at $\kappa H$,
first choose $K_0$ and then $M_0$ sufficiently large to have
$N(H,\kappa H,a)<K_0/2$ and $S(H,\kappa H,a)<M_0$ uniformly.
The outer limit, \eqref{eq:response} and the same change of variables
give
\begin{equation}\label{eq:firstA}
       \sup_{|a|\le1}|A(H,\kappa H,a)-\mathsf D_\kappa a|
                                       \longrightarrow0 .
\end{equation}
Uniformity follows by taking a convergent subsequence of any sequence
of parameters and using the uniqueness in \eqref{eq:euler}.

We now choose a single parameter vector for all inner layers.
\begin{proposition}\label{prop:select}
There are fixed $K_0,M_0,L_{\min}$ such that for every large $H$
one can choose $|a_H|<1$ so that \eqref{eq:bootstrap} holds at all
$L_i=\kappa H\,2^{-i}\ge L_{\min}$ for the solution $P_{H,a_H}$.
\end{proposition}
\begin{proof}
Fix $q=1/2$ and let $d_0=\min_{j\in I}q^{\alpha_j-\gamma}>1$.
Write $N(L),S(L),A(L)$ with $H,a$ suppressed. In this proof take
only $L\le\kappa H$. Indeed, if $x/H$ is in the support of a
perturbing function, then $v\ge c_vr(x)>c_vr_-H>\kappa H$.
Thus $\eta^n=c\,d\mu$ on $V_L$. Whenever $N(L)\le K_0$ and
$S(L)\le M_0$, we have $S(qL)<M_0$ by \eqref{eq:supstep},
enlarging $M_0$ once. Under the same hypotheses, for some
$\delta_0>0$ and any prescribed $\epsilon>0$, at sufficiently large
scales we have
\begin{equation}\label{eq:step}
 |A(qL)-\mathsf D_q A(L)|<\epsilon,\qquad
           |A(L)|\le\delta_0\ \Longrightarrow\ N(qL)<K_0 .
\end{equation}
Failure of the first inequality contradicts \eqref{eq:limitA} along
a sequence. For the second, the squared limiting norm at the next
scale is at most
$q^{2(\alpha_*-\gamma)}K_0^2+C_{q,I}\delta_0^2$ by \eqref{eq:series}.
Choose $\delta_0$ so this is strictly below $K_0^2$ and again use
\eqref{eq:limitA}. Fix $\delta_*<\min(1/2,\delta_0)$ positive and
$\epsilon<(d_0-1)\delta_*/2$. Choose $L_{\min}$ for all these estimates.
At any of these scales with $N(L)\le K_0$ and $S(L)\le M_0$,
if $|A(L)|\ge\delta_*$ then
\[
 |A(qL)|\ge d_0|A(L)|-\epsilon>|A(L)|,\qquad
 \dist\bigl(0,[\mathsf D_q A(L),A(qL)]\bigr)
           \ge d_0\delta_*-\epsilon>0 .
\]

Write $A_i=A(H,L_i,\cdot)$ and similarly $N_i,S_i$. Consider
\[
          \mathcal U_i=\{a\in\mathbb B^d:
                        N_l(a)<K_0\text{ for }0\le l\le i\}.
\]
On $\cl{\mathcal U_i}$ all these inequalities hold weakly and
$S_l\le M_0$ by induction from the first layer. Thus \eqref{eq:step}
applies there. By \eqref{eq:firstA}, $\mathcal U_0=\mathbb B^d$,
$|A_0|>1/2$ on the sphere and $\deg(A_0,\mathcal U_0,0)=1$.
We claim $|A_i|\ge\delta_*$ on $\partial\mathcal U_i$. On the unit
sphere this follows by increase from the first layer. At any other
boundary point $N_l=K_0$ for some $1\le l\le i$. Thus
$|A_{l-1}|>\delta_0$ by \eqref{eq:step}, and the same increase applies.

Hence $A_{i+1}$ and $\mathsf D_qA_i$ are homotopic avoiding zero
on $\partial\mathcal U_i$. The positive diagonal matrix can be
joined to the identity through positive diagonal matrices. On
$\mathcal U_i\setminus\mathcal U_{i+1}$ we have $N_{i+1}\ge K_0$,
so $|A_i|>\delta_0$ and $A_{i+1}\ne0$. By excision and homotopy
invariance of Brouwer degree,
\[
 \deg(A_{i+1},\mathcal U_{i+1},0)=\deg(A_{i+1},\mathcal U_i,0)
                                =\deg(A_i,\mathcal U_i,0)=1 .
\]
Take a zero on the last layer inside its parameter domain. All
bounds hold for that same solution, independently of the number of
layers.
\end{proof}

\subsection{Passage to the complete metric}\label{sec:complete}

\begin{proof}[Proof of Theorem~\ref{thm:main}]
\leavevmode
\begin{proofsteps}
\item Use Proposition~\ref{prop:select} and set $P_H=P_{H,a_H}$,
$\eta=\ddc P_H$. Between two successive layers $1+\tau$ is comparable
to the larger scale. The last scale is bounded, and outside the
first layer $\tau\asymp H$ so that \eqref{eq:outer} applies.
By \eqref{eq:potential} and $\beta<h$, adding a single constant
independent of $H$ gives $p_H=P_H+C_1\ge1$ with
\begin{equation}\label{eq:gb}
 |p_H-B|\le C(1+\tau)^\beta,\qquad
                  c_1(1+\tau)^h\le p_H\le C_2(1+\tau)^h
                  \quad\text{on }\cl G_H .
\end{equation}

\item We use $\theta|_M=\ddc\tau_0$ from Section~\ref{sec:volume}
to prove
\begin{equation}\label{eq:boundtrace}
       \sup_{\partial G_H}
       \big(\tr_\eta\theta+|\partial p_H|_\eta^2\big)\le\e^{CH}.
\end{equation}
By \eqref{eq:rho} and the determinant bounds in \eqref{eq:dir},
the functions $b_H+\e^{CH}\rho_H$ and $b_H+\e^{-CH}\rho_H$ have
determinant above and below the prescribed density, respectively.
They agree with $P_H$ on the boundary. Comparison and then
differentiation along the inward normal yield
\[
 \begin{aligned}
  \e^{CH}\rho_H&\le P_H-b_H\le\e^{-CH}\rho_H &&\text{in }G_H,\\
  dP_H&=k_H d\rho_H,\qquad \e^{-CH}\le k_H\le\e^{CH}
                     &&\text{on }\partial G_H .
 \end{aligned}
\]
Dividing $P_H-b_H$ by $\rho_H$ near the boundary bounds the real
Hessian on pairs of tangents. The complex tangent block is the
restriction of $k_H\ddc\rho_H$, so both it and its inverse have
exponential bounds.

For a point $p\in\partial G_H$ and a real unit tangent $v$ there
exists a real holomorphic field $V'$ on $M$ with
\[
 V'(p)=v,\qquad d(V'\rho_H)(p)=0,\qquad
                           \|V'\|_{C^2(\cl G_H)}\le\e^{CH}.
\]
Indeed a fixed twist $T_X\otimes\cO_X(lD)$ generates first jets.
Multiply generators for a smaller twist by sections of a very ample
power to prescribe the value and then its first derivatives.
Compactness gives uniformly bounded right inverses to the jet maps.
In a fixed coordinate chart prescribe $v+Az$ to first order, with
$A$ complex linear satisfying $d\rho_H(p)A=-D^2\rho_H(p)(v,\cdot)$.
Writing real covectors as real parts of complex linear functionals
gives such an $A$ with $|A|\le\e^{CH}$ by \eqref{eq:rho}. Multiply
this jet by $s_D^l$ for the defining section $s_D$, realize it by
a global section and divide by $s_D^l$. Its norm denominator is
bounded below by $\e^{-CH}$ on a larger box. Taking real parts gives
the claimed field.

Fix a smooth embedding $\iota$ of $X$ into Euclidean space and let
$\phi_p=|\iota-\iota(p)|^2$. Taylor's formula in a ball of radius
$\e^{-C'H}$ inside the larger box gives
$|V'P_H|\le\e^{CH}\phi_p$ on the boundary near $p$. Enlarge the
exponent to obtain this on the rest of the boundary.
Differentiating \eqref{eq:dir} along the local holomorphic flow gives
\[
 \Delta_\eta(V'P_H)=
 \frac{\mathcal L_{V'}((1+H^{-\lambda}F^{a_H}(x/H))d\mu)}
                     {(1+H^{-\lambda}F^{a_H}(x/H))d\mu}.
\]
The absolute value is at most $\e^{CH}$ by the fixed smooth family,
the normal crossing expression and the derivative bounds on the box.
Here $\Delta_\eta=\tr_\eta\ddc$ on functions. Put $T=\tr_\eta\theta$.
The determinant upper bound implies $T\ge\e^{-CH}$. Thus
$Z=\e^{C_3H}\phi_p-\e^{C_4H}\rho_H$ dominates both signs of $V'P_H$
on the boundary and satisfies
$\Delta_\eta Z\le(C\e^{C_3H}-H^{-1}\e^{C_4H})T
\le-|\Delta_\eta(V'P_H)|$ for successive choices of $C_3,C_4$.
The maximum principle gives $|V'P_H|\le Z$ on $G_H$. At $p$ both
sides vanish. Differentiating inward and using the boundary gradient
bound yields $|D^2P_H(v,\mathbf n)|\le\e^{CH}$ for the inward unit
normal $\mathbf n$. Its complex rotation is tangent, so this controls
the mixed complex entries. In a unitary frame write the tangent block
as $A_0$, the mixed column as $b_0$ and the normal entry as $d_0$.
Then
\[
                d_0=\det\eta/\det A_0+b_0^*A_0^{-1}b_0 .
\]
Together with the determinant lower bound this proves \eqref{eq:boundtrace}.

\item We pass to a limit on compact sets and estimate the gradient
on the moving annulus. From \eqref{eq:dir},
\[
 \Ric(\eta)=-\ddc\log(1+H^{-\lambda}F^{a_H}(x/H))
                                    \ge-CH^{-\lambda}H_H ,
\]
where $H_H=\ddc R_H$ is the auxiliary form of Section~\ref{sec:regularize}
at scale $H$. Indeed the terms with one depth Hessian and those with
two depth derivatives are bounded by the two corresponding parts of
$H_H$. For the identity map to $(X,\theta)$ the Bochner inequality
gives
\[
       \Delta_\eta\log T\ge-C_5T-CH^{-\lambda}\tr_\eta H_H .
\]
In $\eta$-normal coordinates diagonalizing $\theta$, the Ricci term
is the sum of its diagonal entries weighted by $\theta_{i\bar i}/T$.
The target curvature term is bounded below by $-C_5T$ and the square
of the covariant derivative of the differential divided by $T$
dominates $|\partial T|_\eta^2/T^2$ by Cauchy--Schwarz. Hence
\begin{equation}\label{eq:logtrace}
 \Delta_\eta\bigl(\log T-s p_H+(C_5+1)\tau_0+C H^{-\lambda}R_H\bigr)
                                                 \ge T-ns .
\end{equation}
For $s=1$ the expression in parentheses on the boundary is at most
$CH-c'H^h$ by \eqref{eq:boundtrace} and \eqref{eq:gb}. At an interior
maximum $T\le n$ and $-p_H+(C_5+1)\tau_0$ is bounded above uniformly.
This bounds $T$ on each fixed compact set. For $s=H^{1-h}$ the
boundary and interior maxima are at most $CH$, and moving $sp_H$
back costs at most $C'H$. Thus $\sup_{\cl G_H}T\le\e^{CH}$.

Each fixed coordinate ball relatively compact in $M$ is eventually
disjoint from the support of the volume perturbation. The determinant
and the first trace estimate give uniform ellipticity there.
Indeed if $\lambda_i$ are the eigenvalues of $\eta$ relative to
$\theta$, then $\sum_i\lambda_i^{-1}\le C$ gives
$\lambda_i\ge C^{-1}$. Together with $\prod_i\lambda_i\le C'$
this gives $\lambda_i\le C'C^{n-1}$. After rescaling the ball apply
\cite[Proposition~2.1]{HT} to the Ricci-flat metrics on such balls
to obtain all interior derivative bounds on smaller balls. The
Euclidean Laplacian of $p_H$ is four times the coordinate trace of
$\eta$, so \eqref{eq:gb} and interior estimates give smooth compactness
of the potentials. Along a diagonal subsequence $p_H\to P$ smoothly
on compact subsets, $\omega=\ddc P>0$ satisfies \eqref{eq:main} and
the bounds \eqref{eq:gb} pass to $P$.

To estimate gradients on the moving outer annulus use a fixed
generating family of the twisted vector fields above divided by
$s_D^l$, taking real and imaginary parts. Unit vectors are their
linear combinations with coefficients bounded by $\e^{CH}$ by
surjectivity of evaluation on the compact manifold. The same flow
calculation and the boundary first derivative estimate bound
$|\Delta_\eta(V'P_H)|$ and the boundary values of $|V'P_H|$ by
$\e^{CH}$. Use $\e^{C_6H}-\e^{C_7H}\rho_H$ as barrier as before.
It follows that $|\partial p_H|_\theta\le\e^{CH}$. With the second
trace bound this gives
\begin{equation}\label{eq:rough}
                \sup_{\cl G_H}|\partial p_H|_\eta^2\le\e^{CH}.
\end{equation}

\item Fix $1/h<q<1$ and $\varepsilon>0$. Set
$\mathcal F(s)=\log s+\varepsilon s^q$ and $G'=|\partial p_H|_\eta^2$.
On the closed support of the perturbation and on $\partial G_H$,
\eqref{eq:gb} and \eqref{eq:rough} imply
\[
             G'\exp(-\mathcal F(p_H))
                \le C\exp(CH-c'\varepsilon H^{hq})\longrightarrow0 .
\]
At any positive maximum elsewhere the metric is Ricci-flat nearby.
In its normal coordinates, with $p=p_H$, one has
\[
 \Delta_\eta G'=n+\sum_{i,j}|p_{ij}|^2,\qquad
                G'_i=p_i+\sum_j p_{ij}\overline{p_j}
                              =\mathcal F'(p)G'p_i .
\]
Thus $\sum|p_{ij}|^2\ge(\mathcal F'G'-1)^2$. The maximum principle
applied to $\log G'-\mathcal F(p)$ gives
\[
 0\ge\frac{n+1}{G'}-(n+2)\mathcal F'(p)-\mathcal F''(p)G',
 \qquad G'\le(n+2)\frac{\mathcal F'(p)}{-\mathcal F''(p)}
                                  \le\frac{n+2}{1-q}p .
\]
At an interior maximum this bounds $G'\exp(-\mathcal F(p))$
by $(n+2)/(1-q)$. At a maximum on the boundary or on the support
of the perturbation the bound tends to zero for fixed $\varepsilon$.
Passing to the same subsequence on compact subsets therefore gives
\[
             |\partial P|_\omega^2\le
              \frac{n+2}{1-q}P\exp(\varepsilon P^q).
\]
Now let $\varepsilon\downarrow0$ to get
$|\partial P|_\omega^2\le(n+2)P/(1-q)$.
Consequently $\sqrt P$ is a proper Lipschitz exhaustion, so every
divergent curve has infinite length. This proves completeness.
For large $R$ the ball about $o$ is contained in
$\{\tau\le CR^{2/h}\}$, of volume at most $C'R^{2m/h}$ by the
normal crossing expression for $d\mu$.

For the reverse estimate fix a small relatively compact tangential
ball in a chart of $Y$. Keep the tangential point and angles fixed
along the curves
\[
 w_j(s)=\exp(-l_js/2+\ii\varphi_j),\qquad
     l_1=1,\quad 1\le l_j\le2\ (j>1),\qquad s\ge s_0 ,
\]
where $s_0$ is fixed sufficiently large. The starting points lie
in a compact subset of $M$. Write $\log w_j=u_j+\ii\varphi_j$
and let $A_l(s)$ be the angular average of $P$. Since angular
derivatives integrate to zero,
\[
 A_l''(s)=\tfrac14\avg_{\varphi}\sum_{i,j}l_i l_j P_{u_i u_j}
   =\avg_{\varphi}\sum_{i,j}l_i l_j
               P_{\log w_i\,\overline{\log w_j}}\ge0 .
\]
This is a fixed positive multiple of the mean squared speed.
By \eqref{eq:gb},
$0\le A_l(s)\le Cs^h$. Bound the slopes at $S,2S$ by secants to
$S/2,4S$ to obtain $\int_S^{2S} A_l''\dd s\le CS^{h-1}$.
Cauchy--Schwarz bounds the average length on this interval by
$CS^{h/2}$. Summing over dyadic intervals, for any $s\in[L,2L]$
at least half of the angles have endpoints at distance at most
$CL^{h/2}$ from $o$, uniformly in $l$ and the tangential point.

The residue on $Y$ has no zeros. The measure in these coordinates
is therefore comparable to
$s^{m-1}\dd s\dd l_2\cdots\dd l_m\dd\varphi\,dV_\xi$.
Integrating over the endpoints just found gives
$\Vol_\omega B_\omega(o,CL^{h/2})\ge c'L^m$. Since
$2m/h=2mn/(m+n)$, this proves \eqref{eq:growth} and completes the
proof.
\end{proofsteps}
\end{proof}

\section{Boundary cases and the role of ampleness}\label{sec:tyend-cases}

We return to a reduced simple normal crossings divisor
$D=\sum_{i=1}^m D_i\in|-K_X|$ on a smooth connected projective Fano
$n$-fold $X$. In the first two subsections each $D_i$ is ample.
We recall the prescribed volume equation on $M=X\setminus D$,
\begin{equation}\label{eq:tyend-volume}
     \omega^n=c\,d\mu,\qquad
     d\mu=(\ii)^{n^2}\Omega\wedge\overline\Omega,\qquad c>0,
\end{equation}
where $\divisor_X\Omega=-D$.

\subsection{Two ample curves on a surface}\label{sec:surface}

\begin{proposition}\label{prop:tyend-cases}
Under the hypotheses of Theorem~\ref{thm:tyend-free}, the pair
consists of a line and a smooth conic in $\PP^2$, or of two
hyperplane sections of a smooth quadric in $\PP^3$. In both
cases $\pi_1(M)\simeq\Z$ and $M$ has finite topological type.
Its Euler characteristic is one in the first case and two in
the second.
\end{proposition}

\begin{proof}
Write $D=A+B$. By adjunction,
\[
       2-2g(A)=A\cdot B=2-2g(B)>0 .
\]
Thus both curves are rational and meet transversely at two distinct
points. Set $a=A^2$ and $b=B^2$. Both are positive integers.
Since $H^1(X,\mathcal O_X)=0$ by Kodaira vanishing, restriction gives
\[
  0\longrightarrow\mathbb C\longrightarrow H^0(X,\mathcal O_X(A))
    \longrightarrow H^0(\mathbb P^1,\mathcal O_{\mathbb P^1}(a))
      \longrightarrow0 .
\]
In particular $h^0(X,\mathcal O_X(A))=a+2$ and $|A|$ is base point free.
Indeed, the restricted sections generate along $A$, and the defining
section of $A$ is nonzero elsewhere. The associated morphism is finite
onto its image, since a positive-dimensional fibre would contain a
curve of $A$-degree zero.

If $a=1$, this morphism is finite of degree one onto $\mathbb P^2$,
hence an isomorphism. Then $A$ is a line and $B$ a smooth conic.
The same conclusion holds with $A$ and $B$ interchanged if $b=1$.
If $a,b\ge2$, then
\[
 h^0(X,\mathcal O_X(A))\ge4>3=h^0(B,\mathcal O_B(A)).
\]
A nonzero section of $\mathcal O_X(A-B)$ has no zeros, since
$(A-B)\cdot B=2-b\le0$ and $B$ is ample. Thus $A\sim B$ and $a=b=2$.
The morphism defined by $|A|$ has nondegenerate image in $\mathbb P^3$.
The product of its degree and the degree of the image is two.
The image is therefore an irreducible quadric and the map is finite
birational. An irreducible quadric surface is normal, since it is a
hypersurface with at most an isolated singularity. Thus the map is an
isomorphism, the quadric is smooth, and $A,B$ are two smooth
hyperplane sections of $\mathbb P^1\times\mathbb P^1$ in its Segre
embedding. The two possible self-intersection pairs are $(1,4)$ and
$(2,2)$, up to order.

In both cases one can write
\begin{equation}\label{eq:tyend-affine}
  M \simeq \{(u,v,z)\in\mathbb C^2\times\mathbb C^*:uv=F(z)\},
\end{equation}
where $F$ has $d$ distinct nonzero roots and degree $d$, with
$d=1$ and $2$, respectively. For the first pair, put the line at
infinity. The quadratic part of the affine equation of the conic
has two different linear factors. Taking these as coordinates,
translating, and rescaling gives
\[
       D=\{T=0\}+\{UV=T^2\},\qquad
       M=\mathbb C^2\setminus\{uv=1\},\qquad z=uv-1 .
\]
Thus $F(z)=1+z$. For the quadric take the two hyperplane equations
as coordinates $a_0,a_1$. The restriction of its defining quadratic
form to $a_0=a_1=0$ is nondegenerate, since this line meets the
quadric in two distinct points. Completing the square in the other
two coordinates gives $UV=Q(a_0,a_1)$. Smoothness of the quadric
makes $Q$ nondegenerate, and smoothness of the sections gives
$Q(1,0)Q(0,1)\ne0$. Taking $a_0=1$ and $z=a_1/a_0$ gives
$F(z)=Q(1,z)$. This description retains every transverse pair.

The locus $u\ne0$ in \eqref{eq:tyend-affine} is $(\mathbb C^*)^2$
with coordinates $u,z$. Its complement consists of $d$ disjoint
affine lines $u=0$, one over each root of $F$. Inclusion induces a
surjection on fundamental groups, with kernel normally generated by
meridians of these lines. Indeed a loop can be perturbed off the lines,
and a transverse null homotopy meets them at finitely many points whose
small boundary circles give the meridians. At $v=0$ a meridian about
each line is given by rotating $u$ once with $z$ fixed at the root.
All meridians about the same line are conjugate up to orientation,
by transport along the line. The resulting quotient kills just the
$u$-generator and retains the $z$-generator. Additivity of the compactly supported
Euler characteristic and Poincar\'e duality now give
\begin{equation}\label{eq:tyend-top}
       \pi_1(M)\simeq\mathbb Z,\qquad b_1(M)=1,\qquad
       \chi(M)=\chi_c((\mathbb C^*)^2)+d\chi_c(\mathbb C)=d .
\end{equation}
Here $M$ has finite topological type, for instance by taking the
oriented real blow-up of the normal crossings divisor and rounding the
corners. In particular $b_2(M)<\infty$.
\end{proof}

A complete flat metric would make $M$ aspherical, hence homotopy
equivalent to $S^1$ by \eqref{eq:tyend-top}, contradicting $\chi(M)>0$.

\begin{proof}[Direct proof of Theorem~\ref{thm:tyend-free}\textup{(i)}]
A solution of \eqref{eq:tyend-volume} makes $\Omega$ a nowhere vanishing
holomorphic two-form of constant norm. In this frame the Chern
connection of the canonical bundle has connection form
$\partial\log|\Omega|_\omega^2=0$. Since $\omega$ is K\"ahler,
$\Omega$ is parallel for the Levi-Civita connection. Thus the full
holonomy lies in $\mathrm{SU}(2)$, and the metric is hyperk\"ahler.

By \eqref{eq:tyend-top} the metric cannot be flat. Ozuch's energy
bound \cite[Theorem~A]{TYEndOzuch} applies to this complete noncompact
Ricci-flat four-manifold with finite $b_2$ and yields
\[
                    \int_M |\mathrm{Rm}|^2\,\mathrm dV_\omega<\infty .
\]
The vanishing theorem of Sun and Zhang
\cite[Corollary~7.6]{TYEndSunZhang} for nonflat hyperk\"ahler
four-manifolds of finite curvature energy now gives $b_1(M)=0$,
contradicting \eqref{eq:tyend-top}.
\end{proof}

Sun and Zhang explicitly discuss the affine conic complement after
\cite[Corollary~7.6]{TYEndSunZhang}. The energy bound above removes
the finite-energy hypothesis in that application. The same argument
excludes any complete Ricci-flat K\"ahler metric whose canonical
connection has finite holonomy. Indeed, on the connected finite cover
trivializing this holonomy the metric is hyperk\"ahler, $b_2$ is finite,
and the fundamental group is still infinite cyclic. The Euler
characteristic is multiplied by the degree. For a general Ricci-flat
K\"ahler metric flatness of the canonical connection alone does not
give a global parallel volume form. We remove the holonomy assumption
by a different argument in Appendix~\ref{sec:tyend-free}.

\subsection{More components than the dimension}\label{sec:torus}

\begin{proof}[Proof of Theorem~\ref{thm:tyend-torus}]
For $n=1$ the Fano curve is $\PP^1$ and the reduced anticanonical
divisor consists of two distinct points, which can be sent to the
two coordinate points. For the classification assume now that
$n\ge2$. For $|I|\le n-1$ set
$X_I=\bigcap_{i\in I}D_i$, with $X_\varnothing=X$.
These intersections are nonempty, smooth, and connected of the
expected dimension. In fact, on a preceding connected stratum $Y$ of
dimension at least two the next defining section cuts out a smooth divisor
$E$. It cannot vanish identically by transversality or be nowhere
zero by ampleness. Serre duality and Kodaira vanishing give
\[
 H^1(Y,\mathcal O_Y(-E))^\vee
     \simeq H^{\dim Y-1}(Y,K_Y+E)=0.
\]
The restriction sequence gives $H^0(E,\mathcal O_E)=\mathbb C$.
This proves the assertion by induction down to curves.

By adjunction $-K_{X_I}\sim\sum_{j\notin I}D_j|_{X_I}$.
For $|I|=n-1$ and $C=X_I$ we obtain
\begin{equation}\label{eq:tyend-count}
  2-2g(C)=\sum_{j\notin I}\deg(D_j|_C)\ge m-n+1\ge2 .
\end{equation}
Every summand is a positive integer. Thus $m=n+1$, $C\simeq\mathbb P^1$,
and each of the two degrees equals one.

Fix $i\ne j$ and take $I$ to consist of all the other indices.
Then $L=D_j-D_i$ restricts trivially to $C$. To lift this identity
one stratum at a time, let $Y=X_J$ and $E=D_k|_Y$, where
$i,j,k\notin J$ are distinct. Adjunction gives
\[
 L|_Y-E\ \sim\ K_Y+
       \left(2D_j+\sum_{\nu\notin J\cup\{i,j,k\}}D_\nu\right)\bigg|_Y .
\]
The class in parentheses is ample, so
$H^1(Y,\mathcal O_Y(L|_Y-E))=0$. If $L|_E$ is trivial, a nowhere
vanishing section on $E$ extends to $Y$. Its zero divisor is disjoint
from $E$. Such a nonempty divisor would contain a projective curve
since $\dim Y\ge2$, contradicting ampleness of $E$. Hence $L|_Y$
is trivial. Induction gives $D_i\sim D_j$ on $X$.

Write $H$ for the common ample class. By \eqref{eq:tyend-count},
$H^n=1$. The $n+1$ defining sections have no common zero by simple
normal crossings and give a morphism $\Phi:X\to\mathbb P^n$ with
$\Phi^*\mathcal O(1)=\mathcal O_X(H)$. It is finite by ampleness,
hence surjective, of degree $H^n=1$. Normality of $\mathbb P^n$
gives an isomorphism taking each $D_i$ to a coordinate hyperplane.
This proves \eqref{eq:tyend-pair}.

For all $n\ge1$ we now have $M=(\mathbb C^*)^n$. Set $z_j=Z_j/Z_0$,
$w_j=\log z_j$ locally and, locally in this discussion, $x_j=\log|z_j|$. The forms $\mathrm dw_j$
are global. The logarithmic volume form has divisor $-D$, so
\[
       \Omega=\kappa\,\mathrm dw_1\wedge\cdots\wedge\mathrm dw_n
           \qquad(\kappa\in\mathbb C^*),
\]
since the ratio extends to an invertible function on $\mathbb P^n$.
With $\mathbf 1=(1,\ldots,1)^{\mathsf T}$, put
\begin{equation}\label{eq:tyend-potential}
   B=I_n-\frac{\mathbf 1\mathbf 1^{\mathsf T}}{n+1},\qquad
   a=2\left(\frac{c(n+1)|\kappa|^2}{n!}\right)^{1/n},
   \qquad P=a x^{\mathsf T}Bx .
\end{equation}
The eigenvalues of $B$ are $1/(n+1)$ on $\mathbb R\mathbf 1$
and one on its orthogonal complement. Thus $P\ge0$ is smooth and
proper, since the angular variables range over a compact torus.
As $\partial x_j=\mathrm dw_j/2$, we have
\[
 \omega=\frac{\mathrm i a}{2}\sum_{j,k=1}^n B_{jk}
         \,\mathrm dw_j\wedge\mathrm d\overline w_k,\qquad
 \omega^n=\frac{n!(a/2)^n}{(n+1)|\kappa|^2}\,\mathrm d\mu
          =c\,\mathrm d\mu .
\]
In the logarithmic coordinates the metric is the product of a
Euclidean space of dimension $n$ with a flat compact $n$-torus.
It is complete and flat, with ball growth comparable to $R^n$.
Equivalently, for $t_i=-\log\|Z_i\|_{\mathrm{FS}}^2$ and
$\bar t=(n+1)^{-1}\sum_{i=0}^n t_i$, the identity
$t_j-t_0=-2x_j$ gives
$P=(a/4)\sum_{i=0}^n(t_i-\bar t)^2$.

For any complete $g$ with nonnegative Ricci curvature on $M$,
fix a lift $\widetilde o$ of $o$ to the universal cover. The
$n$ generators of $\mathbb Z^n$ have bounded displacement there.
Taking their integer combinations of word length at most a fixed
multiple of $R$ gives at least $c_oR^n$ deck transformations of
displacement at most $R$, for large $R$. The part of a Dirichlet
domain in $B(\widetilde o,R)$ projects onto $B_g(o,R)$ with
multiplicity one almost everywhere, by minimizing lifts. Its
translates by these transformations are disjoint up to null sets
and lie in $B(\widetilde o,2R)$. Bishop--Gromov comparison yields
\begin{equation}\label{eq:tyend-packing}
 c_o R^n\operatorname{Vol}_g B_g(o,R)
       \le \operatorname{Vol}_{\widetilde g}B(\widetilde o,2R)
       \le \omega_{2n}(2R)^{2n},
\end{equation}
where $\omega_{2n}$ is the volume of the Euclidean unit ball.
This proves the asserted upper bound.
\end{proof}

For $m=n+1$ the formal exponent $2mn/(m+n)$ is
$n+n/(2n+1)>n$. Thus \eqref{eq:tyend-volume} has a complete solution
with a proper potential, whereas the growth law $R^{2mn/(m+n)}$
is impossible for every complete Ricci-flat metric on this complement.

\subsection{The component count without individual ampleness}
\label{sec:tyend-general}

We now drop the assumption that the individual components are
ample, keeping all other assumptions on $X$ and $D$. Put
\[
  r_D=\dim_{\mathbb Q}\operatorname{span}_{\mathbb Q}
       \{[D_1],\ldots,[D_m]\},
\]
where the classes lie in $H^2(X,\mathbb Q)$.

\begin{proposition}\label{prop:tyend-general}
One has $b_1(M)=m-r_D\le n$. Equality $m=n+r_D$ holds if and only
if $(X,D)$ is a toric pair with its full toric boundary.
In the equality case $M\simeq(\mathbb C^*)^n$ and
\eqref{eq:tyend-volume} admits a complete flat solution with a smooth
proper potential bounded from below. In all cases every complete
Riemannian metric $g$ on $M$ with $\operatorname{Ric}_g\ge0$ satisfies
\begin{equation}\label{eq:tyend-general-growth}
          \operatorname{Vol}_g B_g(o,R)=O_{g,o}(R^{2n-m+r_D}).
\end{equation}
\end{proposition}

\begin{proof}
Remove the union of all pairwise intersections from $X$. A cycle
of real dimension at most two and any bounding chain of dimension
at most three may be made transverse to the finitely many strata
of this union, relative to any boundary already disjoint from it.
Each stratum has real codimension at least four, so the transverse
chains avoid the union. Thus $H^1$ and $H^2$ over $\Q$ are unchanged.
The remaining parts of the $D_i$ are disjoint connected smooth
hypersurfaces. The Thom isomorphism and the cohomology sequence
of the complement give
\[
  0=H^1(X,\mathbb Q)\longrightarrow H^1(M,\mathbb Q)
   \longrightarrow\mathbb Q^m
   \xrightarrow{\ e_i\mapsto [D_i]\ } H^2(X,\mathbb Q).
\]
Here the vanishing follows from Kodaira vanishing and Hodge symmetry.
This proves the formula for $b_1(M)$.

The pair is log canonical and $K_X+D\sim0$. The rank of the component
classes modulo algebraic equivalence equals $r_D$, since $X$ is
smooth projective and the first Chern class identifies the rational
N\'eron--Severi group with its image in rational cohomology.
The decomposition $D=\sum_i D_i$ has complexity $n+r_D-m$.
The infimum over decompositions is nonnegative by
\cite[Corollary~1.3]{TYEndBMSZ}, so this number is nonnegative.
If it vanishes, \cite[Theorem~1.2]{TYEndBMSZ} gives a toric
boundary $D'\ge D$, since $D$ is reduced. As $D'\sim -K_X\sim D$,
the effective linearly trivial divisor $D'-D$ is zero. Conversely
the open orbit of a toric pair has first Betti number $n$.
The invariant logarithmic volume form of the open torus has simple
poles precisely along the toric boundary, as is seen in every smooth
toric chart. It agrees with $\Omega$ up to a nonzero constant, so
\eqref{eq:tyend-potential} gives the assertion about the metric.

Finally, let $q=b_1(M)$. Choose $q$ elements of $\pi_1(M)$ whose
images form a basis of its free abelian quotient. Ordered products
of powers of these elements with sum of absolute exponents at most
$cR$ give at least $c'R^q$ distinct group elements of displacement
at most $R$ at a fixed lift of $o$, for $c>0$ sufficiently small.
Distinctness follows upon passage to the abelian quotient.
Using these elements in \eqref{eq:tyend-packing} yields
\eqref{eq:tyend-general-growth}.
\end{proof}

It follows that the exponent $2mn/(m+n)$ is impossible whenever
$m-r_D>2n^2/(m+n)$. The number of components alone does not
determine solvability even for $m>n$.

\begin{proposition}\label{prop:tyend-blowup}
For each of $(n,m)=(2,3)$ and $(2,4)$ there are smooth projective
Fano pairs with reduced simple normal crossings anticanonical boundary
for which \eqref{eq:tyend-volume} has a complete solution, and others
for which it has none.
\end{proposition}

\begin{proof}
For the positive examples take the coordinate triangle in $\mathbb P^2$
and the four coordinate curves on $\mathbb P^1\times\mathbb P^1$,
respectively. Both are toric pairs.

For the negative examples let $L$ be a line and $Q$ a smooth conic
in $\mathbb P^2$ meeting transversely. Blow up $k=1$ or $2$ of
their two intersection points. Write $\pi:X'\to\mathbb P^2$ for
the blow-up, $H$ for the pullback of a line, and $E_j$ for the
exceptional curves. With primes denoting strict transforms, we have
\begin{align*}
 D'&=L'+Q'+\sum_{j=1}^k E_j \\
   &\sim \left(H-\sum_j E_j\right)
        +\left(2H-\sum_j E_j\right)+\sum_j E_j
     =3H-\sum_j E_j\sim-K_{X'} .
\end{align*}
This surface is Fano. Indeed $(-K_{X'})^2=9-k>0$ and the
anticanonical degree of each $E_j$ is one. For any other irreducible
curve, the degree $a$ of its plane image is positive and each
multiplicity at a blown-up point is at most $a$, so its anticanonical
degree is at least $(3-k)a>0$. Apply the Nakai--Moishezon criterion.
The two branches at each centre meet its exceptional curve at
different points, transversely. Thus $D'$ is reduced with simple
normal crossings and has $2+k$ components. Since $E_j^2=-1$, the
components are no longer all ample.

The blow-up gives an isomorphism
\[
     X'\setminus D'\simeq\mathbb P^2\setminus (L+Q).
\]
Moreover $K_{X'}+D'=\pi^*(K_{\mathbb P^2}+L+Q)$ with compatible
choices of canonical divisors. Locally the pullback of
$\mathrm dx/x\wedge\mathrm dy/y$ under $x=s$, $y=st$ is
$\mathrm ds/s\wedge\mathrm dt/t$. Thus the volume forms agree
on the common complement up to a nonzero constant.
Theorem~\ref{thm:tyend-free}(i) applied to the original plane
pair excludes a complete solution for every normalization.
Part~(ii) also excludes a complete Ricci-flat Riemannian metric
on the isomorphic complement.
\end{proof}

In arbitrary dimension the coordinate boundary of $(\mathbb P^1)^n$
has $2n$ components and open orbit $(\mathbb C^*)^n$. For $n\ge2$
its components are not ample. Thus the bound $m\le n+1$ in the
range $m>n$ requires a hypothesis beyond ampleness of the sum.

\appendix
\section{The surface obstruction without a prescribed volume form}
\label{sec:tyend-free}

We prove Theorem~\ref{thm:tyend-free}(ii). The direct proof of
part~(i) in Section~\ref{sec:surface} uses a parallel two-form.
Here we use a period of a closed one-form and the geometry of the
end, with estimates from \cite{TYEndOzuch,TYEndLiZhang}.

Let $D=A+B$ be as in Theorem~\ref{thm:tyend-free} and suppose that
$M=X\setminus(A+B)$ carries a complete Ricci-flat Riemannian
metric $g$. By Proposition~\ref{prop:tyend-cases} and the observation
following its proof, $g$ is nonflat. Fix $o\in M$.
Use $r=d_g(o,\cdot)$, $B_R=B_g(o,R)$. By \eqref{eq:tyend-affine}
we have a global real closed one-form and a loop
\begin{equation}\label{eq:tyend-period}
  \eta_0=\frac{1}{2\pi}\operatorname{Im}\frac{\mathrm dz}{z},
  \qquad \gamma(\theta)=(1,F(e^{\mathrm i\theta}),e^{\mathrm i\theta}),
  \qquad \int_\gamma\eta_0=1 .
\end{equation}
Here $0\le\theta\le2\pi$ and the endpoints are identified.
The next lemma
gives a lower bound on each large ball. After determining the
possible ends we will construct representatives for which the
squares of the normalized energies on dyadic annuli have uniformly
bounded sum.

\subsection{A lower bound for the period}

\begin{lemma}\label{lem:tyend-energy}
For all sufficiently large $R$ and every smooth real closed one-form
$\eta$ on $B_R$ with $\int_\gamma\eta=1$,
\begin{equation}\label{eq:tyend-energy}
                       R^{-2}\int_{B_R}|\eta|^2\,\mathrm dV_g\ge c_{\rm per}>0 ,
\end{equation}
where $c_{\rm per}$ is independent of $R$ and $\eta$.
\end{lemma}

\begin{proof}
Take a connected relatively compact smooth domain $K$ containing
$\gamma$ and a point of nonzero curvature. There is no nonzero
parallel one-form on $K$. Otherwise its unit dual would split off
a local line, and the three-dimensional Ricci-flat factor would be
flat. Consequently
$\|\alpha\|_{L^2(K)}\le C_K\|\nabla\alpha\|_{L^2(K)}$ for one-forms
in $H^1(K)$. Failure would give a sequence of unit $L^2$ norm with
covariant derivatives tending to zero. Rellich compactness gives a
nonzero weakly parallel limit, smooth in the interior by elliptic
regularity. Pairing a smooth closed form with a compactly supported
Thom form $\zeta$ dual to $\gamma$ in $K$, with the corresponding
orientation, gives
\begin{equation}\label{eq:tyend-core}
 \left|\int_\gamma\alpha\right|
 =\left|\int_K\alpha\wedge\zeta\right|
 \le C\|\alpha\|_{L^2(K)}\le C'\|\nabla\alpha\|_{L^2(K)} .
\end{equation}

Choose a connected smooth domain $B_{3R/4}\Subset U\Subset B_R$.
Minimize $\int_U|\eta+\mathrm df|^2\mathrm dV_g$ over $H^1(U)$
functions of mean zero. The Poincar\'e inequality gives a minimizer,
and its Euler equation gives interior smoothness and
$\mathrm d^*(\eta+\mathrm df)=0$. Thus $\alpha=\eta+\mathrm df$
is closed and coclosed, with the same period and no greater energy.
With $\Delta=\operatorname{div}\nabla$, Bochner's identity gives
$\Delta|\alpha|^2=2|\nabla\alpha|^2$. Choose a Lipschitz cutoff
$\chi$ equal to one on $B_{R/2}\supset K$, supported in $B_{3R/4}$,
with $|\mathrm d\chi|\le C/R$. With all integrals over $U$ and
no boundary term by compact support,
\[
 \int_U\chi^2|\nabla\alpha|^2\,\mathrm dV_g
   =-\frac12\int_U
       \langle\mathrm d(\chi^2),\mathrm d|\alpha|^2\rangle\,\mathrm dV_g
   \le\frac12\int_U\chi^2|\nabla\alpha|^2\,\mathrm dV_g
       +2\int_U|\mathrm d\chi|^2|\alpha|^2\,\mathrm dV_g .
\]
The identity with Lipschitz tests follows by $H^1$ approximation.
Apply \eqref{eq:tyend-core} and the minimizing property to obtain
\eqref{eq:tyend-energy}.
\end{proof}

Fix a sufficiently large $R_0$ and let $R_j=2^jR_0$,
$S_j=B_{R_{j+1}}\setminus B_{R_j}$. For each $J$ take a single
smooth closed real one-form $\eta$ of finite energy on $B_{R_J}$
with $\int_\gamma\eta=1$. Define
\[
  e_j=R_j^{-2}\int_{B_{R_j}}|\eta|^2\,\mathrm dV_g\quad(0\le j\le J),
 \qquad b_j'=R_j^{-2}\int_{S_j}|\eta|^2\,\mathrm dV_g\quad(0\le j<J),
\]
where the same $\eta$ is used at every radius. Since
$e_j=4^{-j}e_0+\sum_{i<j}4^{i-j}b_i'$, convolution with the summable
geometric sequence gives
\begin{equation}\label{eq:tyend-series}
 (J+1)c_{\rm per}^2\le\sum_{j=0}^J e_j^2
     \le C\left(e_0^2+\sum_{j<J}(b_j')^2\right).
\end{equation}
Here we have applied \eqref{eq:tyend-energy} on all the balls.
It suffices to construct, for each $J$, one closed representative of
period one on $B_{R_J}$ for which the right side is uniformly bounded.
The representative may depend on $J$.

\subsection{Topology and geometry of the end}

The end is a product with cross-section $Y$ a torus bundle over a
circle. Indeed, remove two small discs from each rational curve at
its intersection points. The normal circle bundle over the remaining
annulus is $T^2$ times an interval, and plumbing interchanges the base
and normal circles. For self-intersection $s$, the change of normal
coordinates $(z,u)\mapsto(1/z,z^{-s}u)$ gives the relation
$\mu_{\rm next}=-\mu_{\rm prev}-s\mu_{\rm cur}$ between consecutive
meridians. With the consecutive pairs as column bases the change
matrix is
\[
         B(s)=\begin{pmatrix}0&-1\\1&-s\end{pmatrix}.
\]
Up to integral conjugation and inversion the monodromy is
\[
 B(1)B(4)=\begin{pmatrix}-1&4\\-1&3\end{pmatrix}
 \quad\hbox{or}\quad
 B(2)B(2)=\begin{pmatrix}-1&2\\-2&3\end{pmatrix}.
\]
Both have determinant one and trace two and are not the identity.
In an integral basis starting with a primitive fixed vector their
matrices are unipotent upper triangular with nonzero integral
off-diagonal entry $e$. The mapping torus therefore has
\begin{equation}\label{eq:tyend-nil}
 \pi_1(Y)\simeq
 \langle x,y,z\mid [x,y]=z^e,\ [x,z]=[y,z]=1\rangle ,
              \qquad e\in\mathbb Z\setminus\{0\}.
\end{equation}
This group is two-step nilpotent and not virtually abelian, since any
finite-index subgroup contains powers of $x$ and $y$ which do not
commute. To compare two product structures on the end, interleave
tails $U_1\supset V_1\supset U_2\supset V_2$ from the two structures.
With base points joined along one ray, both composites of two
successive inclusions induce isomorphisms on fundamental groups.
It follows that the middle map $\pi_1(U_2)\to\pi_1(V_1)$ is both
injective and surjective.

By \eqref{eq:tyend-top} and the argument of \eqref{eq:tyend-packing}
with one generator, $\operatorname{Vol}_g B_R\le CR^3$. In particular
the asymptotic volume ratio vanishes. Since $b_2(M)<\infty$,
\cite[Theorem~A(1)]{TYEndOzuch} gives $|\mathrm{Rm}|\le C(1+r)^{-2}$.
This verifies the hypotheses of \cite[Theorem~1.1]{TYEndLiZhang},
which gives a unique flat metric cone at infinity. The definition
in that paper requires completeness, noncompactness, Ricci flatness
in dimension four and quadratic curvature decay. We use the geometric
constructions in its proof and in its Section~5, without assuming
the homology hypotheses of its Corollary~1.2.

A line as cone forces flatness by that theorem. A four-dimensional
cone gives an asymptotically locally Euclidean end
\cite[p.~69, end of the proof of Theorem~1.1]{TYEndLiZhang},
contradicting the volume bound. For a three-dimensional cone use
the local circle actions and orbifold identifications of
\cite[Proposition~4.4 and its proof]{TYEndLiZhang}. As in
\cite[\S5, proof of Corollary~1.2, case $d=3$]{TYEndLiZhang},
take the inverse image $L$ of a full transverse link $S^2/\Gamma$
in a sufficiently distant quotient annulus. The annular
identification places its two boundary components on opposite
sides of the link. Thus $L$ separates a fixed inner slice from
infinity. It is connected since the link and the circle fibres
are connected. Pullback to $S^2$ gives a finite cover of $L$
which is a circle bundle, so $\pi_1(L)$ is virtually cyclic.

We give the degree argument for this precise separation property.
In product coordinates choose $s_-<s_+$ with
$L\subset Y\times(s_-,s_+)$ and the two slices in distinct
components of the complement of $L$. The closure of the component
of $(Y\times[s_-,s_+])\setminus L$ meeting the inner slice is
compact with oriented boundary $L-(Y\times\{s_-\})$, for one
orientation of $L$. Projection to $Y$ therefore gives
\[
                  (\operatorname{pr}_Y|_L)_*[L]=[Y] .
\]
The covering of $Y$ corresponding to the image of $\pi_1(L)$
cannot be infinite-sheeted, since the map lifts and a connected
noncompact oriented three-manifold has zero top homology. The
degree of a finite covering must divide one. Thus $\pi_1(L)$
surjects onto $\pi_1(Y)$, contradicting \eqref{eq:tyend-nil}.

In the two-dimensional case use the compatible local torus actions
of \cite[Sections~3.2 and 3.5, Propositions~3.26 and~3.27]{TYEndLiZhang}.
The quotient end is a half-cylinder, a half-strip with two rotational
boundary rays, or a half-strip with two mirror rays. In the rotational
case the transverse arc of
\cite[Lemma~3.28 and \S5, proof of Corollary~1.2, case $d=2$]{TYEndLiZhang}
separates the compact core from infinity.
Its inverse image, a union of two solid tori glued along their
boundaries, separates the two slices as above. Its cyclic group
cannot surject onto \eqref{eq:tyend-nil}.
In the locally free cases there are only finitely many isolated orbifold
points and mirror corners by \cite[Proposition~3.30]{TYEndLiZhang}.
Discard a compact part containing them.

In the mirror case, after removing the finitely many corners and
isolated points, take smooth strip coordinates on the quotient tail,
with the boundary lines as the two edges. Such coordinates can be
chosen by cutting along a smooth transverse arc and using the
classification of smooth surfaces with boundary. Use a collar
coordinate normal to each edge, chosen odd on the local reflection
double, and extend the longitudinal coordinate constantly along these
normals near the edges. The longitudinal coordinate then lifts to
a proper submersion on the tail, also at the mirrors. Integrating a
lift of its unit coordinate field identifies the tail with a product.

A transverse slice consists of a middle torus times an interval
and two end blocks. Use the finite local cover at a smooth mirror
point of \cite[Section~3.2.3]{TYEndLiZhang}. On a symmetric segment
normal to the mirror the effective transverse group has order two.
The kernel of the transverse action acts freely on the central
torus, since it is a subgroup of the deck group. Its affine maps
preserve orientation, since the total space is oriented and the
kernel fixes the transverse disk pointwise. Their linear parts have finite order. For a nonidentity
finite-order matrix $A\in\mathrm{SL}(2,\Z)$, $I-A$ is invertible
over $\R$ and induces a surjection of the torus. An affine map with
that linear part would have a fixed point. Thus the kernel acts by
translations and its quotient fibre is still a torus. Trivializing
along the segment by parallel transport for an invariant connection
gives a torus times an interval, with the residual involution acting
freely and reversing the interval. The connected double covering
gives a surjection of each block group onto $\Z/2$, trivial on the
group of the adjacent regular torus, whose preimage has two components.
Van Kampen therefore gives a surjection of the end group onto
$(\Z/2)*(\Z/2)$. This group is not nilpotent. Commuting a nontrivial
translation with a reflection gives its square or inverse square,
so the lower central series does not terminate. This contradicts
\eqref{eq:tyend-nil}.

The remaining possibilities are a ray and a two-dimensional cone
with smooth half-cylinder quotient on the tail. We treat them
separately.

\subsection{The ray case}

Uniqueness of the ray cone gives
$\operatorname{diam}_M\{r=R\}=o(R)$, since two points separated by
a fixed fraction of $R$ would give distinct points at unit distance
from the vertex in a blow-down. We specify the finite-annulus
estimates we use. Fix the small parameter in
\cite[(2.11)]{TYEndLiZhang}, then a sufficiently large inner radius
$A_0$, and allow $B\ge4A_0$ to vary. By
\cite[Lemma~2.4 and Proposition~2.5]{TYEndLiZhang} the regularized
radius $\rho$ can be fixed on the tail. With $\vartheta$ as in that
proposition, the domain
\[
    U_B=\{(1+2\vartheta)A_0\le\rho\le(1-2\vartheta)B\}
\]
contains $\{(1+3\vartheta)A_0\le r\le(1-3\vartheta)B\}$ and fibres
over the interval with connected compact fibres. Since $B$ is
arbitrary and the same $\rho$ is used, its gradient flow, normalized
to have $\rho$-speed one, gives a product tail. A finite cover of
$U_B$ of degree bounded independently of $B$ has torus or Heisenberg
fibres. The first case would give a finite-index abelian subgroup
of \eqref{eq:tyend-nil}.

Use the product coordinates on this cover from
\cite[Theorem~2.8 and Corollary~2.9]{TYEndLiZhang} and the averaged
metric from \cite[Sections~2.3.1--2.3.3, Proposition~2.15]{TYEndLiZhang}.
Write $g$ also for the pullback. In the arclength variable following
(2.39) of that paper one has
\begin{equation}\label{eq:tyend-ray-data}
 \begin{gathered}
 [t_0,T]\times P,\qquad \bar g=\mathrm dt^2+G(t),\qquad
   g\asymp\bar g,\quad t\asymp r,\quad T\asymp B,\\
 S=\tfrac12G^{-1}G',\qquad
   t|S|\le C,\qquad
   \int_{t_0}^T t^2|\operatorname{Ric}_{\bar g}|_{\bar g}
             \frac{\mathrm dt}{t}\le C .
 \end{gathered}
\end{equation}
Here $t_0=(1+2\vartheta)A_0$, $P$ is a compact Heisenberg quotient
and $G(t)$ is left invariant on the covering group. To see the
uniformity, write $u$ for the harmonic interval coordinate in
\cite[Theorem~2.8]{TYEndLiZhang}. On a block $[u_i,u_{i+1}]$ of
scale $l_i$, both $g$ and $\bar g$ are comparable to the same
$a_i^2\,du^2+H_i$, by Corollary~2.9 and the comparison after
(2.39) there. The $u$-levels have diameter $O(\varepsilon l_i)$
and meet the reference curve at radius comparable to $l_i$.
Then $dt/du\asymp a_i$ and
$a_i(u_{i+1}-u_i)\asymp l_i$. Summing the geometric scales gives
$t\asymp r$ throughout the block. In particular the inner fibre
has diameter bounded in terms of $A_0$. By
\cite[Proposition~2.15, (2.40)]{TYEndLiZhang},
\[
 \int_{t_0}^T t^2|\Ric_{\bar g}|_{\bar g}\frac{dt}{t}
 \le C\int_{t_0}^T D(t)\frac{dt}{t}
 \le C\|\sqrt D\|_\infty\int_{t_0}^T\sqrt{D(t)}\frac{dt}{t}\le C .
\]
The shape operator estimate is given at the start of Section~2.3.3
there. These bounds are independent of $B$.
The covering and product coordinates may depend on $B$.

Choose invariant forms $\sigma^1,\sigma^2$ from period-one coordinates
on the base two-torus and a central form $\sigma^3$ of period one,
with $\mathrm d\sigma^3=m_0\sigma^1\wedge\sigma^2$ for a nonzero
integer $m_0$. Indeed the centre modulo its lattice is a circle
and projection onto the abelianization gives a two-torus. In a
period-one central coordinate the commutator of lifts of the two
base generators is a nonzero integral multiple of the central
generator. This fixes $m_0$ up to sign. Write
\[
 G=h_{ab}\sigma^a\sigma^b+c^2(\sigma^3+b_a\sigma^a)^2,\qquad
 J_h=\sqrt{\det h},\quad V=cJ_h,\quad \kappa=|m_0|c/J_h ,
\]
where $a,b$ range from one to two. Here $V$ is the fibre volume and
$\kappa$ is the bracket length of two orthonormal horizontal vectors.
The slice scalar curvature is $-\kappa^2/2$. Indeed the only bracket
in an adapted orthonormal frame, up to sign, is
$[E_1,E_2]=\kappa E_3$, and the Koszul formula gives sectional
curvatures $-3\kappa^2/4,\kappa^2/4,\kappa^2/4$.
Set
\[
 s=\log(t/t_0),\quad A_s=tS,\quad x=\operatorname{tr}A_s,\quad
 k=t\kappa,\quad e_r=t^2\operatorname{Ric}_{\bar g}(\partial_t,\partial_t),
 \quad e_T=t^2\operatorname{tr}_{G}(\operatorname{Ric}_{\bar g}|_{TP}).
\]
For $H=\operatorname{tr}S$ the normal and tangential Ricci traces
are $-H'-\operatorname{tr} S^2$ and $-\kappa^2/2-H'-H^2$,
respectively. Thus, with a dot denoting $\mathrm d/\mathrm ds$,
\[
          \dot x=x-|A_s|^2-e_r=x-x^2-\tfrac12 k^2-e_T .
\]
For the first identity use $\dot x=x+t^2H'$. For the second,
trace the tangential equation
$\Ric_{\bar g}|_{TP}=\Ric_G-G(S'\,\cdot,\cdot)-H G(S\,\cdot,\cdot)$
in a frame fixed under the product identification. In particular
$|A_s|^2$ includes every off-diagonal entry.
Fix $Y\ne0$ in the base Lie algebra. Its horizontal lift $Z(t)$ has
central derivative, so $G(\dot Z,Z)=0$. If $\Pi_Y$ is orthogonal
projection onto its span, then
$\partial_s\log |Y|_h^2=2\operatorname{tr}(A_s\Pi_Y)$.
Adding the two expressions for $\dot x$ and completing squares gives
\begin{equation}\label{eq:tyend-square}
 \begin{aligned}
 L_Y&=e^{2x}|Y|_h^2/t^2,\\
 \partial_s\log L_Y
    &=-|A_s-\Pi_Y|^2-(x-1)^2-\tfrac12 k^2-e_r-e_T .
 \end{aligned}
\end{equation}
By \eqref{eq:tyend-ray-data}, $|x|\le C$ and
$\int(|e_r|+|e_T|)\,\mathrm ds\le C$.
Multiplying $L_Y$ by $\exp\int_0^s(e_r+e_T)\,\mathrm ds$ and
integrating \eqref{eq:tyend-square} gives
\begin{equation}\label{eq:tyend-L}
  \sup_{0\le s\le\log(T/t_0)}L_Y(s)
       +\int_0^{\log(T/t_0)} k^2 L_Y\,\mathrm ds\le C L_Y(0).
\end{equation}

The pullback of $\eta_0$ to this product is cohomologous to
$\eta=f_1\sigma^1+f_2\sigma^2$ with constant coefficients, since the
central generator is torsion in the abelianization. If $f=0$ take
$\eta=0$. All the following upper bounds for its energy then
hold trivially, and we still carry out the descent and gluing.
Otherwise choose $Y=(-f_2,f_1)^{\mathsf T}$. The formula
for the inverse of a two by two matrix gives
\begin{equation}\label{eq:tyend-fibre}
 |\eta|_{\bar g}^2=\frac{|Y|_h^2}{J_h^2},\qquad
 u(s)=\frac{V|\eta|_{\bar g}^2}{t}
          =\frac{k}{|m_0|}e^{-2x}L_Y .
\end{equation}
On the inner fibre $\eta$ is harmonic for $G(t_0)$, since its dual
is an invariant field on a unimodular group. Its $L^2$ norm is
bounded by that of the restriction of the pullback of $\eta_0$.
The latter form has uniformly bounded pointwise norm there by the
fixed inner level and metric comparison. As $|\eta|_{G(t_0)}$ is
constant on the fibre, it too is uniformly bounded.
The base flat torus has diameter bounded by the diameter of the
inner fibre, hence its area $J_h(t_0)$ is bounded by the area of a
Euclidean disc of this radius. Consequently $L_Y(0)\le C_{A_0}$,
independently of the lattice basis. By \eqref{eq:tyend-L} and
\eqref{eq:tyend-fibre},
\begin{equation}\label{eq:tyend-usquare}
       \int u^2\,\mathrm ds
          \le C\big(\sup L_Y\big)\int k^2L_Y\,\mathrm ds\le C_{A_0}.
\end{equation}

Average $\eta$ over the local inverse branches of the finite cover.
The resulting form $\bar\eta$ on $U_B$ is closed and
$\bar\eta-\eta_0=\mathrm dF$ there, by averaging a primitive of the
difference upstairs. Given $J$, take $B$ sufficiently large that
$U_B$ contains all $S_j$ with $0\le j<J$, choosing $R_0$ large once
and for all. The preimage of $S_j$ lies over $c_1 R_j\le t\le c_2 R_j$
by \eqref{eq:tyend-ray-data}. Denote the corresponding intervals in
$s$ intersected with the product domain by $I_j$. They have bounded
length and bounded overlap. Since
$V|\eta|^2_{\bar g}\mathrm dt=t^2u\,\mathrm ds$, Jensen's inequality
on the sheets and metric comparison give
\[
 b_j'(\bar\eta)\le C\int_{I_j}u\,\mathrm ds,\qquad
 \sum_{j<J} b_j'(\bar\eta)^2\le C\int u^2\,\mathrm ds\le C_{A_0}.
\]

Choose a fixed connected compact collar outside the inner boundary
and beyond $\gamma$, and take $R_0$ beyond the collar.
On the collar and up to radius $R_0$, the variable $t$ lies in
$[t_0,C R_0]$. By Cauchy--Schwarz and \eqref{eq:tyend-usquare},
\[
 \int_{0\le s\le\log(CR_0/t_0)}t^2 u\dd s
 \le C R_0^2\sqrt{\log(CR_0/t_0)}\,\|u\|_2 .
\]
Here $B$ can be taken large enough that $T\ge CR_0$.
This gives uniform $L^2$ control of $\bar\eta$ on this fixed
part after averaging the sheets. Normalize $F$ to have mean zero
on the collar. Poincar\'e's inequality there controls $\|F\|_2$
by $\|\bar\eta-\eta_0\|_2$. With a fixed cutoff $\lambda$ on the
collar going from zero to one, use $\eta_0+\mathrm d(\lambda F)$
there, $\eta_0$ on the core and $\bar\eta$ on the outside.
The term $F\,\mathrm d\lambda$ has bounded energy. This gives
$e_0\le C$ and retains the period in \eqref{eq:tyend-period}.
The resulting bound, uniform in $J$, contradicts
\eqref{eq:tyend-series}. This argument uses one finite annulus for
all $j<J$ and makes no identification between different outer radii.

\subsection{The half-cylinder case}

The remaining tail is an affine $T^2$-bundle $\pi:E\to\mathcal B$
over a smooth half-cylinder. We record the geometric estimates used
below. In the local translation charts of
\cite[Sections~3.2.3--3.2.4 and~3.5]{TYEndLiZhang} the period
lattice is a local system with transition matrices in
$\mathrm{GL}(2,\mathbb Z)$. After deleting the singular points as
above there is no isotropy on the regular tail. Indeed a finite
stabilizer acting trivially on the transverse disc also fixes the
orbit tangent space, since the acting group is abelian. It fixes a
frame and hence is trivial by the free lifted translations of
\cite[Proposition~3.11]{TYEndLiZhang}. A nontrivial transverse action
would give one of the discarded quotient singularities. Thus the
translation lattice is the integral first homology of the fibres.
In local period-one coordinates $y^1,y^2$ the invariant metric is
\[
 \bar g=g_{\mathcal B}+G_{ab}\Theta^a\Theta^b,\qquad
 \Theta^a=\mathrm dy^a+A^a,\quad F^a=\mathrm d A^a,\quad
 v=\sqrt{\det G}.
\]
Here $\Theta,F$ take values in the flat real bundle of fibre Lie
algebras, $G$ is its inner product, and $v$ is the fibre area.
Let $D$ denote the flat derivative in this bundle, $\mathrm dA$
the base area element, and $r_{\mathcal B}$ the minimum of $r$
on the fibre. We have $\bar g\asymp g$ and $r_{\mathcal B}\asymp r$
on the tail, by \cite[(3.5) and the comparison preceding
Proposition~3.12]{TYEndLiZhang}. In particular
$|\mathrm dr_{\mathcal B}|\le C$ almost everywhere by lifting base
paths horizontally from a minimizing point, and then reversing the
comparison. By \cite[Section~3.6.1 and Proposition~3.30]{TYEndLiZhang},
\begin{equation}\label{eq:tyend-baseenergy}
 \int_{\mathcal B}\big(\mathcal E_G+|F|_{g_{\mathcal B},G}^2\big)\,\mathrm dA
       <\infty,\qquad
 \mathcal E_G=g_{\mathcal B}^{ij}\operatorname{tr}
                  (G^{-1}D_iG\,G^{-1}D_jG).
\end{equation}
In the notation of that proof, the nonnegative quantity $D$ is
$\mathcal E_G/8+|F|_{g_{\mathcal B},G}^2/2$ with its convention for the two-form norm.
Its integrability controls both terms separately.

Set $A_j=\{R_j\le r_{\mathcal B}<2R_j\}$. In
\cite[Section~3.3 and Lemma~3.28]{TYEndLiZhang} the enlarged
connected domains $E_j$ satisfy, for a fixed $L>4$,
\[
 A_j\cup A_{j+1}\subset E_j\subset
       \{R_j/L<r_{\mathcal B}<L R_j\},\qquad
      |A_j|\asymp R_j^2 .
\]
These domains have bounded overlap and uniformly bounded geometry
after lengths are divided by $R_j$. In particular the Poincar\'e
constant for the rescaled metric is bounded. For each nonzero
locally parallel vector $Z$, \cite[Lemma~3.14 and
Section~3.3.1]{TYEndLiZhang} gives
\begin{equation}\label{eq:tyend-grad}
       |\mathrm d\log|Z|_G|+|\mathrm d\log v|\le C/R_j
             \qquad\text{at scale }r_{\mathcal B}\asymp R_j .
\end{equation}
Indeed (3.4) and (3.8) of that paper bound
$|\nabla^{\bar g} Z|\le C|Z|_{\bar g}/R_j$ on the regular tail.
Applying the resulting logarithmic bound to parallel fields
orthonormal at the point in question and differentiating the
determinant gives the bound for $v$. The fixed enlargements of
Section~3.3 there join any two points of $E_j$ by a path of length
at most $CR_j$ at comparable radii.

The monodromy $P$ acting on the fibre lattice satisfies
$(P-I)^2=0$ and $P\ne I$. Indeed the base retracts to a circle,
so the homotopy sequence gives an injection of the fibre group
and quotient $\Z$. A lift of its generator splits the extension.
Commutation with this lift acts on the fibre lattice by $P-I$.
The next commutator vanishes by \eqref{eq:tyend-nil}, whereas
$P=I$ would give an abelian group. Thus the kernel of $P-I$
is a primitive rank-one sublattice containing its image. Choose
an integral basis $w,u$ starting with a generator of that kernel.
Then
\[
             Pw=w,\qquad Pu=u+m_0 w,\qquad m_0\in\mathbb Z\setminus\{0\}.
\]
The periods of $\eta_0$ on the fibres define a parallel covector $f$
satisfying $fP=f$, hence $f(w)=0$. Put
$\alpha=\langle f,\Theta\rangle$ and $\psi=\langle f,F\rangle$,
so $\mathrm d\alpha=\pi^*\psi$.

Extend the basis by parallel transport locally and put
\[
       a=|w|_G,\qquad \tau=\frac{G(u,w)}{G(w,w)},\qquad
       b=|u-\tau w|_G,\qquad z=\frac{a}{b}=\frac{a^2}{v}.
\]
The function $z$ is single valued, and $\mathrm d\tau$ is a global
closed one-form of absolute period $|m_0|$ on a base circle. We have
\begin{equation}\label{eq:tyend-shear}
       v|f|_{G^{-1}}^2=|f(u)|^2z,\qquad
                 2z^2|\mathrm d\tau|^2\le\mathcal E_G .
\end{equation}
For the latter inequality, evaluate $DG$ on the orthonormal vectors
$w/a,(u-\tau w)/b$. Its off-diagonal entry is $z\,\mathrm d\tau$,
since $(DG)(w,u-\tau w)=a^2\,\mathrm d\tau$ in a parallel basis.
It occurs twice in the squared norm.

Let $\chi_j$ equal one for $r_{\mathcal B}\le R_j$ and zero for
$r_{\mathcal B}\ge 2R_j$, with linear interpolation. Its Dirichlet
energy is bounded by $C|A_j|/R_j^2\le C'$. Take $R_0$ large
enough that a fixed inner circle lies below $R_0$ together with
the whole inner collar. Properness of $r_{\mathcal B}$ lets us
choose an outer circle beyond its $2R_j$ sublevel. On the compact
subcylinder $C_j$ between these circles, Stokes' formula gives
\[
 \left|\int_{\mathcal B}\mathrm d\chi_j\wedge\mathrm d\tau\right|
 =\left|\int_{\partial C_j}\chi_j\,\mathrm d\tau\right|=|m_0| ,
\]
where the inner boundary is oppositely oriented to the outer one.
Approximation away from the boundary justifies the Lipschitz cutoff.
Thus $\int_{A_j}|\mathrm d\tau|^2\,\mathrm dA\ge c m_0^2$.
By \eqref{eq:tyend-grad} and the path bound, $\sup_{A_j}z$
and $\inf_{A_j}z$ are comparable. It follows from
\eqref{eq:tyend-shear} and \eqref{eq:tyend-baseenergy} that
\begin{equation}\label{eq:tyend-vertical}
 \begin{gathered}
 (\sup_{A_j}z)^2\le \frac{C}{m_0^2}\int_{A_j}\mathcal E_G\,\mathrm dA,\qquad
 \sum_j\left(\sup_{A_j}v|f|_{G^{-1}}^2\right)^2<\infty,\\
 \int_{\mathcal B}v|\psi|^2\,\mathrm dA
      \le \sup_{\mathcal B}(v|f|_{G^{-1}}^2)
            \int_{\mathcal B}|F|_{g_{\mathcal B},G}^2\,\mathrm dA<\infty .
 \end{gathered}
\end{equation}
These estimates allow $f=0$. In that case the period of $\eta_0$
may still be nonzero on a lift of the base circle.

\subsection{Restoring the period of the base circle}

Fill in the inner boundary of $\mathcal B$ by a disc to obtain
$\mathcal B_+$. Extend $g_{\mathcal B}$ and $v$ smoothly over the
compact part, with $v>0$. Choose a smooth positive function $s$
comparable to $r_{\mathcal B}$ on the tail. It can be taken to be a
smoothed radius with any positive extension across the compact part.
We claim that for every smooth compactly supported real function
$\phi$,
\begin{equation}\label{eq:tyend-hardy}
 \int_{\mathcal B_+}\frac{\phi^2}{v}\,\mathrm dA
    \le C\int_{\mathcal B_+}\frac{s^2}{v}|\mathrm d\phi|^2\,\mathrm dA .
\end{equation}

Write $\phi_j$ for the mean of $\phi$ on $A_j$,
$v_j=\exp((\log v)_{A_j})$, and $a_j=R_j/\sqrt{v_j}$.
By \eqref{eq:tyend-grad} and the path bound, $v\asymp v_j$ on $E_j$.
Subtracting the mean on $E_j$ and applying its Poincar\'e inequality
yields
\begin{equation}\label{eq:tyend-mean}
 R_j^{-2}\int_{A_j}|\phi-\phi_j|^2\,\mathrm dA
     +|\phi_{j+1}-\phi_j|^2\le C\int_{E_j}|\mathrm d\phi|^2\,\mathrm dA .
\end{equation}
Indeed both $A_j$ and $A_{j+1}$ have area bounded below by $cR_j^2$.
The same local estimate applied to $\log v$, together with
$\mathrm d\log v=\tfrac12\operatorname{tr}(G^{-1}DG)$,
\eqref{eq:tyend-baseenergy} and bounded overlap, gives
$\sum_j|\log v_{j+1}-\log v_j|^2<\infty$. Hence, for $i\ge j$,
\[
       |\log(v_i/v_j)|\le C\sqrt{i-j},\qquad
       \frac{a_j}{a_i}=2^{j-i}\sqrt{v_i/v_j}
                            \le C'2^{-(i-j)/2}.
\]
Since $\phi$ is compactly supported,
\[
       a_j|\phi_j|
          \le C'\sum_{i\ge j}2^{-(i-j)/2}
                           a_i|\phi_i-\phi_{i+1}| .
\]
Squaring in $\ell^2$ and using the summable geometric kernel gives
$\sum_j a_j^2|\phi_j|^2\le C\sum_i a_i^2|\phi_i-\phi_{i+1}|^2$.
Thus the means and the fluctuations in the left side of
\eqref{eq:tyend-hardy} on the tail are controlled by its right side
using \eqref{eq:tyend-mean}. On a fixed connected compact domain
covering the cap, the rest of the compact part, and $A_0$, use
Poincar\'e's inequality with reference mean $\phi_0$. This proves
\eqref{eq:tyend-hardy}.

Orient a separating circle $\Gamma$ on the tail as the boundary of
the compact disc $D_0$ it encloses in $\mathcal B_+$, and choose a
closed lift $\widetilde\Gamma$, closing a lifted path in its fibre if
necessary. Extend $\psi$ smoothly across the compact part, unchanged
on the exterior of $\Gamma$ and a collar of it. Add a multiple of a
smooth two-form of integral one supported in the cap to arrange
\begin{equation}\label{eq:tyend-match}
     \int_{D_0}\widetilde\psi=
       \int_{\widetilde\Gamma}\alpha-\int_{\widetilde\Gamma}\eta_0 .
\end{equation}
This extension still satisfies $\int v|\widetilde\psi|^2\,\mathrm dA<\infty$. There is a smooth one-form $\beta$ on $\mathcal B_+$ with
\begin{equation}\label{eq:tyend-beta}
  \mathrm d\beta=-\widetilde\psi,\qquad
         \int_{\mathcal B_+}(v/s^2)|\beta|^2\,\mathrm dA<\infty.
\end{equation}
Indeed put $h=v/s^2$ and give one-forms the $L^2(h\,\mathrm dA)$
inner product. By Cauchy--Schwarz and \eqref{eq:tyend-hardy},
\[
   \left|\int_{\mathcal B_+}\phi\widetilde\psi\right|
      \le\left(\int_{\mathcal B_+}v|\widetilde\psi|^2\,\mathrm dA\right)^{1/2}
          \left(\int_{\mathcal B_+}\phi^2/v\,\mathrm dA\right)^{1/2}
      \le C\|h^{-1}*\mathrm d\phi\|_{L^2(h\,\mathrm dA)} .
\]
Represent the functional
$-h^{-1}*\mathrm d\phi\mapsto-\int\phi\widetilde\psi$
on the closure of these test forms by its Riesz vector $\beta$.
Since $\langle\beta,-*\mathrm d\phi\rangle\,\mathrm dA=\beta\wedge\mathrm d\phi$,
we have, with the orientation used in \eqref{eq:tyend-match},
\[
 \int_{\mathcal B_+}\phi\,\mathrm d\beta
 =\int_{\mathcal B_+}\beta\wedge\mathrm d\phi
 =-\int_{\mathcal B_+}\phi\widetilde\psi .
\]
This is the asserted equation in distributions. The test forms
are orthogonal in the weighted inner product to compactly supported
exact forms, by Stokes' theorem. Thus $\mathrm d^*(h\beta)=0$.
Consequently $\mathrm d^*\beta=\langle\mathrm d\log h,\beta\rangle$,
and the Hodge Laplacian of $\beta$ equals
$\mathrm d\langle\mathrm d\log h,\beta\rangle-\mathrm d^*\widetilde\psi$.
Interior elliptic regularity gives smoothness.

On the exterior and collar let $\eta=\alpha+\pi^*\beta$.
It is closed and has the prescribed fibre periods. By
\eqref{eq:tyend-match} and \eqref{eq:tyend-beta},
\[
  \int_{\widetilde\Gamma}\eta
      =\int_{\widetilde\Gamma}\alpha+\int_{D_0}\mathrm d\beta
      =\int_{\widetilde\Gamma}\eta_0 .
\]
The fibre group and the lift of the base generator generate the
end group, so $\eta-\eta_0$ is exact there. The same cutoff of a
primitive on a fixed collar as in the ray case gives a global closed
form equal to $\eta_0$ near $\gamma$.

Finally, the normalized vertical energy on $\pi^{-1}A_j$ is at most
$C\sup_{A_j} v|f|_{G^{-1}}^2$ by the area bound. These quantities are
square summable by \eqref{eq:tyend-vertical}. The horizontal energies
satisfy
\[
   \sum_j R_j^{-2}\int_{A_j} v|\beta|^2\,\mathrm dA
          \le C\int_{\mathcal B_+}(v/s^2)|\beta|^2\,\mathrm dA<\infty .
\]
For all large $j$, comparability of $\bar g$ with $g$ and of
$r_{\mathcal B}$ with $r$ gives
\[
 b'_j\le C\sum_{|i-j|\le C}
 \left(\sup_{A_i}v|f|_{G^{-1}}^2+
            R_i^{-2}\int_{A_i}v|\beta|^2\,\mathrm dA\right).
\]
The first sequence lies in $\ell^2$ and the second in $\ell^1$.
The inner annuli have finite energy by smoothness. Hence
$\sum_j(b_j')^2<\infty$ for this single representative, contrary
to \eqref{eq:tyend-series}. This proves
Theorem~\ref{thm:tyend-free}(ii).\nobreak\hfill$\square$

\section*{Acknowledgments}

We thank Prof. Xi-Nan Ma for bringing this problem to our attention and Prof. Dekai Zhang for his helpful suggestions and assistance in revising the manuscript. This work was supported by the National Key R\&D Program of China (2025YFA1017603).

\section*{Declaration of AI use}
The authors used AI tools to explore proof strategies and calculations,
to draft and revise portions of the exposition, to reorganize proofs,
and to assist with reference checks and typesetting.
The authors take responsibility for the mathematical statements, proofs,
references and conclusions.

\enlargethispage{2\baselineskip}
\begingroup
\small
\par\medskip\noindent
(Jiahuan Li) School of Mathematical Sciences, University of Science and
Technology of China, Hefei, Anhui 230026, P.R. China.\\
Email address: \href{mailto:jiahuan@mail.ustc.edu.cn}{jiahuan@mail.ustc.edu.cn}
\par\smallskip\noindent
(Yilu Liu) School of Mathematical Sciences, University of Science and
Technology of China, Hefei, Anhui 230026, P.R. China.\\
Email address: \href{mailto:liuylgeoanaly@mail.ustc.edu.cn}{liuylgeoanaly@mail.ustc.edu.cn}

\endgroup


\begin{thebibliography}{99}
\bibitem{BCHM} C. Birkar, P. Cascini, C. D. Hacon, and J. McKernan,
\href{https://arxiv.org/abs/math/0610203}{\emph{Existence of minimal models for varieties of log general type}},
J. Amer. Math. Soc. \textbf{23} (2010), 405--468.

\bibitem{TYEndBMSZ}
M. V. Brown, J. McKernan, R. Svaldi, and H. R. Zong,
\href{https://doi.org/10.1215/00127094-2017-0047}{\emph{A geometric characterization of toric varieties}},
Duke Math. J. \textbf{167} (2018), 923--968.
Numbering follows \href{https://arxiv.org/abs/1605.08911v1}{arXiv:1605.08911v1}.

\bibitem{CFToblique} T. C. Collins, B. Firester, and F. Tong,
\href{https://arxiv.org/abs/2511.01692}{\emph{Homogeneous optimal transport maps between oblique cones}},
arXiv:2511.01692 (2025).

\bibitem{CFT} T. C. Collins, B. Firester, and F. Tong,
\href{https://arxiv.org/abs/2609.37847}{\emph{Optimal regularity of optimal transport and degenerations of convex cones}},
preprint, arXiv:2609.37847 (2026).

\bibitem{CollinsLi} T. C. Collins and Y. Li, \href{https://doi.org/10.1215/00127094-2024-0020}{\emph{Complete Calabi--Yau metrics in the complement of two divisors}}, Duke Math. J. \textbf{173} (2024), 3559--3604. Result numbering follows \href{https://arxiv.org/abs/2203.10656v1}{arXiv:2203.10656v1}.

\bibitem{CTY} T. C. Collins, F. Tong, and S.-T. Yau, \href{https://doi.org/10.1007/s00205-026-02175-7}{\emph{A free boundary Monge--Amp\`ere equation and applications to complete Calabi--Yau metrics}}, Arch. Ration. Mech. Anal. \textbf{250} (2026), Article 17. Result numbering follows \href{https://arxiv.org/abs/2402.10111v1}{arXiv:2402.10111v1}.

\bibitem{DPF} G. De Philippis and A. Figalli, \href{https://doi.org/10.1090/S0273-0979-2014-01459-4}{\emph{The Monge--Amp\`ere equation and its link to optimal transportation}}, Bull. Amer. Math. Soc. \textbf{51} (2014), 527--580. Numbering follows \href{https://arxiv.org/abs/1310.6167}{arXiv:1310.6167}.

\bibitem{GL} V. Guedj and C. H. Lu, \href{https://arxiv.org/abs/2502.02313v2}{\emph{Uniform estimates: from Yau to Ko\l odziej}},
arXiv:2502.02313v2 (2025).

\bibitem{GuanLi2010} B. Guan and Q. Li,
\href{https://doi.org/10.1016/j.aim.2010.03.019}{\emph{Complex Monge--Amp\`ere equations and totally real submanifolds}},
Adv. Math. \textbf{225} (2010), 1185--1223.

\bibitem{Hartshorne} R. Hartshorne, \href{https://doi.org/10.1007/978-1-4757-3849-0}{\emph{Algebraic Geometry}}, Graduate Texts in Mathematics \textbf{52}, Springer, 1977.

\bibitem{HT} H.-J. Hein and V. Tosatti, \href{https://arxiv.org/abs/1803.06697v2}{\emph{Higher-order estimates for collapsing Calabi--Yau metrics}},
arXiv:1803.06697v2 (2020).

\bibitem{Kollar} J. Koll\'ar, \href{https://arxiv.org/abs/math/0508332v3}{\emph{Resolution of singularities---Seattle lecture}}, arXiv:math/0508332v3 (2007).

\bibitem{KM} J. Koll\'ar and S. Mori, \emph{Birational Geometry of Algebraic Varieties}, Cambridge Tracts in Mathematics \textbf{134}, Cambridge University Press, 1998.

\bibitem{TYEndLiZhang}
M. Li and R. Zhang,
\href{https://arxiv.org/abs/2612.10407v2}{\emph{On the structure and asymptotic geometry of gravitational instantons, I}},
preprint, arXiv:2612.10407v2 (2026).

\bibitem{Okawa} S. Okawa, \href{https://arxiv.org/abs/1104.1326v2}{\emph{On images of Mori dream spaces}}, arXiv:1104.1326v2 (2015).

\bibitem{TYEndOzuch}
T. Ozuch, \emph{Energy and topology of Ricci-flat $4$-manifolds},
\href{https://arxiv.org/abs/2611.33132v1}{arXiv:2611.33132v1} (2026).

\bibitem{TYEndSunZhang}
S. Sun and R. Zhang,
\href{https://doi.org/10.4310/ACTA.2024.v232.n2.a2}{\emph{Collapsing geometry of hyperk\"ahler $4$-manifolds and applications}},
Acta Math. \textbf{232} (2024), 325--424.
Numbering follows \href{https://arxiv.org/abs/2108.12991v2}{arXiv:2108.12991v2}.

\bibitem{TY1} G. Tian and S.-T. Yau, \href{https://doi.org/10.1090/S0894-0347-1990-1040196-6}{\emph{Complete K\"ahler manifolds with zero Ricci curvature. I}}, J. Amer. Math. Soc. \textbf{3} (1990), 579--609.

\bibitem{TY2} G. Tian and S.-T. Yau, \href{https://doi.org/10.1007/BF01243902}{\emph{Complete K\"ahler manifolds with zero Ricci curvature. II}}, Invent. Math. \textbf{106} (1991), 27--60.

\bibitem{Yau1978} S.-T. Yau, \href{https://doi.org/10.1002/cpa.3160310304}{\emph{On the Ricci curvature of a compact K\"ahler manifold and the complex Monge--Amp\`ere equation. I}}, Comm. Pure Appl. Math. \textbf{31} (1978), 339--411.
\end{thebibliography}
\end{document}